\documentclass{amsart}
\usepackage{va}
\usepackage{bm}

\definecolor{LinkBlue}{HTML}{1F4E79}
\definecolor{CiteWine}{HTML}{7A1E3A}
\definecolor{UrlTeal}{HTML}{006D77}

\usepackage[
  colorlinks=true,
  linkcolor=LinkBlue,
  citecolor=CiteWine,
  urlcolor=UrlTeal,
  bookmarksnumbered=true,
  bookmarksopen=true,
  unicode=true
]{hyperref}

\usepackage{tikz}
\usetikzlibrary{arrows.meta}
\usepackage{booktabs}
\usepackage{comment}

\usepackage{todonotes}

\newcommand\C{\mathbb C}
\newcommand\Tw{\operatorname{Tw}}
\newcommand{\Ash}{{A^{\sharp}}}
\newcommand{\Bsh}{{B^{\sharp}}} 
\newcommand\Jac{\operatorname{Jac}}
\newcommand\ocM{\overline{\cM}}
\newcommand{\ff}{f}              
\newcommand{\ffp}{f'}              
\newcommand{\tC}{\widetilde{\mathcal C}}   
\newcommand{\sT}{\mathsf T}                
\newcommand{\hgt}{\operatorname{ht}}       
\newcommand{\MW}{\operatorname{MW}}

\newcommand\per{\operatorname{\cP}}
\newcommand\rad{\operatorname{rad}}
\newcommand\NS{\operatorname{NS}}
\newcommand\hodge{\omega}

\title{Periods of elliptic-elliptic surfaces}
\date{Dec 21, 2026}
\author{Valery Alexeev and Yilong Zhang}

\address{Department of Mathematics, University of Georgia, Athens GA 30602, USA}
\email{valery@uga.edu}

\address{Department of Mathematics, University of Georgia, Athens GA 30602, USA}
\email{yilong.zhang@uga.edu}

\begin{document}
\begin{abstract}
  We give a geometric and an algebraic construction for the period
  map of elliptic-elliptic surfaces (elliptic surfaces with $p_g=q=1$)
  and show that the degree of this period map is $121\, 576$. The geometric construction gives an integral Hodge correspondence between elliptic-elliptic surfaces and the associated $U\oplus E_8$-polarized K3 surfaces.
\end{abstract}
\maketitle

\setcounter{tocdepth}{1}
\tableofcontents

\section{Introduction}
\label{sec:intro}

The purpose of this paper is to give a precise description of the
period map of elliptic-elliptic surfaces, which admit an elliptic
fibration $S\to E$ over an elliptic curve with a section and satisfy
$p_g=q=1$. 

There is a period map from the moduli space $M_{ee}$ of elliptic-elliptic surfaces: 
\begin{equation}\label{eqn_period-map}
    \mathcal{P}: M_{ee}\to \mathbb D/\Gamma,
\end{equation}
sending an elliptic-elliptic surface $S\in M_{ee}$ to its Hodge line $H^{2,0}(S,\C)\subset \II_{2,10}\otimes \C$. 
Here, $\II_{2,10}$ is the even unimodular lattice of signature $(2,10)$, $\bD$ is the Type $\IV$ domain associated with it, and $\Gamma=O(\II_{2,10}^+)$ is the subgroup of index~$2$ of the isometry group of $\II_{2,10}$.
This period map was studied by Engel, Greer and Ward
in \cite{engel2024periods-elliptic} where, using a degeneration argument, they showed that $\mathcal{P}$ is dominant and generically finite, of degree at least two. In \cite{greer2024elliptic-elliptic}, the authors gave a new proof of dominance by constructing an explicit surface that satisfies the infinitesimal Torelli theorem. 

On the other hand, $\bD/\Gamma$ is isomorphic to the moduli space $F_{U\oplus E_8}$ of $U\oplus E_8$-polarized K3 surfaces. Consequently, the period map \eqref{eqn_period-map} becomes a generically finite map between the two moduli spaces
\begin{equation}\label{eqn_period-map-alg}
     \mathcal{P}: M_{ee}\to F_{U\oplus E_8}.
\end{equation}

It associates each elliptic-elliptic surface $S$ with a unique K3 surface $K=\mathcal P(S)$ with a lattice polarization $U\oplus E_8\subset \Pic (K)$ and such that there is an integral Hodge isometry (see Section \ref{sec_associatedK3})
 \begin{equation}\label{eqn_associatedK3}
      H^{2}_{prim}(S,\bZ)\cong H_{prim}^2(K,\bZ).
  \end{equation}
  
Natural questions are: 

\begin{question}\label{question_1}
    Is it possible to construct the associated K3 surface geometrically? 
\end{question}

\begin{question}
   What is the degree of the period map?
\end{question}

\subsection{Hodge correspondence}
Question \ref{question_1} is predicted by the Hodge conjecture. Two examples whose associated K3 surfaces are Vinberg's most algebraic K3 surfaces are described in \cite[Appendix B]{arapura2026failure-invariant}. Here we give a uniform construction for all elliptic-elliptic surfaces.

\begin{theorem}[=Theorem \ref{thm_HodgeIsometry_all}]\label{intro_thm_HodgeIsometry}
For each smooth elliptic-elliptic surface $S$, there is an explicit geometric construction of the associated $U\oplus E_8$-polarized K3 surface $K$. Moreover, there exists an effective algebraic cycle $Z$ on $S\times K$
of bidegree $(2,36)$ such that $\frac{1}{6}Z_*$ induces the integral Hodge isometry \eqref{eqn_associatedK3}.
\end{theorem}
For a general elliptic-elliptic surface $S$, the geometric
construction of $K$ is described in Theorem~\ref{thm_ass_K3} and gives rise
to the algebraic correspondence $Z$. For every smooth elliptic-elliptic surface, the correspondence is obtained 
by specialization.

Buskin \cite{buskin2019-ratioanl-Hodge-isometry} proved
that every rational Hodge isometry between the second
cohomology groups of two K3 surfaces is algebraic.
As a consequence of Theorem~\ref{intro_thm_HodgeIsometry},
we obtain the following analogue for transcendental
cohomology between elliptic-elliptic surfaces and K3 surfaces:
\begin{corollary}[=Corollary \ref{cor_HC_SK}]\label{intro_cor_HodgeConjecture}
    Let $S$ be an elliptic-elliptic surface, and let $S'$ be either an elliptic-elliptic surface or a K3 surface such that their transcendental Hodge structures are rationally Hodge isometric:
    $$\Phi:T_{S,\mathbb Q}\xrightarrow{\cong}T_{S',\mathbb Q}.$$
    Then $\Phi$ is algebraic. If moreover the endomorphism of the transcendental Hodge structure is a CM field, then Hodge conjecture holds for $S\times S'$.
\end{corollary}

\subsection{Double covers of K3 surfaces}
In \cite{arapura2026failure-invariant}, the authors constructed one-parameter families of elliptic-elliptic surfaces that lie in the positive dimensional fibers of the period map $\mathcal P$; they are obtained by taking rational double covers of a fixed elliptic K3 surface $A$ with $3I_0^*$ fibers. 
In Section~\ref{sec:ee-from-K3} we show that their common associated K3 surface $K$ is obtained from $A$ by a Nikulin involution.

\subsection{Degree of period map}
In \cite{engel2024periods-elliptic}, the authors showed that $\deg(\mathcal P)\ge 2$ by constructing two distinct Type II degenerations dominating the boundary of a toroidal compactification of $\mathbb D/\Gamma$. In the recent ongoing work \cite{GZ27}, the authors show that $\deg(\mathcal P)\ge 3$ by finding a new Type II degeneration. Here we find the exact answer.
\begin{theorem}[$=$ Theorem~\ref{thm:degree}] \label{thm:degree-intro}
    The degree of the period map is $121\, 576.$
\end{theorem}

 We obtained five independent
proofs of this result, all of them quite long. We think that the proof  given in
Section~\ref{sec:degree} is the easiest to explain; it is also quite nice. The other proofs use twisted stable maps to the
stack $\ocM_{1,1} = \bP(4,6)$; the Hurwitz space of covers of
$\bP^1=\bP(2,3)$ ramified in $13$ points; Type II degenerations;
twisted cubics in $\oF^{\rm BB}_{U\oplus E_8}$. We also obtained some hybrid proofs.

\medskip

\textbf{Outline of the paper.} In
Section~\ref{sec:geometric} we review the basic lattice theory and the Hodge theory of elliptic-elliptic surfaces. 
In Section \ref{sec_dihedal_conver} we describe a very natural double cover $W$ of a general elliptic-elliptic surface $S$ that admits an action of the dihedral group $D_8$. Among the quotients $W/H$ by various subgroups $H\subset D_8$ we find a surface birational to a K3 surface $X$,  a degree-$(3,2)$ hypersurface in $\bP^2\times\bP^1_t$! 

This K3 surface comes with a canonical genus one fibration $X\to\bP^1_t$ with two special fibers of types $\I_0^*$ and $\IV$ over $t=0$ and $t=\infty$. This is an important hint: according to the well-known rules, a quadratic twist transforms them into fibers of types $\I_0$ and $\II^*$, which are exactly the fibers that a $U\oplus E_8$-polarized K3 surface should have. However, to make a quadratic twist one must have a section, and the genus one fibration on $X$ does not have one. So, the complete procedure is: 
$S\leftrightarrow(X/\bP^1_t)\mapsto J=\Jac(X/\bP^1_t)\mapsto K=\Tw_t J$. 
It is discussed in detail Section~\ref{sec:hodge-correspondence} where we prove that $S$ and $K$ have the same integral Hodge structures. 

In Section~\ref{sec:algebraic} we describe the period map explicitly in
the coordinates provided by the Weierstrass equations of $S$ and $K$.
In Section~\ref{sec:ee-from-K3} we describe the period map for the special elliptic-elliptic surfaces, obtained from a K3 surface $A$ by a double cover branched in three starred fibers and a smooth fiber. 
 We show that in this case the corresponding K3 surface $K$ is obtained from $A$ by a Nikulin involution.  

In Section~\ref{sec:degree} we find the degree of the period map
by reversing 
the correspondence $S\leftrightarrow(X/\bP^1_t)\mapsto J=\Jac(X/\bP^1_t)\mapsto K=\Tw_t J$. The proof proceeds by building a curve $\tC$ of candidate K3 surfaces $X\to\bP^1_t$ with a genus one fibration, and then for each of them constructing \emph{a second, different} elliptic fibration $X\to\bP^1_{t'}$. 
Applying the same procedure 
$(X/\bP^1_{t'})\mapsto J'=\Jac(X/\bP^1_{t'})\mapsto K'=\Tw_{t'} J'$ gives a $U\oplus D_7$-polarized K3 surface $K'$ and thus a
period map $p'\colon\tC\to F_{U\oplus D_7}$ to the moduli space of $U\oplus D_7$-polarized K3 surfaces. For a very general $U\oplus E_8$-polarized K3 surface $K$ the fiber $\cP\inv(K)$ of the original period map corresponds to points of $\tC$ that map to the Heegner divisor $\cD_E\subset F_{U\oplus D_7}$, defined by the lattice extension $D_7\subset E_8$, with some corrections. After analyzing the correction terms, the \emph{coup de gr\^ace} is provided by the Borcherds' theorem about the modularity of the generating series of Heegner divisor classes on orthogonal modular varieties.

\begin{remark}
  We obtained most of the results of this paper in September 2026 and
  have been exploring various aspects of this construction since then
  and fully digesting them. Recently, we were informed by Dongzhe
  Zheng about his note \cite{dz2026} which contains a similar
  description of the period map $\cP$.
\end{remark}

\noindent\textbf{Acknowledgements.} VA was supported by the NSF grant DMS-2501855. This work was also supported by the NSF grant DMS-2424556 while the second author was in residence at the Institute for Computational and Experimental Research in Mathematics in Providence, RI, during the Computations on K3 Surfaces and Related Varieties semester program.

\medskip

\noindent\textbf{AI acknowledgements.} In September 2026, we used GPT-6
to find the integral Hodge correspondence between the
elliptic-elliptic surfaces and $U\oplus E_8$-polarized K3 surfaces,
and in October we used GPT-6.2 to refine it. The
explicit polynomial map from $M_{\rm ee}$ to $F_{U\oplus E_8}$ was found first, using the general
considerations of Remark~\ref{rem:why-explicit}. With these explicit
formulas, GPT-6 was able to find the geometric Hodge correspondence of
Theorem~\ref{thm:main-hodge}. This paper is mostly human written, with some AI assistance used in the final writeup.

\section{Preliminaries}
\label{sec:geometric}

\subsection{Transcendental lattices}\label{sec_trans_lattices}

In this paper, the word \emph{surface}, without any further qualification, will mean
a smooth projective surface over $\C$. 

Let $S$ be a smooth projective surface. The N\'eron--Severi group $\NS(S)$ is the subgroup of divisor classes in $H^2(S,\bZ)$. The intersection pairing on $\NS(S)/\textup{torsion}$ is nondegenerate, so it carries a lattice structure. We define the transcendental lattice $T_S$ by 
 \begin{displaymath}T_S:=\bigl(\NS(S)/\mathrm{torsion}\bigr)^\perp\subset H^2(S,\bZ)/\mathrm{torsion}.\end{displaymath}
 
 The complexification $T_S\otimes \C$ contains $H^{2,0}(S,\C)$, and it carries a Hodge filtration induced from $H^2(S,\C)$. Hence, $T_S$ (resp. $T_{S,\mathbb Q}$) carries a weight-two $\bZ$-Hodge structure (resp. $\mathbb Q$-Hodge structure) induced from $H^2(S,\bZ)$.  We call $\phi:T_S\to T_{S'}$ an \textit{integral Hodge isometry} if $\phi$ is an isometry of lattices and preserves the Hodge filtration. We call $T_{S,\mathbb Q}\to T_{S',\mathbb Q}$ a \textit{$\mathbb Q$-Hodge isometry} if it is an isomorphism of $\mathbb Q$-vector spaces and preserves the intersection pairing and the Hodge filtration.

\begin{lemma}
The\label{lemma_trans-irreducible} transcendental Hodge structure $T_{S,\mathbb Q}\subset H^2(S,\mathbb Q)$ is the smallest $\mathbb Q$-sub-Hodge structure whose complexification contains $H^{2,0}(S)$.  
\end{lemma}

Next we consider a dominant rational map $\pi:S\dashrightarrow S'$ of degree $d$ between surfaces. We resolve the indeterminacy of $\pi$ by $S\xleftarrow{\epsilon}\tilde{S}\xrightarrow{p} S'$, where $\epsilon$ is a composition of blowups, and we define the pullback and the pushforward
$$\pi^*:=\epsilon_*\circ p^*:T_{S'}\to T_S,\ \ \pi_*:=p_*\circ \epsilon^*:T_S\to T_{S'}.$$
They are well-defined morphisms of Hodge structures since the transcendental lattice is a birational invariant, and $p^*$, $p_*$ preserve the algebraic classes. We remark that $\pi^*$ and $\pi_*$ do not preserve the intersection pairings in general (cf. \cite{Morrison84}).

\begin{lemma}\label{lemma_TS_irreducible}
    For a surface $S$ with $h^{2,0}=1$, its transcendental Hodge structure $T_{S,\mathbb Q}$ is irreducible.
\end{lemma}

\subsection{Hodge structures of elliptic-elliptic surfaces}

In this subsection, we discuss the basic properties of elliptic-elliptic surfaces. We follow \cite{engel2024periods-elliptic} and \cite{greer2024elliptic-elliptic}.

An elliptic-elliptic surface is an elliptic surface $\pi:S\to E$ with $p_g=q=1$ and with a section. It is fibered over a genus-one curve $E$. The canonical divisor $K_S$ is effective and is represented by a unique fiber $\pi^{-1}(o)$, where $o\in E$ is a point. Therefore $(E,o)$ is naturally an elliptic curve.

The first cohomology is isomorphic to the first cohomology of the base elliptic curve \cite[Lem. VII.1.1]{miranda1989the-basic-theory}:
\begin{displaymath}H^1(S,\bZ)\cong H^1(E,\bZ).\end{displaymath}

The second cohomology $H^2(S,\bZ)$ of an elliptic-elliptic surface $S$ contains a canonical sublattice $\I_{1,1}$ spanned by a section and a fiber. The orthogonal complement is an even unimodular lattice of signature $(2,10)$:
\begin{equation}\label{eqn_framing}
    \I_{1,1}^{\perp}\cong \II_{2,10}=  E_8\oplus  U^{\oplus 2}.
\end{equation}
It carries an integral Hodge structure with Hodge numbers $h^{2,0}=h^{0,2}=1$ and $h^{1,1}=10$. We denote this Hodge structure by $H_{prim}^2(S,\bZ)$. It is parameterized by a 10-dimensional period space $\mathbb D/\Gamma$, where $\mathbb D$ is one connected component of the type IV domain and $\Gamma=O^+(\II_{2,10})$ is its stabilizer in $O(\II_{2,10})$.

\begin{theorem}\cite{engel2024periods-elliptic} \cite{greer2024elliptic-elliptic}
    The period map \begin{displaymath}\mathcal P: M_{ee}\to \mathbb D/\Gamma\end{displaymath}
    is dominant and has degree $\deg(\mathcal P)\ge 2$.
\end{theorem}

\subsection{Associated K3 surfaces}\label{sec_associatedK3}

A K3 surface $K$ is called $ U\oplus  E_8$-polarized if there is a primitive embedding of lattices $ U\oplus  E_8\hookrightarrow \NS(K)$. Equivalently, $K$ admits an elliptic fibration $K\to \mathbb P^1$ with a section and a distinguished fiber of Kodaira type $\II^*$: The zero and a fiber span $U$, and the components of the $\II^*$ fiber disjoint from the zero section span $E_8$. The orthogonal complement in $H^2(K,\mathbb Z)$,
\begin{displaymath}H^2_{prim}(K,\bZ):=( U\oplus  E_8)^{\perp},\end{displaymath}
is the same lattice $\II_{2,10}$ carrying a polarized weight-two Hodge structure. This forms a 10-dimensional moduli space $F_{U\oplus E_8}$, which is also studied in \cite{alexeev2025tower-complete}. By the Torelli theorem for lattice-polarized K3 surfaces \cite{dolgachev1996mirror-symmetry, alexeev2025on-lattice}, the period map for $ U\oplus  E_8$-polarized K3 surfaces
\begin{displaymath}\mathcal P_{U\oplus  E_8}:F_{U\oplus E_8}\xrightarrow{\cong} \mathbb D/\Gamma,\ K\mapsto H^{2,0}_{prim}(K)\end{displaymath}
is an isomorphism onto the period space $\mathbb D/\Gamma$.
Therefore, the composition
\begin{displaymath}\mathcal P_{U\oplus  E_8}^{-1}\circ\mathcal P: M_{ee}\to F_{U\oplus E_8}\end{displaymath}
associates each elliptic-elliptic surface $S$ with a unique associated $ U\oplus  E_8$-polarized K3 surface $K=\mathcal P(S)$. We call $K$ the \textit{associated K3 surface} of $S$. In particular, there is a Hodge isometry of polarized Hodge structures
\begin{equation}\label{eqn_isometry_prim}
   H^2_{prim}(S,\bZ)\cong H^2_{prim}(K,\bZ). 
\end{equation}
We refer to \cite[Theorem~5.5]{alexeev2025on-lattice} for the moduli spaces of lattice-polarized K3 surfaces. The delicate issues related to choosing a small cone do not appear in the present situation because $U\oplus E_8$ is unimodular, cf. \cite[Lemma~4.16]{alexeev2025on-lattice}.

Note that for a very general elliptic-elliptic surface $S$ (resp. $U\oplus E_8$-polarized K3 surface $K$), the N\'eron--Severi lattice $\NS(S)$ (resp. $\NS(K)$) is precisely $\I_{1,1}$ (resp. $U\oplus E_8$). Hence, $H^2_{prim}(S,\mathbb Z)$ and $H^2_{prim}(K,\mathbb Z)$ are precisely the transcendental Hodge structures $T_S$ and $T_K$, respectively. As integral lattices, they are isometric to the unimodular lattice $\II_{2,10}$ (cf. \eqref{eqn_framing}). 

Consequently, for a very general elliptic-elliptic surface $S$, a $U\oplus E_8$-polarized K3 surface $K$ is the associated K3 surface of $S$ if and only if there is a Hodge isometry
 \begin{displaymath}T_S\cong T_K.\end{displaymath}

\subsection{Weierstrass equations}\label{sec_Weierstrass}
An elliptic-elliptic surface  $\pi:S\to E$ has Weierstrass form $y^2=x^3+Ax+B$, where $A\in H^0(E,\mathcal O_E(4o))$ and $B\in H^0(E,\mathcal O_E(6o))$, where $o\in  E$ is the unique point such that the fiber $\pi^{-1}(o)$ represents the canonical class $K_S$. Equivalently, $H^{2,0}(S)$ is one-dimensional, and a nonzero holomorphic 2-form $\eta_S$ has its vanishing locus on a unique fiber, which is $\pi^{-1}(o)$. We call this fiber the canonical fiber.

Since the base elliptic curve has Weierstrass equations, we can write an elliptic-elliptic surface $S\to E$ in the following Weierstrass form
\begin{equation}\label{eq:S}
\begin{aligned}
    E: v^2&=u^3+\alpha u+\beta,\\
    S: y^2&=x^3+a(u,v)x+b(u,v), 
\end{aligned}
\end{equation}
where $\alpha,\beta\in \C$, and $a(u,v)=a_0+a_2u+a_3v+a_4u^2$ and $b(u,v)=b_0+b_2u+b_3v+b_4u^2+b_5uv+b_6 u^3$. The point $o\in E$ is placed at infinity. 

The point is that the base elliptic curve $E=E(\alpha,\beta)$ has a Weierstrass equation as the first equation in \eqref{eq:S}. The elliptic curve $E$ has coordinates $u,v$. The fiber over a general point of $E$ is an elliptic curve whose Weierstrass equation is given by the second equation of \eqref{eq:S}. Hence the elliptic-elliptic surface $S\to E$ is determined by the two equations \eqref{eq:S}. One refers to \cite[p.176]{Seiler1987-moduli-elliptic-surfaces}. 

There are two scaling parameters for the equation \eqref{eq:S}: 
\begin{equation}\label{eqn_scaling}
    u\sim \mu^2 u,v\sim \mu^3 v, x\sim \nu ^2 x, y\sim \nu^3 y,\ (\mu,\nu)\in (\C^*)^2.
\end{equation}
This induces the two scalings among the twelve coefficients
\begin{displaymath}\alpha \sim \mu^4\alpha, \beta\sim \mu^6\beta; \ a_j\sim \mu^{-j}\nu^4 a_j,\ b_j\sim \mu^{-j}\nu^6 b_j.\end{displaymath}

In particular, let $\mathbb A_{ee}^{12}\subset \mathbb A^{12}$ be the Zariski open subset where $E$ is smooth and the second equation of \eqref{eq:S} is a minimal Weierstrass equation with smooth generic fiber. Then the moduli stack $M_{ee}$ is identified with the quotient stack
\begin{equation}\label{eqn_Mee}
 M_{ee}\cong[\mathbb A_{ee}^{12}/(\mathbb C^*)^2].
\end{equation}
The torus $(\mathbb C^*)^2$ acts on the twelve coordinates with bidegrees:
\begin{displaymath}\deg(\alpha)=(4,0),\  \deg(\beta)=(6,0),\  \deg(a_j)=(-j,4),\ \deg(b_j)=(-j,6).\end{displaymath}

We list the following important homogeneous polynomials in $X,U,Z$:
\begin{align*}
  G(U,Z) &= U^3 + \alpha UZ^2 + \beta Z^3,\\
  F(X,U,Z) &= X^3 + (a_0 Z^2 + a_2 UZ + a_4 U^2)X 
             +(b_0Z^3 + b_2 UZ^2 + b_4 U^2Z + b_6 U^3),\\
  L(X,U,Z) &= a_3 X + (b_3 Z + b_5 U),\\
  D(X,U,Z) &= F^2 - GL^2Z.  
\end{align*}

In particular, $F$ defines a cubic curve in $\mathbb P^2_{[X:U:Z]}$, $G$ is the union of three lines meeting at $P=[1:0:0]$, $L$ defines a line when it is nonzero, and $D$ is a sextic curve. Note that $F(P)=1$, so the cubic and the sextic do not pass through $P$.

In the affine chart $Z=1$, we set $g=G(u,1)$, $f=F(x,u,1)$, $\ell=L(x,u,1)$ and $d=D(x,u,1)$, so that $d=f^2-gl^2$. Then we may write the Weierstrass equation \eqref{eq:S} of an elliptic-elliptic surface in a more convenient way:
\begin{equation}\label{eq:S_2}
  v^2=g,\ y^2=f+v\ell,
\end{equation}
where $f=f(x,u)$ and $v\ell=v\ell(x,u)$ are the even and odd parts of $x^3+a(u,v)x+b(u,v)$ with respect to the involution $v\mapsto -v$, respectively. In particular, this involution on $E$ changes the equation of $S$ to $y^2=f-v\ell$. We will use this observation in Section~\ref{sec_dihedal_conver}.

\subsection{Quadratic twists of elliptic surfaces}\label{sec_quadratic_twist}
In this subsection, we recall the quadratic twist of an elliptic surface and its effect on the transcendental Hodge structure. It will be used in Section \ref{sec:hodge-correspondence} and \ref{sec:ee-from-K3}.

Given an elliptic surface $J\to \mathbb P^1$ with Weierstrass equation
$y^2=x^3+A(t)x+B(t)$, let $h(t)$ be a rational function which is not a square, and for simplicity we assume $h$ has only simple zeros and poles. Then the quadratic twist of $J\to \mathbb P^1$ with respect to $h$ is the elliptic surface $K=\textup{Tw}_h(J)\to \mathbb P^1$ determined by the Weierstrass equation \cite[\S5.4]{schutt2010elliptic-surfaces}:  \begin{displaymath}y^2=x^3+h^2(t)A(t)x+h^3(t)B(t).\end{displaymath}

The two surfaces have the same set of singular fibers except at zeros and poles of $h$. Over the these points the singular fibers change under the rule
\begin{displaymath}\I_n\leftrightarrow \I_n^*,\ \II\leftrightarrow \IV^*,\ \III\leftrightarrow \III^*,\ \IV\leftrightarrow \II^*.\end{displaymath}

The two Weierstrass equations are isomorphic over $\mathbb C(t)(\sqrt{h})$. In other words, let $C\to \mathbb P^1$ be the double cover branched at $h(t)=0$, whose function field is $\mathbb C(t)(s)$ with $s^2=h$. Then the substitution $(x,y)\mapsto (s^2x,s^3y)$ gives a birational isomorphism $J\times_{\mathbb P^1}C\sim K\times_{\mathbb P^1}C$. Let $B\to C$ be the relatively minimal regular model. Then there is a diagram

 \begin{figure}[h]
  \centering
\begin{tikzpicture}[x=1.25cm,y=1.25cm,>={Stealth[length=1.8mm]},line width=.45pt,
  every node/.style={inner sep=3pt}]
  \node (B) at (0,1) {$B$};
  \node (J) at (-1.3,0) {$J$};
  \node (K) at (1.3,0) {$K.$};
  \draw[->] (B) -- node[left=2pt,yshift=2.6pt] {$p_J$} (J);
  \draw[->] (B) -- node[right=2pt,yshift=2.6pt] {$p_K$} (K);
\end{tikzpicture}
  \caption{Quadratic twist}
  \label{fig:quadratic-twist}
\end{figure}
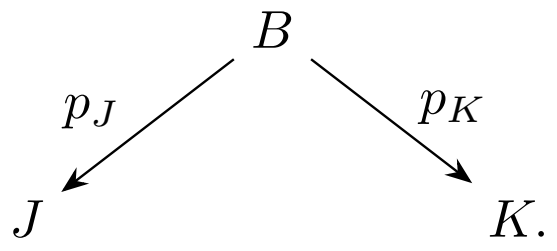
 
Both maps are rational maps. There are two involutions $\iota$ and $\iota'$ on $B$, such that the quotients $B/\iota$ and $B/\iota'$ are birational to $J$ and $K$, respectively. Moreover, let $j:B\to B$ be the fiberwise involution on the elliptic curve. Then we have the composition 
    \begin{equation}\label{eqn_iota'}
        \iota'=j\circ \iota=\iota\circ j.
    \end{equation}

\begin{lemma}\label{lemma_quadratic_twist_trans}
   There is an eigenspace decomposition of the transcendental Hodge structure
\begin{equation}
     T_{B,\mathbb Q}\cong T_{B,\mathbb Q}^{\iota=1}\oplus  T_{B,\mathbb Q}^{\iota=-1}.
\end{equation}
   Moreover, there are isomorphisms of (unpolarized) transcendental Hodge structures  
   \begin{equation}\label{eqn_B-transcendental}
       T_{B,\mathbb Q}^{\iota=1}\cong p_J^*T_{J,\mathbb Q},\  T_{B,\mathbb Q}^{\iota=-1}\cong p_K^*T_{K,\mathbb Q}.
   \end{equation}
   
\end{lemma}
\begin{proof}

   We look at the actions of these involutions on the space of holomorphic 2-forms $H^{2,0}(B)$. Since $B/j$ is a ruled surface, which supports no holomorphic 2-forms, we have that $H^{2,0}(B)$ equals the $(-1)$-eigenspace of $j$:
    \begin{equation}\label{eqn_j}
        H^{2,0}(B)=H^{2,0}(B)^{j=-1}.
    \end{equation}
    
We further decompose it into eigenspaces of $\iota$ and $\iota'$. Using the relations \eqref{eqn_iota'} and \eqref{eqn_j}, we have 
\begin{equation}\label{eqn_B-eigenspace}
    H^{2,0}(B)\cong H^{2,0}(B)^{\iota=1,\iota'=-1}\oplus H^{2,0}(B)^{\iota=-1,\iota'=1}.
\end{equation}
On $T_{B,\mathbb Q}$ the trace identities give
$p_J^*p_{J*}=1+\iota^*$ and $p_K^*p_{K*}=1+(\iota')^*$.

The identities also hold on
$H^{2,0}(B)$. Each invariant form is therefore the pullback of
half its trace, so \eqref{eqn_B-eigenspace} gives
\begin{equation}\label{eqn_B-H^{2,0}}
    H^{2,0}(B)\cong p_J^*H^{2,0}(J)\oplus p_K^*H^{2,0}(K).
\end{equation}

By \eqref{eqn_j} and Lemma~\ref{lemma_trans-irreducible}, the
$(-1)$-eigenspace of $j^*$ contains $T_{B,\mathbb Q}$. Hence
$(\iota')^*=-\iota^*$ on this space. The two trace identities
identify the images of $p_J^*$ and $p_K^*$ with the $+1$ and $-1$
eigenspaces of $\iota^*$, respectively, proving
\eqref{eqn_B-transcendental}.
\end{proof}

\section{The dihedral cover}\label{sec_dihedal_conver}
In this section, we construct a natural branched double cover $W$ for a general elliptic-elliptic surface. We show that $W$ admits a dihedral group action, and we study the geometry of the intermediate quotients.

Throughout this section, we assume $S\to E$ is a general elliptic-elliptic surface. In particular, $S$ has $12\I_1$ fibers and is isomorphic to its Weierstrass model \eqref{eq:S_2}. We keep the notation of Section \ref{sec_Weierstrass}, and we denote by $k=\mathbb C(x,u)$ the function field of $\mathbb P^2$. 

\subsection{The first bi-double covers}
We denote $S_+=S$ and let $S_-$ be defined as follows
\begin{equation}\label{eqn_S-}
    S_-:v^2=g,\ z^2=f-v\ell.
\end{equation}
Sending $v$ to $-v$ and identifying $y$ with $z$ gives an isomorphism $S_+\cong S_-$ which induces the involution on the base curve $(E,o)$. We interpret the two surfaces as two branched double covers of the same elliptic ruled surface as follows.

The fiberwise involution $y\mapsto -y$ induces a branched double cover 
\begin{displaymath}S_+\to R,\end{displaymath}
where $R$ is an elliptic ruled surface over the same base $(E,o)$ and $R\cong \mathbb P_E(\mathcal O_E\oplus\mathcal O_E(2o))$ \cite[III.2]{miranda1989the-basic-theory}.
The branch locus $\Sigma\cup C_+$ is the union of the section at infinity $\Sigma$ and a trisection $C_+$. On the other hand, the elliptic ruled surface has a natural involution induced by $\iota: R\to R$, $v\mapsto -v$. Then the reflection image $C_-:=\iota(C_+)$
is another trisection, and \begin{displaymath}S_-\to R\end{displaymath} is the double cover branched along $\Sigma\cup C_-$.

\begin{definition}\normalfont
    We define $W$ to be the normalization of the fiber product $S_+\times_R S_-$. 
\end{definition}

\begin{proposition}\label{prop_W_bidouble}
 $W$ is a smooth projective surface fibered over $E$, with general fiber a genus-four curve. In an affine chart, $W$ has an equation 
    \begin{equation}\label{eqn_W}
        W: v^2=g,\ y^2=f+v\ell,\ z^2=f-v\ell.
    \end{equation}
\end{proposition}
\begin{proof}
This follows by the standard theory of abelian covers, cf.
  \cite{pardini1991abelian-covers}.  For general choice of $F$
  and $L$ the two trisections $C_+$ and $C_-$ in $R$ are smooth and intersect
  transversely. Then the associated $\mu_2\times \mu_2$-cover
  over these points locally has equations $y^2=r$, $z^2=s$ and so is
  smooth.  Along $\Sigma$ the two covers have the same branch divisor. Locally the fiber product has equation $y_1^2=z_1^2$, and its normalization separates the two branches. Hence $W$ is smooth there as well. The double cover $W\to S_+$ is branched along the inverse image of $C_-$ in $S_+$, which is a smooth sextisection. Let $g$ be the genus of the general fiber of $W\to S_+\to E$. Then by Riemann--Hurwitz, $2g-2=0+6$. Hence $g=4$. The equation of $W$ follows from \eqref{eq:S_2} and \eqref{eqn_S-}.
\end{proof}

Consequently, the surface $W$ admits a $\mu_2\times \mu_2$ action, which has generators
\begin{equation}\label{eqn_sigma_c}
\sigma:(y,z)\mapsto (y,-z),\ \textup{and}\ c:(y,z)\mapsto (-y,-z). 
\end{equation} 
Then $S_+\cong W/\sigma$, and $S_-\cong W/(c\sigma)$. We denote by $q_S:W\to S$ the quotient map by $\sigma$. The third quotient \begin{displaymath}Z_c=W/(c)\end{displaymath}
is a double cover of $R$ branched along $C_+\cup C_-$, and has an ordinary double point over each point of $C_+\cap C_-$. Its function field is generated by  $yz$ over $\mathbb C(R)$ where
\begin{equation}\label{eqn_Zc}
 (yz)^2=(f+vl)(f-vl)=f^2-g\ell^2=d.   
\end{equation}
 Together with the two projections to $S_+$ and $S_-$, this gives the following commutative diagram.
     \begin{figure}[h]
  \centering
\begin{tikzpicture}[x=1.25cm,y=1.25cm,>={Stealth[length=1.8mm]},line width=.45pt,
  every node/.style={inner sep=3pt}]
  \node (W) at (0,1) {$W$};
  \node (S+) at (-1.3,0) {$S_+$};
  \node (Zc) at (0,0) {$Z_c$};
  \node (S-) at (1.3,0) {$S_-$};
  \node (R) at (0,-1) {$R$.};
  \node (P2) at (0,-2) {$\mathbb P^2$.};
  \draw[->] (W) -- node[left=2pt,yshift=2.6pt] {$/\sigma$} (S+);
  \draw[->] (W) -- node[right=2pt,yshift=2.6pt] {$/c\sigma$} (S-);
   \draw[->] (W) -- node[right=1pt] {$/c$} (Zc);
  \draw[->] (S-) -- node[below] {$/c$} (R);
   \draw[->] (Zc) -- node[right=1pt] {$/\sigma$} (R);
   \draw[->] (S+) -- node[below] {$/c$} (R);
    \draw[->] (R) -- node[right=1pt] {$/\iota$} (P2);
\end{tikzpicture}
  \caption{The first bi-double cover.}
  \label{fig:bi-double}
\end{figure}
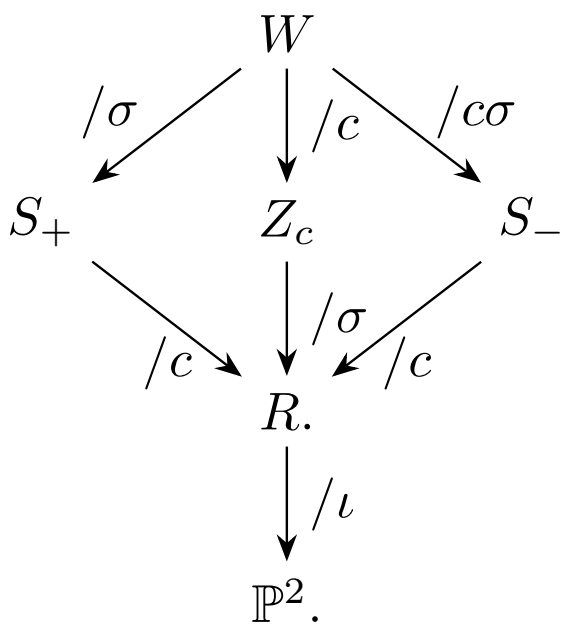

All arrows above $R$ are branched double covers, and all surfaces above $R$ are fibered over the same elliptic curve $(E,o)$. The bottom arrow is defined as follows. Recall that $P=[1:0:0]$, and let $\mathbb F_1$ be the first Hirzebruch surface arising as blowup of $\mathbb P^2$ at $P$, which is a $\mathbb P^1$-bundle over $\mathbb P_u^1$. Note that $\mathcal O_E(2o)$ is the pullback of $\mathcal O_{\mathbb P^1_u}(1)$ under $E\to\mathbb P^1_u$. Hence the ruled surface $R$ is the base change of $\mathbb F_1$ by this double cover, and $R/\iota\cong \mathbb F_1$. The composition $ R\to\mathbb F_1\to \mathbb P^2$ is given by $[x:u:1]$ in the affine chart. It contracts the section $\Sigma$ to the point $P$, and it is branched along the four lines through $P$.

\subsection{The second bi-double cover} 
There is another involution on $W$ which induces the involution $\iota$ on $E$ and exchanges the two factors of the fiber product, followed by fiberwise inversion on both factors. In coordinates it is given by
\begin{equation}\label{eqn_tau}
   \tau(v,y,z)=(-v,-z,-y).
\end{equation}
Note that $\tau$ commutes with $c$ and it induces the involution $\iota$ on $R$. So $\tau$ and $c$ generate a second $\mu_2\times \mu_2$ action on $W$.

Subtracting the two equations in \eqref{eqn_W} gives
\begin{displaymath}(y-z)(y+z)=2v\ell.\end{displaymath}
Note that both $y-z$ and $(y+z)/(2v)$ are invariant under $\tau$. If we fix the value of $(y+z)/(2v)$, then $y-z$ becomes linear in $x$ and $u$. This motivates our choice of the parameter
\begin{equation}\label{eqn_w}
    w=\frac{y+z}{2v}=\frac{\ell}{y-z}.
\end{equation}
The function $w$ is invariant under $\tau$, and $c$ sends $w$ to $-w$. Hence the function $t=w^2$ is invariant under both $\tau$ and $c$. The function $w$ defines a fibration $W\to \mathbb P^1_w$. This fibration is ``perpendicular'' to the fibration in Proposition \ref{prop_W_bidouble}. This subsection is devoted to understanding the induced fibration on the quotient $W/\tau$ and the further quotients. 

\begin{lemma}\label{lemma_gt^2}
    The functions $x,u,t$ on $W$ satisfy the equation
\begin{equation}\label{eqn_t}
    gt^2-ft+\frac{l^2}{4}=0.
\end{equation}
    Moreover, the fixed fields of $\tau$ and of $\langle \tau,c\rangle$ are $\mathbb C(W)^{\tau}=k(w)$ and $\mathbb C(W)^{\langle \tau,c\rangle}=k(t)$, respectively.
\end{lemma}
\begin{proof}
    By \eqref{eqn_W} and \eqref{eqn_Zc}, we have $y^2+z^2=2f$ and $(yz)^2=d$. Hence 
    \begin{equation}\label{eqn_t_2}
        t=\frac{(y+z)^2}{4v^2}=\frac{f+yz}{2g}.
    \end{equation}
Therefore $(2gt-f)^2=d=f^2-gl^2$, which is equivalent to \eqref{eqn_t}.

Next we identify the fixed fields. Solving for the two coordinates gives  
$y=vw+\frac{\ell}{2w}, z=vw-\frac{\ell}{2w}.$
So $\mathbb C(W)$ is generated by $v$ over $k(w)$, and it has degree at most two. Since $\tau$ negates $v$, this shows that $\mathbb C(W)^{\tau}=k(w)$. Finally, $c$ acts on $k(w)$ by sending $w$ to $-w$, so its fixed field is $k(w^2)=k(t)$.
\end{proof}

Now we homogenize the equation \eqref{eqn_t}. Let $\bar{X}$ be the hypersurface of bidegree $(3,2)$ in $\mathbb P^2_{[X:U:Z]}\times\mathbb P^1_{[T_0:T_1]}$ given by
\begin{equation}\label{eq:plane-K3}
 \overline X\colon\quad
 GT_0^2-FT_0T_1+\tfrac14 ZL^2T_1^2=0,\qquad t=T_0/T_1.
\end{equation}

\begin{proposition}\label{prop:X-pencil}
The quotient $W/\langle\tau,c\rangle$ is birational to the hypersurface $\bar{X}$ via the functions $x,u,t$. Moreover the following holds.
\begin{enumerate}
    \item The first projection $\bar X\to\mathbb P^2$ is a double cover branched along the sextic
\begin{equation}\label{eq:double-K3}
 D=F^2-ZGL^2=0,
\end{equation}
whose only singularities are three nodes at the points $F=L=0$. In particular, the minimal resolution $X$ of $\bar{X}$ is a K3 surface. The covering involution is induced by $\sigma$.
\item The second projection induces a genus one fibration $X\to \mathbb P^1_t$, whose fiber over a general point $t$ is the plane cubic
\begin{equation}\label{eqn_Ct}
    C_t:\ F-tG-\frac{ZL^2}{4t}=0.
\end{equation}
The fiber over $t=\infty$ is the union of the three concurrent lines $G=0$, of type $\IV$. The fiber over $t=0$ is of type $\I_0^*$. It consists of the line $L=0$ with multiplicity two, the line $Z=0$, and the three exceptional curves over the nodes.
\end{enumerate}

\end{proposition}
\begin{proof}
The birationality follows from Lemma~\ref{lemma_gt^2}: homogenizing \eqref{eqn_t} gives \eqref{eq:plane-K3}.

We first check the singularities of $\bar X$. We claim that $\bar X$ has exactly three singular points, all ordinary double points, at $F=L=0$ in the fiber over $t=0$. As $F$ varies, $\bar X$ moves in a linear system whose base points lie over $t=0$ and $t=\infty$. So $\bar X$ is smooth elsewhere by Bertini's theorem. Over $t=\infty$ the fiber is $G=0$, singular only at $P$, where the derivative of \eqref{eq:plane-K3} in $1/t$ is $-F(P)=-1$; so $\bar X$ is smooth there. Near $t=0$ the equation reads $t(F-tG)=\frac14 ZL^2$. For general data it is singular exactly at the three points $F=L=0$, which avoid $Z=0$, and in the local coordinates $t,\,F-tG,\,L$ each is an ordinary double point.

For part (1), the equation \eqref{eq:plane-K3} is quadratic with respect to $T_0$ and $T_1$, and the three coefficients $F,-G,-\frac{ZL^2}{4}$ have no common zero. So the first projection is a double cover branched along the discriminant \eqref{eq:double-K3}. In the affine chart it is $(yz)^2=d$ by \eqref{eqn_t_2}, so the covering involution is induced by $\sigma$. A double plane is singular exactly over the singular points of its branch curve, with an ordinary double point over a node. So by the claim the sextic has exactly three nodes, at $F=L=0$, and $X$ is a K3 surface \cite[V.22]{barth2004compact-complex}.

For part (2), dividing \eqref{eq:plane-K3} by $-T_0T_1$ gives \eqref{eqn_Ct}. By the claim the general fiber is a smooth cubic. The fiber over $t=\infty$ is $G=0$: three lines through $P$, along which $\bar X$ is smooth. This is type $\IV$. The fiber over $t=0$ is $ZL^2=0$, that is $m+2\ell$, and the three double points lie on $\ell$ but not on $m$. Resolving them adds the three exceptional curves, each with multiplicity one, since $t$ vanishes to order one on each. So the fiber is $m+2\ell+a_1+a_2+a_3$, of type $\I_0^*$.
\end{proof}

Now we describe the quotient by $\tau$. By Lemma \ref{lemma_gt^2}, $W/\tau$ is birational to the base change of $X\to \mathbb P^1_t$ via the double cover $\mathbb P^1_w\to \mathbb P^1_t$, $t=w^2$. Let $Y\to \mathbb P^1_w$ be the relatively minimal regular model of this base change. It is a genus-one fibration, and its fiber over a general point $w$ is the plane cubic $C_{w^2}$. We denote by $q_Y:W\dashrightarrow Y$ the composition of the quotient map $W\to W/\tau$ and the birational map $W/\tau\dashrightarrow Y$. Note that the involution $c$ commutes with $\tau$, so it induces an involution $\iota_Y$ on $Y$ that sends $w$ to $-w$, and $Y\dashrightarrow X$ is the corresponding rational double cover.

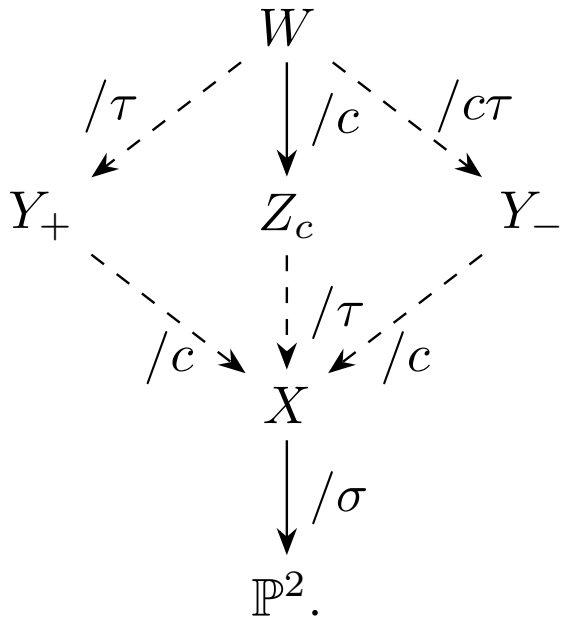
\begin{figure}[h]
  \centering
\begin{tikzpicture}[x=1.25cm,y=1.25cm,>={Stealth[length=1.8mm]},line width=.45pt,
  every node/.style={inner sep=3pt}]
  \node (W) at (0,1) {$W$};
  \node (Y+) at (-1.3,0) {$Y_+$};
  \node (Zc) at (0,0) {$Z_c$};
  \node (Y-) at (1.3,0) {$Y_-$};
  \node (X) at (0,-1) {$X$};
  \node (P) at (0,-2) {$\mathbb P^2$.};
  \draw[->,dashed] (W) -- node[left=2pt,yshift=2.6pt] {$/\tau$} (Y+);
  \draw[->,dashed] (W) -- node[right=2pt,yshift=2.6pt] {$/c\tau$} (Y-);
   \draw[->] (W) -- node[right=1pt] {$/c$} (Zc);
  \draw[->,dashed] (Y-) -- node[below] {$/c$} (X);
   \draw[->,dashed] (Zc) -- node[right=1pt] {$/\tau$} (X);
   \draw[->,dashed] (Y+) -- node[below] {$/c$} (X);
  \draw[->] (X) -- node[right=1pt] {$/\sigma$} (P);
\end{tikzpicture}
  \caption{The second bi-double cover. The dashed arrows are rational maps.}
  \label{fig:bi-double-2}
\end{figure}

Similarly, we set $w_\pm=(y\pm z)/(2v)$ and $Y_+=Y$, and we let $Y_-$ be the relatively minimal regular model of $W/\langle c\tau\rangle$ over $\mathbb P^1_{w_-}$. Note that $\sigma\tau\sigma=c\tau$ and $\sigma$ interchanges $w_+$ and $w_-$. Thus $\sigma$ identifies the two quotients and their fibrations, and we have $Y_+\cong Y_-$. Now we have the commutative diagram of rational double covers in Figure \ref{fig:bi-double-2}.

\subsection{The dihedral cover}
The two pairs of commuting involutions $\sigma,c$ and $\tau,c$ give the two bi-double covers $W\to R$ and $W\dashrightarrow X$, respectively. Both $R$ and $X$ map to $\mathbb P^2$ with degree two: the first map is branched along the four lines $ZG=0$, and the second one is branched along the sextic $D=0$. We now put these two covers together.

\begin{proposition}
The involutions $\sigma$ and $\tau$ generate a group of automorphisim of $W$ isomorphic to the dihedral group $D_8$ of order eight, whose center is generated by $c$. The morphism $W\to\mathbb P^2$ given by $[x:u:1]$ in the affine chart is generically Galois with group $D_8$. It gives the Galois closure of $S\to\mathbb P^2$.
\end{proposition}
\begin{proof}
Put $\rho=\sigma\circ\tau$. Then
\begin{displaymath}
  \rho(v,y,z)=(-v,-z,y),\qquad
  \rho^2(v,y,z)=(v,-y,-z).
\end{displaymath}
Thus $\rho^2=c$ and $\rho$ has order four. Moreover, $\sigma\rho\sigma=\rho^{-1}$. It follows that $\sigma$ and $\tau$ generate a dihedral group of order eight. They fix $k=\mathbb C(x,u)$ and $[\mathbb C(W):k]=4\cdot 2=8$. Finally, the two conjugate fields $k(v,y)$ and $k(v,z)$ generate $\mathbb C(W)$.
\end{proof}

The group $D_8$ has ten subgroups. Nine of them correspond to the surfaces in Figures \ref{fig:bi-double} and \ref{fig:bi-double-2}, and the remaining one is the cyclic group $\langle\rho\rangle$ of order four. The cyclic quotient $\bar Q=W/\langle\rho\rangle$ has affine equation $(vyz)^2=gd$, because $\rho$ negates $v$ and $yz$. Let $Q$ be its minimal resolution. 

\begin{figure}[htbp]
\centering
\begin{tikzpicture}[
  >={Stealth[length=2mm]},
  every node/.style={align=center,inner sep=4pt},
  every path/.style={line width=.45pt}]
\node (W) at (0,2.85) {$W$\\$\scriptstyle\{1\}$};
\node (Sp) at (-5.2,1.0) {$S_+$\\$\scriptstyle\langle \sigma\rangle$};
\node (Sm) at (-2.6,1.0) {$S_-$\\$\scriptstyle\langle c\sigma\rangle$};
\node (Zc) at (0,1.0) {$Z_c$\\$\scriptstyle\langle c\rangle$};
\node (Yp) at (2.6,1.0) {$Y_+$\\$\scriptstyle\langle \tau\rangle$};
\node (Ym) at (5.2,1.0) {$Y_-$\\$\scriptstyle\langle c\tau\rangle$};
\node (R) at (-3.9,-1.2) {$R$\\$\scriptstyle\langle \sigma,c\rangle\simeq \mu_2^2$};
\node (Q) at (0,-1.2) {$Q$\\$\scriptstyle\langle \rho\rangle\simeq \mu_4$};
\node (X) at (3.9,-1.2) {$X$\\$\scriptstyle\langle \tau,c\rangle\simeq \mu_2^2$};
\node (P) at (0,-3.02) {$\bP^2$\\$\scriptstyle D_8$};
\foreach \target in {Sp,Sm,Zc}
    \draw[->] (W)--(\target);
\foreach \target in {Yp,Ym}
    \draw[->,dashed] (W)--(\target);
\foreach \source in {Sp,Sm}
    \draw[->] (\source)--(R);
\foreach \source in {Yp,Ym,Zc}
    \draw[->,dashed] (\source)--(X);
\draw[->] (Zc)--(R);
\draw[->,dashed] (Zc)--(Q);
\foreach \source in {R,Q,X}
    \draw[->] (\source)--(P);
\end{tikzpicture}
\caption{Intermediate quotients of the dihedral cover $W/\mathbb P^2$. All maps have degree two. Solid arrows denote morphisms and dashed arrows denote rational maps.}
\label{fig:all-quotients}
\end{figure}
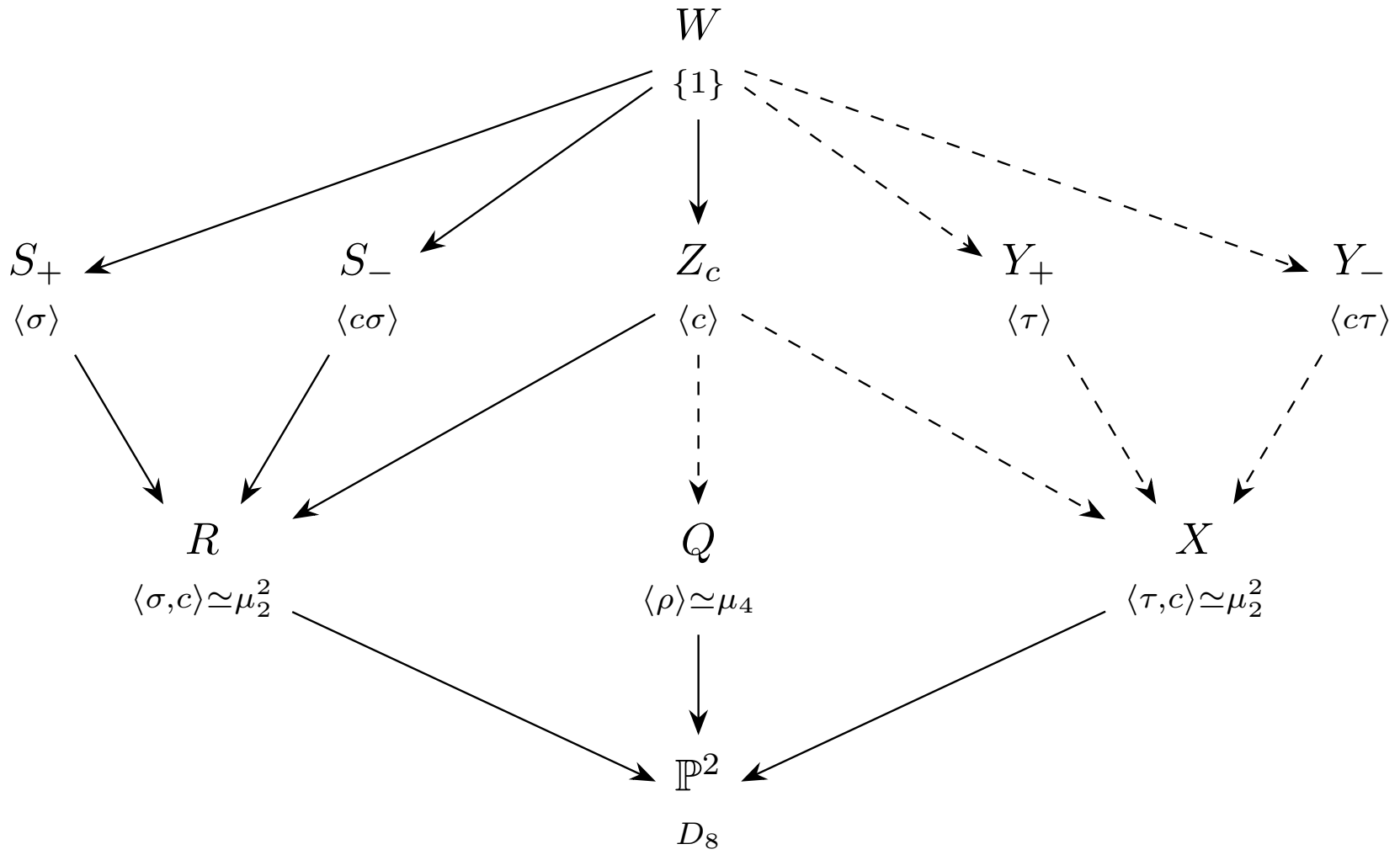

Now we merge Figures \ref{fig:bi-double} and \ref{fig:bi-double-2} together along the branch $W\to Z_c$ and the common bottom $\mathbb P^2$, and we add $Q$ in the middle. The result is in Figure~\ref{fig:all-quotients}. The corresponding intermediate fields of $\mathbb C(W)/k$ are listed in Table~\ref{tab:quot-fields}. Indeed, in each case the listed functions are invariant under $H$, and they generate an extension of $k$ of the right degree.

\begin{table}[htbp]
\centering
\small\normalfont\renewcommand{\arraystretch}{1.16}
\begin{tabular}{@{}llllll@{}}
\toprule
$H$&$\C(W)^H$&Birational quotient&$p_g$&$q$&Type\\
\midrule
  $\{1\}$&$k(v,y,z)$&$W$&$8$&$1$&General type\\
  \midrule
$\langle \sigma\rangle$&$k(v,y)$&$S_+=S:\ y^2=f+v\ell$&$1$&$1$&Elliptic over $E$\\
$\langle c\sigma\rangle$&$k(v,z)$&$S_-\simeq S:\ z^2=f-v\ell$&$1$&$1$&{Elliptic over $E$}\\
$\langle c\rangle$&$k(v,yz)$&$Z_c:\ v^2=g,\
                               (yz)^2=d$&$6$&$1$&General type\\
$\langle  \tau\rangle$&$k(w_+)$&$Y_+=Y:      \ w_+^2=(f+yz)/(2g)$&$2$&$0$&Genus one over $\bP^1$\\
$\langle c\tau\rangle$&$k(w_-)$&$Y_-\simeq Y:\ w_-^2=(f-yz)/(2g)$&$2$&$0$&{Genus one over $\bP^1$}\\
\midrule
  $\langle \sigma,c\rangle$&$k(v)$&$R:\ v^2=g$&$0$&$1$&Ruled over $E$\\
$\langle \rho\rangle$&$k(vyz)$&$Q:\ (vyz)^2=gd$&$5$&$0$&General type\\
$\langle \tau,c\rangle$&$k(yz)$&$X:\ (yz)^2=d$&$1$&$0$&K3 surface\\
\midrule
  $D_8$&$k=\bC(x,u)$&$\bP^2$&$0$&$0$&Rational\\
\bottomrule
\end{tabular}
  \smallskip
  \caption{Fixed fields and invariants of smooth projective models. Here $k=\mathbb C(x,u)$.}
  \label{tab:quot-fields}
\end{table}

We make precise the surfaces and the maps in Figure~\ref{fig:all-quotients}. For subgroups $H\subset H'$ of $D_8$, the quotients $W/H$ and $W/H'$ are normal projective surfaces, and the natural map $W/H\to W/H'$ is a finite morphism. The quotients $S_\pm$ and $R$ are smooth, and $Z_c$ has only ordinary double points. For the other subgroups, the figure does not show the quotient $W/H$ itself, but the smooth surfaces $Y_\pm$, $X$ and $Q$ defined above, which are birational to it, and it shows $\mathbb P^2$ in place of $W/D_8\cong \mathbb F_1$. Consequently, the dashed arrows are only rational maps. Each of them is the composition of a finite quotient map and a birational map, and this is all we need in Section \ref{sec:hodge-correspondence}.

The invariants $p_g$ and $q$ in Table \ref{tab:quot-fields} follow from the formulas for double covers \cite[V.22]{barth2004compact-complex} applied to $Z_c\to R$, and from the decomposition of $H^{2,0}(W)$ and $H^{1,0}(W)$ into the characters of $\mu_2\times \mu_2$ for the three bi-double covers $W\to R$, $W\dashrightarrow X$ and $Z_c\dashrightarrow \mathbb P^2$ in Figure \ref{fig:all-quotients}. Note that $p_g(Y)=2=p_g(X)+p_g(S)$. One of the two holomorphic 2-forms on $Y$ comes from $X$, and we will see in Lemma \ref{lemma_corr_W} that the other one comes from $S$.

\section{The Hodge correspondence}
\label{sec:hodge-correspondence}
In this section, we show Theorem \ref{intro_thm_HodgeIsometry}. We begin by constructing the associated K3 surface for a general elliptic-elliptic surface.

\begin{theorem}\label{thm_ass_K3}
    For a general elliptic-elliptic surface $S$, the associated K3 surface $K$ is constructed in the following three steps:
\begin{enumerate}
    \item Use the Weierstrass equation of $S\to E$ to construct the K3 surface with a genus-one fibration $X\to \mathbb P^1$, whose birational model is an anti-canonical divisor in $\mathbb P^2\times \mathbb P^1$ (cf. \eqref{eq:plane-K3}).
    \item Take the Jacobian fibration $J\to\mathbb P^1$ of $X\to\mathbb P^1$, which has two distinguished fibers of types $\I_0^*$ and $\IV$.
    \item Take the quadratic twist of $J$ at the two distinguished fibers. The resulting elliptic K3 surface $K\to\mathbb P^1$, which has a distinguished $\II^*$ fiber, is the associated K3 surface of $S$.
\end{enumerate}
\end{theorem}

We construct a correspondence $Z$ between a general $S$ and the proposed K3 surface $K$. Using the dihedral action on $H^2(W)$, we show that $\frac{1}{6}[Z]_*$ induces a rational Hodge isometry between their transcendental Hodge structures $T_{S}\to T_{K}$. Then we show it is an integral Hodge isometry using a monodromy argument. Hence $K$ is the associated K3 surface. In particular, Theorem \ref{thm_ass_K3} follows from Theorem \ref{thm:main-hodge}. Finally, a specialization argument extends the correspondence to all smooth elliptic-elliptic surfaces $S$.

\subsection{Geometric correspondence}
We see from Proposition \ref{prop:X-pencil} that the elliptic K3 surface $X\to \mathbb P^1_t$ has two distinguished fibers of types $\I_0^*$ at $t=0$ and $\IV$ at $t=\infty$. The pullback of a general line in $\mathbb P^2$ is a trisection $H\subset X$. It restricts to a degree-three line bundle $L_t$ on a general fiber $C_t$. Let $J:=J(X)$ denote the associated Jacobian fibration. Then there is a canonical map 
\begin{displaymath}\varphi_X:X\dashrightarrow J=\Pic^0(X/\mathbb P^1), \ x\mapsto \mathcal O_{C_t}(3x)\otimes L_t^{-1}.\end{displaymath}

The map $Y\dashrightarrow X$ is the rational double cover induced by the base change $t=w^2$. Similarly, there is a rational map $Y\dashrightarrow J(Y)$. Then we have the following commutative diagram:

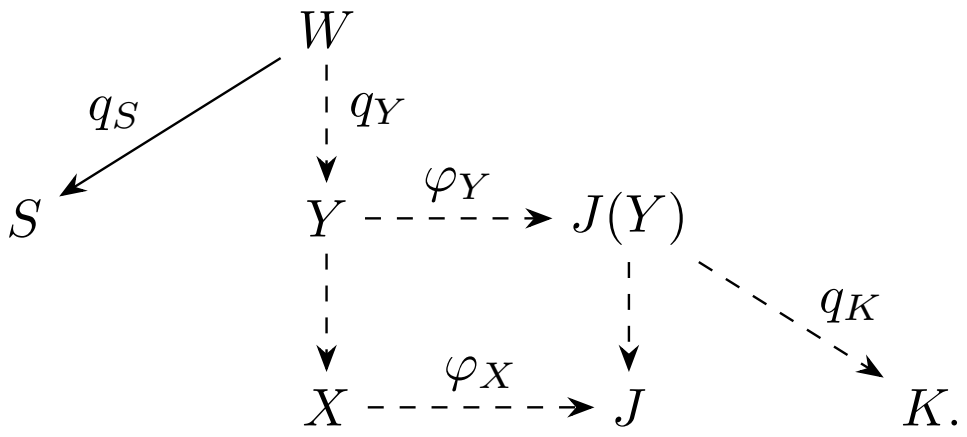
\begin{figure}[h]
  \centering
\begin{tikzpicture}[x=1.25cm,y=1.25cm,>={Stealth[length=1.8mm]},line width=.45pt,
  every node/.style={inner sep=3pt}]
  \node (W) at (1,1) {$W$};
  \node (S) at (-0.6,0) {$S$};
  \node (Y) at (1,0) {$Y$};
  \node (JY) at (2.6,0) {$J(Y)$};
  \node (X) at (1,-1) {$X$};
  \node (J) at (2.6,-1) {$J$};
  \node (K) at (4.2,-1) {$K.$};
  \draw[->] (W) -- node[left=2pt,yshift=2.6pt] {$q_S$} (S);
  \draw[->,dashed] (W) -- node[right=1pt,yshift=2.6pt] {$q_Y$} (Y);
  \draw[->,dashed] (Y) -- node[above] {$\varphi_Y$} (JY);
  \draw[->,dashed] (X) -- node[above] {$\varphi_X$} (J);
  \draw[->,dashed] (Y) -- node[left] {} (X);
  \draw[->,dashed] (JY) -- node[right=2pt,yshift=2.6pt] {$q_K$} (K);
  \draw[->,dashed] (JY) -- node[left] {} (J);
\end{tikzpicture}
  
  \caption{Correspondence between $S$ and $K$}
  \label{fig:S-to-K}
\end{figure}

The dashed arrows are rational dominant maps between smooth projective surfaces. We use a portion of the diagram \ref{fig:all-quotients} that involves $S=S_+$, $W$, $Y=Y_{+}$, and $X$. In particular, the maps $q_S,q_Y$ are the double covers given by the involutions $\sigma,\tau$. The middle square is induced from the associated rational maps $\varphi_X$, $\varphi_Y$ to the associated Jacobian fibrations and the base change $t=w^2$. The right-hand side is the quadratic twist diagram \ref{fig:quadratic-twist} obtained by twisting $J\to \mathbb P^1$ at the two distinguished fibers. In particular, let $\iota_J$ denote the corresponding deck involution on $J(Y)$ that induces the quotient $J(Y)\dashrightarrow J$, and $j$ the fiberwise involution. Then $q_K$ is the quotient by the involution $\iota_J\circ j$.

We compare the periods of $S$ and $K$ using the diagram \ref{fig:S-to-K}.

\begin{lemma}
  For a general elliptic-elliptic surface $S$, the surface $K$ is a K3
  surface with a section and with a fiber of type $\II^*$ over $t=\infty$.
\end{lemma}

\begin{proof}
  By Proposition \ref{prop:X-pencil}, $X$ has fibers of types $\I_0^*$ and
  $\IV$ over $t=0$ and $t=\infty$, respectively. It is
  well known that the types of fibers different from $m\I_0$ do not
  change when taking the Jacobian \cite[Theorem 4.3.20]{cossec2025enriques-surfaces1}.  Since $X$ is a K3 surface, so is
  $J$, which has a section. From Section \ref{sec_quadratic_twist}, we know that under a quadratic
  twist the fibers transform as $\I_0^* \to \I_0$ and
  $\IV \to \II^*$, and that in this case the Euler characteristics of
  the elliptic surfaces $J$ and $K$ are the same. So $K$ is an
  elliptic K3 surface with a section and a fiber of type $\II^*$.
\end{proof}

\begin{remark}\normalfont\label{rmk_fibers}
In addition, $Y\dashrightarrow X$ is the quadratic base change branched at the $\I_0^*$ and $\IV$ fibers. The two fibers become $\I_0$ and $\IV^*$, respectively. Away from the branch points each fiber occurs twice. Thus
$e(Y)=2(24-6-4)+8=36$, so $\chi(\mathcal O_Y)=3$ and $p_g(Y)=2$. The same computation applies
to $J(Y)$, the quadratic base change of $J$. Both base changes have Euler defect
$\delta=1$ in the notation of \cite[Lemma~5.3]{arapura2026failure-invariant}. Hence, we have the following summary of the singular fibers for the five genus-one fibrations over $\mathbb P^1$:

\begin{displaymath}
 \begin{array}{lccc}
 \toprule
 &0&\infty&\text{elsewhere}\\
 \midrule
 X,\ J & \I_0^* & \IV & 14\I_1\\
 Y,\ J(Y) & \I_0 & \IV^* & 28\I_1\\
 K & \I_0 & \II^* & 14\I_1\\
 \bottomrule
 \end{array}
\end{displaymath}

Note that $X,J$ and $K$ are fibered over the same $\mathbb P^1_t$; $Y$ and $J(Y)$ are fibered over the same $\mathbb P^1_w$.
\end{remark}

\subsection{The dihedral action on $H^2(W,\mathbb Q)$}\label{sec:dihedral-H2}
In Section \ref{sec_dihedal_conver}, we showed that the surface $W$ admits an action of the dihedral group $D_8$, which is generated by the involutions $\sigma$ and $\tau$. It induces an action on the second cohomology $H^2(W,\mathbb Q)$. Recall that the two maps $q_S$ and $q_Y$ out of $W$ in Figure~\ref{fig:S-to-K} are the quotients by $\sigma$ and $\tau$, respectively. In this subsection, we use the dihedral action to study the correspondence $q_{Y*}q_S^*$ on the transcendental Hodge structures.

We will use the following standard fact. For a subgroup $H\subset D_8$, the pullback identifies the rational cohomology of the quotient with the invariant part
\begin{equation}\label{eqn_invariant_part}
    H^i(W/H,\mathbb Q)\cong H^i(W,\mathbb Q)^H.
\end{equation}
Indeed, the quotient map is finite, and averaging over $H$ identifies the invariant part of the direct image of the constant sheaf with the constant sheaf on the quotient.

Let $H^2_{prim}(S,\mathbb Q)$ be the orthogonal complement of the section and the fiber in $H^2(S,\mathbb Q)$ (cf. \eqref{eqn_framing}). We set
\begin{displaymath}V:=q_S^*H^2_{prim}(S,\mathbb Q)\subset H^2(W,\mathbb Q),\end{displaymath}
and we denote by $H^2(W,\mathbb Q)^{c=-1}$ the $(-1)$-eigenspace of the central involution $c$.

\begin{lemma}\label{lemma_dihedral_H2}
    There is an orthogonal decomposition
\begin{equation}\label{eq:dihedral-primitive}
 H^2(W,\mathbb Q)^{c=-1}=V\oplus \tau^*V,
\end{equation}
where $\sigma^*$ acts by $1$ on $V$ and by $-1$ on $\tau^*V$. In particular, we have $(\tau^*a,b)_W=0$ for all $a,b\in V$.
\end{lemma}
\begin{proof}
    Since $S=W/\sigma$, the $\sigma$-invariant part of $H^2(W,\mathbb Q)$ is $q_S^*H^2(S,\mathbb Q)$ by \eqref{eqn_invariant_part}. The involution $c$ commutes with $\sigma$ and descends to the fiberwise involution on $S$, whose quotient is the ruled surface $R$ (cf. Figure~\ref{fig:bi-double}). Since $R$ has second Betti number two, the $c$-invariant part of $H^2(S,\mathbb Q)$ is spanned by the classes of the section and the fiber. Hence $c$ acts by $-1$ on the orthogonal complement $H^2_{prim}(S,\mathbb Q)$. This shows that $V$ is the $\sigma$-invariant part of $H^2(W,\mathbb Q)^{c=-1}$.

    On the other hand, we have $\tau\sigma\tau=c\sigma$ by \eqref{eqn_sigma_c} and \eqref{eqn_tau}. Hence $\tau^*\sigma^*\tau^*=-\sigma^*$ on $H^2(W,\mathbb Q)^{c=-1}$, so $\tau^*$ exchanges the two eigenspaces of $\sigma^*$ there. Consequently, the $(-1)$-eigenspace of $\sigma^*$ is $\tau^*V$. Finally, the two eigenspaces are orthogonal because $\sigma^*$ preserves the intersection pairing.
\end{proof}

Now we pass to the quotient $Y$. Since the involution $c$ commutes with $\tau$, it induces an involution $\iota_Y$ on $Y$ that sends $w$ to $-w$ (cf. Figure \ref{fig:bi-double-2}). It is the involution of the rational double cover $Y\dashrightarrow X$, and it satisfies
\begin{equation}\label{eqn_iota_Y}
    q_Y\circ c=\iota_Y\circ q_Y.
\end{equation}

\begin{lemma}\label{lemma_corr_W}
    The correspondence
    \begin{displaymath}C=q_{Y*}q_S^*:T_{S,\mathbb Q}\to T_{Y,\mathbb Q}\end{displaymath}
    multiplies the pairing by two, i.e.,
    \begin{equation}\label{eqn_C_pairing}
        (Ca,Cb)_Y=2(a,b)_S,\ \ a,b\in T_{S,\mathbb Q}.
    \end{equation}
    In particular, $C$ is injective. Moreover, the image of $C$ lands in $T_{Y,\mathbb Q}^{\iota_Y=-1}$.
\end{lemma}
\begin{proof}
The rational map $q_Y$ is the composition of the quotient map $\pi:W\to W/\tau$ and a birational map. For the quotient map we have $\pi^*\pi_*=1+\tau^*$. Since the exceptional classes introduced by resolving the birational map are algebraic, it follows that $q_Y^*q_{Y*}=1+\tau^*$ on $T_{W,\mathbb Q}$. Then by adjunction, we have
\begin{displaymath}C^{\dagger}C=q_{S*}(1+\tau^*)q_S^*=2\textup{Id},\end{displaymath}
where $C^{\dagger}=q_{S*}q_Y^*$ is the adjoint of $C$. Here the term involving $\tau^*$ vanishes because $\tau^*q_S^*a$ pairs to zero with every element in $q_S^*T_{S,\mathbb Q}$ by Lemma \ref{lemma_dihedral_H2}. This shows \eqref{eqn_C_pairing}. In particular, $C$ is injective.

Finally, $c^*$ acts by $-1$ on $V$, which contains $q_S^*T_{S,\mathbb Q}$. Hence by \eqref{eqn_iota_Y}, $\iota_Y^*$ acts by $-1$ on the image of $C$.
\end{proof}

\subsection{Rational Hodge isometry}
In this subsection, we show that the correspondence in Figure~\ref{fig:S-to-K} induces a rational Hodge isometry between the transcendental Hodge structures of $S$ and $K$. We first compare $Y$ with its Jacobian fibration. Recall that the rational map $\varphi_Y:Y\dashrightarrow J(Y)$ is defined in the same way as $\varphi_X$, using the pullback of the trisection $H$ to $Y$.

\begin{lemma}\label{lemma_Jacobian_RHI}
   The map $\frac13\varphi_{Y*}:T_{Y,\mathbb Q}\to T_{J(Y),\mathbb Q}$ is a $\mathbb Q$-Hodge isometry. Moreover, it sends $T_{Y,\mathbb Q}^{\iota_Y=-1}$ to $T_{J(Y),\mathbb Q}^{\iota_J=-1}$.
\end{lemma}
\begin{proof}
     On a smooth fiber, after choosing an origin, the map $\varphi_Y$ is multiplication by three followed by a translation. Hence $\varphi_Y$ has degree nine. It follows that the pullback $\varphi_Y^*:T_{J(Y),\mathbb Q}\to T_{Y,\mathbb Q}$ multiplies the pairing by nine and satisfies $\varphi_{Y*}\varphi_Y^*=9Id$. In particular, $\varphi_Y^*$ is injective. Since $p_g(Y)=p_g(J(Y))=2$ (cf. Remark \ref{rmk_fibers}), the image of $\varphi_Y^*$ is a $\mathbb Q$-sub-Hodge structure of $T_{Y,\mathbb Q}$ whose complexification contains $H^{2,0}(Y)$. Therefore, $\varphi_Y^*$ is also surjective by Lemma \ref{lemma_trans-irreducible}. Consequently, $\varphi_{Y*}=9(\varphi_Y^*)^{-1}$ on $T_{Y,\mathbb Q}$, so $\varphi_{Y*}$ multiplies the pairing by nine as well. This proves the first statement.

     Finally, the line bundle that defines $\varphi_Y$ is pulled back from $X$, so it is invariant under $\iota_Y$. Hence $\varphi_Y\circ\iota_Y=\iota_J\circ\varphi_Y$, and the second statement follows.
\end{proof}

For an algebraic cycle $Z$ on $S\times K$, we denote by
\begin{displaymath}[Z]_*:H^2(S,\mathbb Q)\to H^2(K,\mathbb Q)\end{displaymath}
the homomorphism induced by the cohomology class of $Z$.

\begin{proposition}\label{prop_RHI}
  For a general elliptic-elliptic surface $S$, the transcendental
  lattices of $S$ and $K$ are rationally Hodge isometric. Moreover, there is an effective algebraic cycle
\begin{displaymath}Z\subset S\times K\end{displaymath}
  of bidegree $(2,36)$ such that $\frac16Z_*$ induces the rational Hodge isometry.
\end{proposition}
\begin{proof}
  We first prove there is a rational Hodge isometry. We claim that
  \begin{equation}\label{eqn_Hodge_corr}
      A=\frac16 q_{K*}\varphi_{Y*} q_{Y*}q_S^*: T_{S,\mathbb Q}\to T_{K,\mathbb Q}
  \end{equation}
  is a $\mathbb Q$-Hodge isometry. By Lemmas \ref{lemma_corr_W} and \ref{lemma_Jacobian_RHI}, the map $\varphi_{Y*} q_{Y*}q_S^*$ is injective and its image lands in $T_{J(Y),\mathbb Q}^{\iota_J=-1}$, which agrees with $q_K^*T_{K,\mathbb Q}$ by Lemma \ref{lemma_quadratic_twist_trans}. Then using the fact that $q_{K*}q_K^*=2Id$ on $T_{K,\mathbb Q}$, we conclude that \eqref{eqn_Hodge_corr} is injective. This implies that it is an isomorphism since $h^{2,0}(K)=1$. Hence by Lemma \ref{lemma_TS_irreducible}, $T_{K,\mathbb Q}$ is irreducible.

  To show the map \eqref{eqn_Hodge_corr} is an isometry, we note that $C=q_{Y*}q_S^*$ multiplies the pairing by $2$, $\varphi_{Y*}$ multiplies the pairing by $9$, and $q_{K*}$ multiplies the pairing by $2$ on $q_K^*T_{K,\mathbb Q}$. Hence
  \begin{displaymath}(Aa,Ab)_K=\frac{2\cdot 9\cdot 2}{6^2}(a,b)_S=(a,b)_S.\end{displaymath}
  Hence \eqref{eqn_Hodge_corr} is a $\mathbb Q$-Hodge isometry.

  Finally, let $Z$ be the closure of the image of the rational map
  \begin{displaymath}(q_S,\ q_K\circ\varphi_Y\circ q_Y):W\dashrightarrow  S\times K.\end{displaymath}
  We claim that $W$ maps birationally onto $Z$. Indeed, the two points of $W$ over a general point of $S$ differ by the involution $\sigma$, which sends $z$ to $-z$. Applying \eqref{eqn_t_2} to these two points shows that their images in $K$ lie over the two points 
  \begin{displaymath}t=w^2=\frac{f\pm yz}{2g}\end{displaymath}
  of the base $\mathbb P^1_t$, which are distinct. Hence the projections from $Z$ to $S$ and to $K$ have degrees $2$ and $2\cdot 9\cdot 2=36$, respectively. In other words, $Z$ has bidegree $(2,36)$. Moreover, $Z_*$ agrees with $q_{K*}\varphi_{Y*}q_{Y*}q_S^*$ on $T_{S,\mathbb Q}$. Then by \eqref{eqn_Hodge_corr}, $\frac16Z_*$ induces the rational Hodge isometry
\begin{displaymath}T_{S,\mathbb Q}\cong T_{K,\mathbb Q}.\end{displaymath}
\end{proof}

\subsection{Integral Hodge isometry}
Note that Proposition \ref{prop_RHI} proves that the K3 surface $K$ constructed in Theorem \ref{thm_ass_K3} has a transcendental Hodge structure rationally isometric to that of the elliptic-elliptic surface $S$. It has not yet been shown that $K$ is the associated K3 surface. We will show this is indeed true for a general $S$, using a monodromy argument. Then, by specialization, the correspondence extends to all smooth elliptic-elliptic surfaces $S$.

We start with two lemmas on lattices. Let $\Lambda$ be an even lattice. We call a vector $\delta\in \Lambda$ a root if $\delta^2=-2$. The reflection in a root $\delta$ is the isometry
\begin{displaymath}s_{\delta}(x)=x+(x,\delta)\delta.\end{displaymath}

\begin{lemma}\label{lemma_reflection_rigidity}
    Let $\Lambda$ be an even unimodular lattice generated by roots. Suppose $N\subset \Lambda_{\mathbb Q}$ is a lattice of full rank, which is even and unimodular with respect to the pairing on $\Lambda_{\mathbb Q}$, and which is invariant under the reflections $s_{\delta}$ in all roots $\delta\in \Lambda$. Then $N=\Lambda$.
\end{lemma}
\begin{proof}
    Let $x\in N$ and let $\delta\in \Lambda$ be a root. Then the reflection invariance implies that
 \begin{displaymath}(x,\delta)\delta=s_{\delta}(x)-x\in N.\end{displaymath}

    Since $N$ is even, taking squares gives
\begin{displaymath}-2(x,\delta)^2\in 2\mathbb Z.\end{displaymath} Therefore $(x,\delta)^2\in \mathbb Z$. Since $(x,\delta)\in \mathbb Q$, we conclude that $(x,\delta)\in \mathbb Z$.

As the roots generate $\Lambda$ integrally, it follows that
\begin{displaymath}N\subseteq \Lambda^{\vee}=\Lambda.\end{displaymath}
Since $N$ has full rank, and both $N$ and $\Lambda$ are unimodular, the index of $N$ in $\Lambda$ is one. Hence $N=\Lambda$.
\end{proof}

\begin{lemma}\label{lemma_gen_roots}
    The lattice $\Lambda=U^{\oplus 2}\oplus E_8$ is even unimodular and is generated by roots.
\end{lemma}
\begin{proof}
The $E_8$-factor is generated by roots since it is a root lattice. Fix one of the roots $r$ in $E_8$, and choose a hyperbolic basis $e_i,f_i$ for each of the two copies of $U$. Then $r+e_i$ and $r+f_i$ have square $-2$. These roots and the roots of $E_8$ generate $\Lambda$.
\end{proof}

\begin{theorem}\label{thm:main-hodge}
  For a general elliptic-elliptic surface $S$, the correspondence $\frac16Z_*$ in Proposition \ref{prop_RHI} induces an integral Hodge isometry
  \begin{displaymath}H^2_{prim}(S,\bZ)\xrightarrow{\cong} H^2_{prim}(K,\bZ).\end{displaymath}
  In particular, $K$ is the associated K3 surface of $S$.
\end{theorem}

\begin{proof}
    By Proposition \ref{prop_RHI}, the correspondence induces a rational Hodge isometry $T_{S,\mathbb Q}\to T_{K,\mathbb Q}$. Moreover, the construction is global in the moduli.  In other words, we lift the moduli space $M_{ee}$ to the affine space $\mathbb A^{12}$ parameterizing Weierstrass coefficients of $S\to E$. Then there is a Zariski open subset $\mathcal U\subset \mathbb A^{12}$ such that there are two smooth families
\begin{displaymath}\mathcal S\to \mathcal U,\ \mathcal K\to \mathcal U\end{displaymath}
        parameterizing elliptic-elliptic surfaces with singular fibers of type $12 \I_1$ and the K3 surfaces constructed in Theorem \ref{thm_ass_K3}, respectively. Both families are preserved by the scaling actions \eqref{eqn_scaling}, so we may assume that $\mathcal U$ is invariant under $(\C^*)^2$. There is a universal correspondence cycle
        \begin{displaymath}\mathcal Z\subset \mathcal S\times_{\mathcal U} \mathcal K,\end{displaymath}
        which is flat over $\mathcal U$, such that the restriction $\mathcal Z|_p$ to each point $p\in \mathcal U$ is the correspondence cycle $Z_p\subset S_p\times K_p$ in Proposition \ref{prop_RHI}.

    The primitive cohomology groups $H^2_{prim}(S_p,\bZ)$ and $H^2_{prim}(K_p,\bZ)$ form two local systems $\Lambda_{\mathcal S}$ and $\Lambda_{\mathcal K}$ over $\mathcal U$, whose fibers are isometric to $\Lambda=U^{\oplus 2}\oplus E_8$. Here we use the fact that the polarization $U\oplus E_8\subset \NS(K_p)$ is spanned by the zero section and the components of the $\II^*$ fiber, which are defined over $\mathcal U$. Since the cohomology class of $Z_p$ is locally constant, the homomorphisms $\frac16(Z_p)_*$ form a morphism of local systems. We claim that it restricts to an isometry of local systems
    \begin{equation}\label{eqn_A_local_system}
        A:\Lambda_{\mathcal S}\otimes \mathbb Q\xrightarrow{\cong} \Lambda_{\mathcal K}\otimes \mathbb Q.
    \end{equation}
    Indeed, at a very general $p\in \mathcal U$, the N\'eron--Severi lattice $\NS(S_p)\cong \I_{1,1}$ is generated by a section and a fiber. Hence the transcendental lattice $T_{S_p}$ is the primitive lattice $H^2_{prim}(S_p,\bZ)$, which has rank twelve. Then by Proposition \ref{prop_RHI}, $T_{K_p}$ has rank twelve as well, so it is the primitive lattice $H^2_{prim}(K_p,\bZ)$, and $\frac16(Z_p)_*$ induces an isometry
    \begin{displaymath}H^2_{prim}(S_p,\mathbb Q)\xrightarrow{\cong} H^2_{prim}(K_p,\mathbb Q).\end{displaymath}
    Since $\mathcal U$ is connected and all the maps are morphisms of local systems, the same holds at every point of $\mathcal U$.

    Now we fix a base point $p\in \mathcal U$ and define the rational sublattice
    \begin{displaymath}N:=A^{-1}\big (H^2_{prim}(K_p,\bZ)\big )\subset H^2_{prim}(S_p,\mathbb Q).\end{displaymath}
    Since $A$ is an isometry, $N$ is an even unimodular lattice of full rank. Since $A$ is a morphism of local systems, $N$ is invariant under the monodromy action of $\pi_1(\mathcal U,p)$ on $H^2_{prim}(S_p,\bZ)$.

    Now to apply Lemma \ref{lemma_reflection_rigidity}, we need to show that the monodromy group contains the reflections in all roots. By a theorem of L\"onne \cite{Lonne02} (see \cite[Remark 1.4]{engel2024periods-elliptic}), the monodromy group of the universal family of elliptic-elliptic surfaces acting on $H^2_{prim}(S,\bZ)\cong \Lambda$ is the subgroup $O^+(\Lambda)\subset O(\Lambda)$ that preserves the connected component $\mathbb D$ of the period domain. The family $\mathcal S\to \mathcal U$ has the same monodromy group. Indeed, it is the pullback of the universal family via
    \begin{displaymath}
      \mathcal U\longrightarrow [\mathcal U/(\C^*)^2]
        \hookrightarrow M_{ee}
    \end{displaymath}
 (cf. \eqref{eqn_Mee}). The first map induces a surjection of fundamental groups since $(\mathbb C^*)^2$ is connected, and so does the second one since it is the inclusion of a nonempty Zariski open subset.  
   
On the other hand, the reflection $s_{\delta}$ in a root $\delta$ acts trivially on $\delta^{\perp}$, which contains a positive definite two-plane, so $s_{\delta}$ belongs to $O^+(\Lambda)$.

    Therefore, $N$ is invariant under the reflections in all roots of $H^2_{prim}(S_p,\bZ)$, and we have $N=H^2_{prim}(S_p,\bZ)$ by Lemmas \ref{lemma_reflection_rigidity} and \ref{lemma_gen_roots}. In other words, $A$ maps $H^2_{prim}(S_p,\bZ)$ isomorphically onto $H^2_{prim}(K_p,\bZ)$. Since $A$ is a morphism of local systems, the same holds at every point of $\mathcal U$. Finally, $A$ is induced by an algebraic cycle, so it preserves the Hodge structures. Hence $A$ is an integral Hodge isometry, and $K_p$ is the associated K3 surface of $S_p$. This also completes the proof of Theorem \ref{thm_ass_K3}.
\end{proof}

We now drop the generality assumption on $S$ and
extend the correspondence by specialization.
\begin{theorem}[Theorem \ref{intro_thm_HodgeIsometry}]\label{thm_HodgeIsometry_all}
Let $S$ be a smooth elliptic-elliptic surface, and let $K$ be the associated $U\oplus E_8$-polarized K3 surface. Then there exists an effective algebraic cycle $Z$ on $S\times K$ of bidegree $(2,36)$ such that $\frac{1}{6}Z_*$ induces the integral Hodge isometry \eqref{eqn_associatedK3}.
\end{theorem}
\begin{proof}
The claim follows from Theorem~\ref{thm:main-hodge}
by specialization. Indeed, let $S_0$ be a smooth
elliptic-elliptic surface. Choose a one-parameter
deformation of $S_0$ whose general member belongs to
$\mathcal U$. After a finite base change and simultaneous
resolution, we obtain a smooth family of surfaces
$\mathcal S\to\Delta$. By \eqref{eqn_A_local_system},
the associated K3 family over $\Delta^*$
has trivial monodromy, hence extends to a smooth family
over $\Delta$
\cite[Remark~5.10.8]{cossec2025enriques-surfaces1}.
Its central fiber is the associated K3 surface $K_0$
by the Torelli theorem.

Specializing the correspondence cycle gives an effective
algebraic cycle $Z_0$ on $S_0\times K_0$.
Since its cohomology class is preserved under parallel
transport, $Z_0$ has bidegree $(2,36)$ and
$\frac16(Z_0)_*$ induces the desired integral Hodge
isometry.
\end{proof}

\begin{remark}\normalfont\label{rmk_explicit_K}
The geometric construction in Theorem \ref{thm_ass_K3} requires $S$ to be general. For a special smooth elliptic-elliptic surface $S$, some of the surfaces in Figure~\ref{fig:S-to-K} may degenerate. For example, when $\ell=0$ the hypersurface \eqref{eq:plane-K3} is reducible, and the K3 surface $X$ is replaced by a rational elliptic surface (see Section \ref{sec:ee-from-K3}). Nevertheless, the associated K3 surface can still be constructed explicitly for every smooth $S$. Indeed, by Remark \ref{rem:why-explicit}, the pullback of the modular form $F_k$ via the period map is $P_k\eta_S^{\otimes k}$, where $P_k$ are the polynomials \eqref{eq:P_k} in the Weierstrass coefficients of $S$, and the modular forms $F_k$ have no common zero on $\mathbb D$. Hence the polynomials $P_k$ do not vanish simultaneously at $S$, and the associated K3 surface $K$ is the minimal resolution of the Weierstrass surface \eqref{eq:K}.
\end{remark}

\subsection{Consequences for the Hodge conjecture}
In \cite{buskin2019-ratioanl-Hodge-isometry}, the author showed that the rational Hodge isometries between the second cohomologies of two K3 surfaces are algebraic. We prove an analogous statement between elliptic-elliptic surfaces and K3 surfaces.

\begin{corollary}\label{cor_HC_SK}
Let $S$ be an elliptic-elliptic surface. Let $S'$ be either
an elliptic-elliptic surface or a K3 surface such that there is a rational Hodge isometry between the transcendental Hodge structures
$$\Phi:T_{S,\mathbb Q}\xrightarrow{\cong} T_{S',\mathbb Q}.$$
Then 
\begin{enumerate}
\item $\Phi$ is algebraic.
\item Suppose the endomorphism field $\End_{\textup{Hdg}}(T_{S,\mathbb Q})$ is a CM field, then the Hodge conjecture holds for $S\times S'$.
\end{enumerate}
\end{corollary}

\begin{proof}
By Theorem~\ref{intro_thm_HodgeIsometry}, each
elliptic-elliptic surface $S$ can be replaced by its associated
K3 surface $K$ via an algebraic Hodge isometry, whose inverse
is induced by the transpose correspondence. Thus (1)
reduces to the case of two K3 surfaces $K$ and $K'$. By Witt's extension theorem, a rational Hodge isometry between transcendental Hodge structures $T_{K,\mathbb Q}\cong T_{K',\mathbb Q}$ extends to a rational Hodge isometry $H^2(K,\mathbb Q)\cong H^2(K',\mathbb Q)$. Then the algebraicity follows from
\cite{buskin2019-ratioanl-Hodge-isometry}.

For (2), by the K\"unneth decomposition, it suffices to
consider the Hodge classes in
$T_{S,\mathbb Q}\otimes T_{S',\mathbb Q}$.
Indeed, the remaining Hodge classes are algebraic by
the Lefschetz $(1,1)$ theorem and hard Lefschetz.

Under Poincar\'e duality, the Hodge classes in this
summand correspond to Hodge morphisms
$T_{S,\mathbb Q}\to T_{S',\mathbb Q}$, each of which
is of the form $\Phi\circ\alpha$ for some
$\alpha\in\End_{\mathrm{Hdg}}(T_{S,\mathbb Q})$.
 
Since the endomorphism field is CM,
it is spanned over $\mathbb Q$ by Hodge isometries
(cf. \cite[\S1.5]{Zarhin1983-Hodge-group-K3} and \cite[Lemma 5.3]{RamonMari08}).
The assertion now follows from (1).
\end{proof}

\section{Explicit algebraic formulas for the period map}
\label{sec:algebraic}
We begin with the surface $S$ given by two equations~\eqref{eq:S}. Let
$F_{U\oplus E_8}$ be the moduli space of $U\oplus E_8$-polarized K3
surfaces. By
\cite{brieskorn1981unfolding-of-exceptional,
  hashimoto2022ring-of-modular, alexeev2025tower-complete}
the Baily-Borel compactification $\oF^{\rm BB}_{U\oplus E_8}$ is a
weighted projective space
$\bP(4, 10, \dotsc, 42)$ with $11$ coordinates
$F_4, F_{10}, \dotsc, F_{42}$. In this section we express them as
explicit polynomials in the coefficient ring $\C[\alpha,\beta,a_i,b_j]$
of~\eqref{eq:S}.

\begin{remark}\label{rem:why-explicit}
  The reason why this is possible to do follows from the following
  observation: In the frame $\eta_S=(du/v)\wedge(dx/y)$ of the Hodge
  line, the pullback of $F_k$ is $P_k\,\eta_S^{\otimes k}$. The period
  map extends across the generic nodal-base divisor 
  $4\alpha^3+27\beta^2=0$ by \cite[\S\,2,
  p.~4]{engel2024periods-elliptic}. Since $\eta_S$ generates the
  extended Hodge line generically along this divisor, $P_k$ must be
  polynomial.  And it must have bidegree $(k,k)$ for the
  $\bZ^2$-grading
\begin{displaymath}
  \deg\alpha=(4,0),\quad \deg\beta=(6,0),\quad
  \deg a_i=(-i,4),\quad \deg b_j=(-j,6).
\end{displaymath}
Indeed, the coordinate change
$(u,v,x,y)\mapsto(\mu^2u,\mu^3v,\nu^2x,\nu^3y)$ gives these
weights in~\eqref{eq:S} and scales $\eta_S$ by $(\mu\nu)^{-1}$.
Thus $P_k$ scales by $\mu^k\nu^k$.
\end{remark}

The generic fiber of $X\to\bP^1_t$ is a plane cubic over $\bC(t)$
with affine equation $H_t(x,u)=0$, where
$H_t(x,u)=f-tg-\ell^2/(4t)$ is monic in $x$.
Aronhold \cite{aronhold1850ternary-cubics}
defined invariants of degrees four and six of a planar
cubic over any field.  It is well known, e.g. from \cite{salmon1879treatise}, that, over a field of
characteristic different from $2$ and $3$, up to rescaling they are
the coefficients of the Weierstrass equation of the Jacobian of this
curve. There are many modern treatments.  We use the explicit formulas
of \cite{artin2005jacobians-plane-cubics}. Alternatively, one could
use the formulas from \cite{fisher2008invariants-genus-one} with the Hessian of~$H_t$, which is closer to the original treatment of \cite{aronhold1850ternary-cubics}.

For the polynomials $f$ and $\ell$ of~\eqref{eq:S_2}, write
$f(x,u)=x^3+f_2(u)x+f_3(u)$ and $\ell(x,u)=a_3x+\ell_0(u)$, where
$\ell_0(u)=b_3+b_5u$. Put $h=a_3^2/(12t)$ and $e=f_2-a_3\ell_0/(2t)$. Then
$H_t(\xi+h,u)=\xi^3+q(u)\xi+r(u)$, where
\begin{displaymath}
 q=e-3h^2,\qquad
 r=f_3-tg-\frac{\ell_0^2}{4t}+he-2h^3.
\end{displaymath}
Write $q=q_2u^2+q_1u+q_0$ and $r=r_3u^3+r_2u^2+r_1u+r_0$, and set
\begin{displaymath}
  \begin{aligned}
    \delta &= q_1^2-4q_2q_0,\\
    \mu &= q_2(r_1^2-3r_2r_0)-\tfrac12 q_1(r_2r_1-9r_3r_0)
           +q_0(r_2^2-3r_3r_1),\\
    \nu &= \tfrac14\operatorname{disc}(r)-\operatorname{Res}(q,r).
  \end{aligned}
\end{displaymath}
Here $\operatorname{disc}(r)$ is the cubic discriminant in $u$, and
$\operatorname{Res}(q,r)$ is the degree-$(2,3)$ Sylvester resultant.
For the projective closure of $\xi^3+q(u)\xi+r(u)=0$, the Weierstrass formulas of
\cite[(1.3)--(1.6)]{artin2005jacobians-plane-cubics} give
$y^2=x^3+(\delta/4)x^2+\mu x+\nu$. Translating $x$ by
$-\delta/12$ gives the following Weierstrass equation for $J$:
\begin{equation}\label{eq:J}
  J:\quad y^2 = x^3 + \Ash x + \Bsh, \qquad
  \Ash(t) = \mu-\frac{\delta^2}{48}, \quad
  \Bsh(t) = \nu-\frac{\delta\mu}{12}+\frac{\delta^3}{864}.    
\end{equation}

The quadratic twist $K=\Tw_t(J)$ has equation
\begin{displaymath}
  K:\qquad y^2 = x^3 + t^2\Ash(t)x + t^3\Bsh(t).
\end{displaymath}
To put $K$ in the normalized form of
\cite[(3.2)--(3.4)]{hashimoto2022ring-of-modular}
and \cite{alexeev2025tower-complete}, we choose a base
coordinate $s$ in which $B_K(s)$ is monic of degree seven and its
$s^6$ coefficient is zero.
Write $c_7,c_6$ for the coefficients of $t^7,t^6$ in $t^3\Bsh(t)$.
The formula for $\Bsh$ gives
\begin{displaymath}
 c_7=-\frac{4\alpha^3+27\beta^2}{4},\qquad
 c_6=\frac{27}{2}\beta b_0+3\alpha^2b_2-\frac92\alpha\beta b_4
       +\left(\alpha^3+\frac{27}{2}\beta^2\right)b_6.
\end{displaymath}
Setting
$s=c_7t+c_6/7$, $X=c_7^2x$, and $Y=c_7^3y$ gives
\begin{equation}
  \label{eq:K}
  \begin{gathered}
    Y^2=X^3+A_K(s)X+B_K(s), \qquad\text{where}\\
    A_K(s)=c_7^4t^2\Ash(t),\qquad B_K(s)=c_7^6t^3\Bsh(t),
    \qquad t=\frac{s-c_6/7}{c_7}.
  \end{gathered}
\end{equation}
The weights of $(s,X,Y)$ are $(6,14,21)$, so every term
in~\eqref{eq:K} has weight $42$. Thus $A_K(s)$ has weight $28$
and $B_K(s)$ has weight $42$. Write $[s^j]$ for the coefficient
of $s^j$. 
Normalize the generators $F_k$ so that in the frame
$\eta_K=ds\wedge dX/Y$ of the Hodge line of $K$ one has
$F_k=c_k\,\eta_K^{\otimes k}$, where $c_k$ is the coefficient of
weight $k$ of $A_K(s)$ or $B_K(s)$. By Theorem~\ref{thm:main-hodge}
the Hodge lines of $S$ and $K$ are identified by $\frac16Z_*$. One can check that with these normalizations, one has
$\mathcal P^*F_k=P_k\,\eta_S^{\otimes k}$ for $\eta_S$ of
Remark~\ref{rem:why-explicit}, where
\begin{equation}
  \label{eq:P_k}
 P_{28-6j}=[s^j]A_K(s)\quad(0\le j\le4),\qquad
 P_{42-6j}=[s^j]B_K(s)\quad(0\le j\le5).
\end{equation}
We omit this explicit check. 

\begin{example}
  Taking the coefficients of $s^4$ and $s^3$ in $A_K(s)$ gives
  \begin{displaymath}
    \begin{aligned}
      P_4 &= -3\alpha a_0+\tfrac92\beta a_2+\alpha^2a_4,\\
      P_{10} &= -\tfrac27 P_4
        \bigl[27\beta b_0+6\alpha^2 b_2-9\alpha\beta b_4
               +(2\alpha^3+27\beta^2)b_6\bigr]\\
        &\quad +\frac{4\alpha^3+27\beta^2}{16}
          \Bigl[-12a_0(b_2+\alpha b_6)
                +2a_2(9b_0-\alpha b_4+9\beta b_6)\\
        &\qquad\qquad\qquad\quad
                +3a_3(3\beta b_5-2\alpha b_3)
                +4a_4(2\alpha b_2-3\beta b_4)\Bigr].
    \end{aligned}
  \end{displaymath}
\end{example}

The final formulas for the other polynomials
$P_k(\alpha,\beta,a_i,b_j)$ involve thousands of monomials, so writing
them down here is not practical.  The formulas above provide a
compact, algorithmic way to compute them.

\section{Elliptic-elliptic surfaces from double covers of K3 surfaces}
\label{sec:ee-from-K3}

In this section, we describe the correspondence of Figure~\ref{fig:S-to-K} in a special case when the $D_8$-cover is reducible. 

In \cite{arapura2026failure-invariant}, there is a 7-dimensional family of elliptic-elliptic surfaces whose period image is 6-dimensional. It contains the examples arising from the Prym variety of a bi-elliptic genus-three curve found by Ikeda \cite{Ikeda2019-bielliptic-genus-three}. In particular, each surface varies in a one-parameter family with the same associated K3 surface. Hence these surfaces lie in positive-dimensional fibers of the period map $\mathcal P$, which is only generically finite. We describe them explicitly. We show that in this case the correspondence in Figure \ref{fig:S-to-K} degenerates to two rational double covers $S\dashrightarrow A\dashrightarrow K$.

\subsection{Double cover of an elliptic K3 with $3I_0^*$ fibers}

Let $A\to\mathbb P^1_{u}$ be an elliptic K3 surface with a section and three fibers of type $I_0^*$. 
Let $E\to \mathbb P^1_{u}$ be the double cover branched at the three points $p_1,p_2,p_3$ lying under the three $I_0^*$ fibers and a fourth point $p_4$ lying under a smooth fiber. 
Let $S$ be the regular relatively minimal model of the fiber product $A\times_{\mathbb P^1_{u}}E$. Then we have the following.

\begin{proposition}\cite{arapura2026failure-invariant}
    $S\to E$ is an elliptic-elliptic surface, and the period image is independent of the choice of the last point $p_4$. 
\end{proposition}

Indeed, under quadratic base change the three $I_0^*$ fibers become smooth. Thus, if the remaining singular fibers of $A$ are six $I_1$ fibers, then $S$ has $12I_1$ fibers. So the double cover $S$ has topological Euler characteristic $e=12$ and $q=1$. So it is an elliptic-elliptic surface. The rational double cover $p:S\dashrightarrow A$ induces an isogeny on the transcendental Hodge structure $p_*:T_S\to T_A$. Hence the Hodge structure on $H^2(S,\mathbb Z)$ is locally constant with respect to the change of the parameter $p_4$. We will see that the associated K3 surface is a quotient of $A$ by a Nikulin involution independent of $p_4$.

\begin{lemma}
Let $S\to E$ be an elliptic-elliptic surface as above. Then its  Weierstrass equations can be written as
\begin{displaymath}E:\ v^2=g(u),\ S:\  y^2=f(x,u)=x^3+a(u)x+b(u),\end{displaymath}
where $\deg(g)=3$, $\deg(a)\le 2$ and $\deg(b)\le 3$. Here $p_1,p_2,p_3$ are the roots of $g$, and $p_4$ is the point at infinity. In other words, $S$ is an elliptic-elliptic surface \eqref{eq:S_2} with $\ell=0$.
\end{lemma}
\begin{proof}
Such an elliptic-elliptic surface admits a symplectic involution $\iota_S:(v,y)\mapsto (-v,-y)$, and the quotient $S/\iota_S$ is birational to the K3 surface $A$. In particular, the Weierstrass equation \eqref{eq:S_2} is invariant under $\iota_S$, which is equivalent to the vanishing of the odd part, i.e., $\ell=0$.
\end{proof}

Putting $z=vy$, we obtain the following equation for $A$:
\begin{equation}\label{eqn_double_plane_example}
    z^2=g(u)f(x,u).
\end{equation}
This is a double cover model. 
In the homogeneous coordinates, it is the double cover of $\mathbb P^2$ branched along the cubic $F=0$ and three concurrent lines $G=0$. Then by setting $Y_A=zg$ and $X_A=xg$, we find the Weierstrass equation of $A\to \mathbb P^1_{u}$:
\begin{displaymath}Y^2_A=X^3_A+g(u)^2a(u)X_A+g(u)^3b(u).\end{displaymath}
The three $I_0^*$ fibers are above the roots of $g(u)$. 
As in~\eqref{eqn_iota'}, the composition of $\iota_S$ and the fiberwise involution $j$ gives the second involution $\iota'=\iota_S\circ j$ on $S$. The quotient $S/\iota'$ is birational to a rational elliptic surface $A'\to \mathbb P^1_{u}$, which has Weierstrass equation 
\begin{displaymath}y^2=x^3+a(u)x+b(u).\end{displaymath}
In other words, $A$ and $A'$ are quadratic twists of each other at four points $p_1,\ldots,p_4$, and $S$ is their common double cover (cf. Figure \ref{fig:quadratic-twist}). For general $A$, the surface $A'$ has singular fibers $I_0^*+6I_1$, where the $I_0^*$ fiber is over $p_4$.  Since the orthogonal complement of the zero section and the fiber in the N\'eron--Severi lattice of a rational elliptic surface is $E_8$, and the $I_0^*$ fiber contributes the root lattice $D_4$, the Mordell--Weil lattice is $\textup{MWL}(A'/\mathbb P^1_u)=D_4^{\vee}$ \cite[Theorem 8.5]{SchShi19}.

\begin{proposition}\label{prop_example_S_lattice}
Suppose $A$ is very general. Then every section of $S\to E$ is the pullback of a section of $A'\to \mathbb P^1_u$, and the Mordell--Weil lattice is 
\begin{displaymath}\textup{MWL}(S/E)=D_4^{\vee}(2)\cong D_4.\end{displaymath}
 Consequently, the N\'eron--Severi lattice and the transcendental lattice of the elliptic-elliptic surface $S$ are
\begin{displaymath}\NS(S)=\I_{1,1}\oplus D_4,\ T_S= U^2\oplus D_4.\end{displaymath}
\end{proposition}
\begin{proof}
    A very general $A$ has trivial Mordell--Weil group. Let $P$ be a section of $S\to E$. Then its image $\iota_S(P)$ is again a section, and the sum $P+\iota_S(P)$ is invariant under $\iota_S$. So it is the pullback of a section of $A\to \mathbb P^1_u$, and it has to be zero. Hence $\iota_S(P)=-P$, which means that $P$ is invariant under $\iota'=\iota_S\circ j$. Therefore $P$ is the pullback of a section of $A'$. The height pairing scales by the degree of the base change, which equals two here \cite[Proposition~11.14]{schutt2010elliptic-surfaces}. This shows $\textup{MWL}(S/E)=D_4^{\vee}(2)$, which is isomorphic to $D_4$. 

    Since $A$ is very general, $S\to E$ has 12 $I_1$ fibers and every section comes from $A'$, hence the N\'eron--Severi
lattice is $\I_{1,1}\oplus D_4$. The orthogonal complement of $D_4$ in the unimodular lattice $H^2_{prim}(S,\mathbb Z)\cong U^{\oplus 2}\oplus E_8$ is an even lattice of signature $(2,6)$ with the same discriminant form as $D_4$. Such a lattice is unique up to isometry \cite[Corollary 1.13.3]{nikulin1979integer-symmetric}, and therefore $T_S\cong U^{\oplus 2}\oplus D_4$.
\end{proof}

\subsection{A second fibration}

 Let $O$ be the zero section of $A\to \mathbb P^1_u$. Write the three $I_0^*$ fibers as 
 \begin{displaymath}2C_i+D_{i0}+D_{i1}+D_{i2}+D_{i3},\ i=1,2,3,\end{displaymath}
 where $D_{i0}$ is the component intersecting $O$.

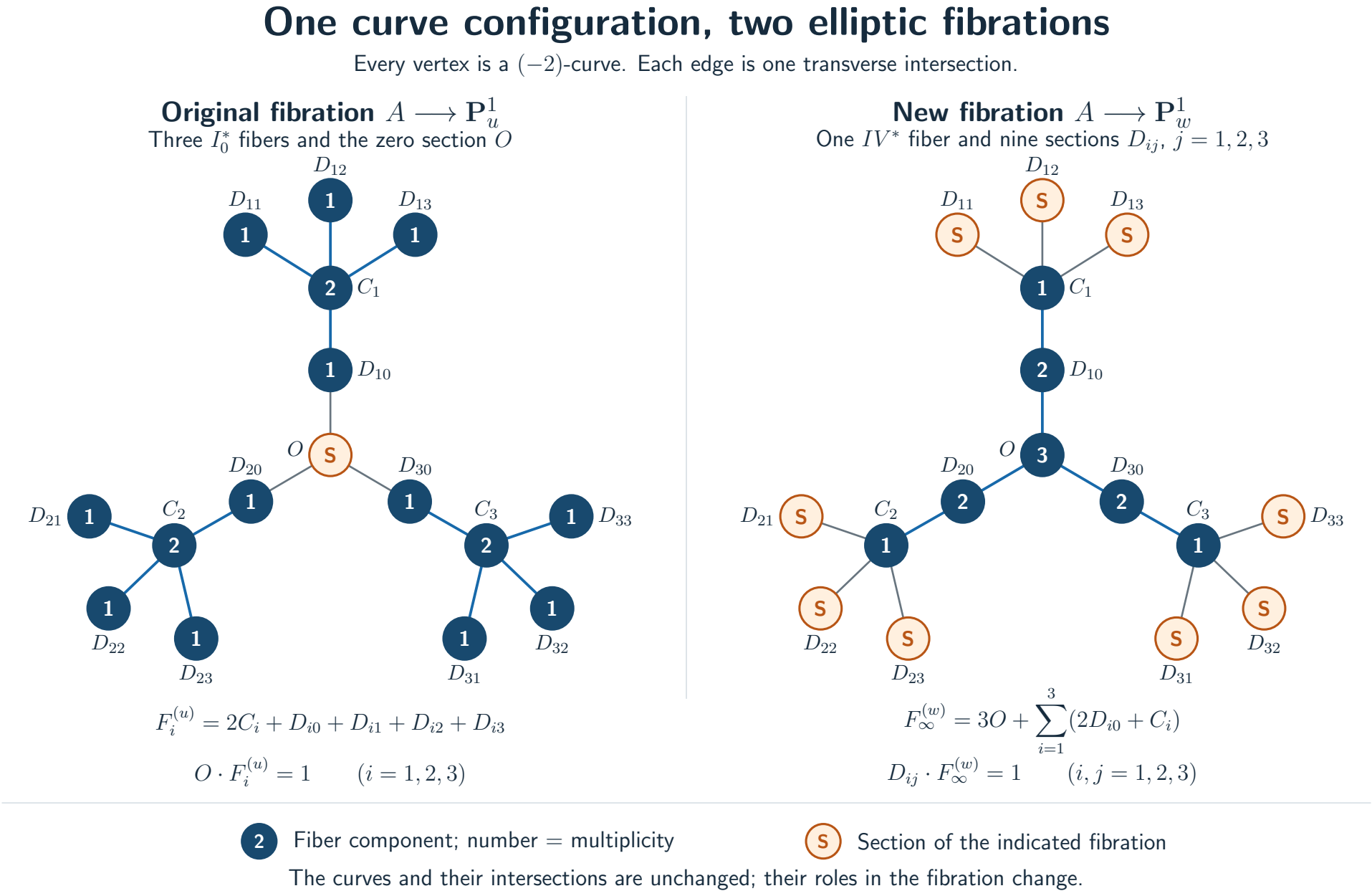
\definecolor{fiberblue}{HTML}{1769AA}
\definecolor{fiberfill}{HTML}{18496E}
\definecolor{sectionorange}{HTML}{B85515}
\definecolor{sectionfill}{HTML}{FFF0DF}
\definecolor{ink}{HTML}{162B3D}
\definecolor{edgegray}{HTML}{68757F}
\definecolor{rulegray}{HTML}{DCE3E8}
\tikzset{
  fiber/.style={circle,draw=fiberfill,fill=fiberfill,line width=1.15pt,minimum size=7.7mm,inner sep=0pt,font=\sffamily\bfseries\large,text=white},
  section/.style={circle,draw=sectionorange,fill=sectionfill,line width=1.15pt,minimum size=7.7mm,inner sep=0pt,font=\sffamily\bfseries\large,text=sectionorange},
  fedge/.style={draw=fiberblue,line width=1.4pt},
  sedge/.style={draw=edgegray,line width=1.0pt},
  clabel/.style={font=\large,text=ink,inner sep=0pt},
  text=ink
}

\newcommand{\configuration}[1]{%
  \coordinate (O) at (0,0);
  \coordinate (D10) at (0,1.55);
  \coordinate (C1) at (0,3.05);
  \coordinate (D11) at (-1.55,4.02);
  \coordinate (D12) at (0,4.65);
  \coordinate (D13) at (1.55,4.02);
  \coordinate (D20) at (-1.45,-0.85);
  \coordinate (C2) at (-2.85,-1.65);
  \coordinate (D21) at (-4.40,-1.12);
  \coordinate (D22) at (-4.05,-2.80);
  \coordinate (D23) at (-2.45,-3.35);
  \coordinate (D30) at (1.45,-0.85);
  \coordinate (C3) at (2.85,-1.65);
  \coordinate (D31) at (2.45,-3.35);
  \coordinate (D32) at (4.05,-2.80);
  \coordinate (D33) at (4.40,-1.12);
  \foreach \i in {1,2,3}{
    \ifnum#1=0
      \draw[sedge] (O)--(D\i0);
    \else
      \draw[fedge] (O)--(D\i0);
    \fi
    \draw[fedge] (D\i0)--(C\i);
    \foreach \j in {1,2,3}{
      \ifnum#1=0
        \draw[fedge] (C\i)--(D\i\j);
      \else
        \draw[sedge] (C\i)--(D\i\j);
      \fi
    }
  }
  \ifnum#1=0
    \node[section] at (O) {S};
    \foreach \i in {1,2,3}{
      \node[fiber] at (C\i) {2};
      \node[fiber] at (D\i0) {1};
      \foreach \j in {1,2,3}{\node[fiber] at (D\i\j) {1};}
    }
  \else
    \node[fiber] at (O) {3};
    \foreach \i in {1,2,3}{
      \node[fiber] at (C\i) {1};
      \node[fiber] at (D\i0) {2};
      \foreach \j in {1,2,3}{\node[section] at (D\i\j) {S};}
    }
  \fi
  \node[clabel,anchor=east] at (-0.48,0.12) {$O$};
  \node[clabel,anchor=west] at (0.48,1.55) {$D_{10}$};
  \node[clabel,anchor=west] at (0.48,3.05) {$C_1$};
  \node[clabel,anchor=south] at (-1.55,4.48) {$D_{11}$};
  \node[clabel,anchor=south] at (0,5.11) {$D_{12}$};
  \node[clabel,anchor=south] at (1.55,4.48) {$D_{13}$};
  \node[clabel,anchor=south] at (-1.55,-0.37) {$D_{20}$};
  \node[clabel,anchor=south] at (1.55,-0.37) {$D_{30}$};
  \node[clabel,anchor=south] at (-2.85,-1.17) {$C_2$};
  \node[clabel,anchor=south] at (2.85,-1.17) {$C_3$};
  \node[clabel,anchor=east] at (-4.88,-1.12) {$D_{21}$};
  \node[clabel,anchor=north] at (-4.05,-3.28) {$D_{22}$};
  \node[clabel,anchor=north] at (-2.45,-3.83) {$D_{23}$};
  \node[clabel,anchor=north] at (2.45,-3.83) {$D_{31}$};
  \node[clabel,anchor=north] at (4.05,-3.28) {$D_{32}$};
  \node[clabel,anchor=west] at (4.88,-1.12) {$D_{33}$};
}

\noindent\resizebox{\linewidth}{!}{%
\begin{tikzpicture}[x=1cm,y=1cm]
  \node[font=\sffamily\bfseries\fontsize{22}{27}\selectfont] at (0,7.85)
    {One curve configuration, two elliptic fibrations};
  \node[font=\sffamily\fontsize{12}{16}\selectfont] at (0,7.12)
    {Every vertex is a $(-2)$-curve. Each edge is one transverse intersection.};
  \draw[rulegray,line width=0.7pt] (0,6.55)--(0,-4.45);
  \begin{scope}[xshift=-6.5cm]
    \node[font=\sffamily\bfseries\fontsize{15}{19}\selectfont] at (0,6.25)
      {Original fibration $A\longrightarrow\mathbf P^1_{u}$};
    \node[font=\sffamily\fontsize{12}{16}\selectfont] at (0,5.72)
      {Three $I_0^*$ fibers and the zero section $O$};
    \configuration{0}
    \node[font=\Large] at (0,-4.85)
      {$F_i^{(u)}=2C_i+D_{i0}+D_{i1}+D_{i2}+D_{i3}$};
    \node[font=\sffamily\fontsize{12}{16}\selectfont] at (0,-5.78)
      {$O\cdot F_i^{(u)}=1\qquad(i=1,2,3)$};
  \end{scope}
  \begin{scope}[xshift=6.5cm]
    \node[font=\sffamily\bfseries\fontsize{15}{19}\selectfont] at (0,6.25)
      {New fibration $A\longrightarrow\mathbf P^1_{w}$};
    \node[font=\sffamily\fontsize{12}{16}\selectfont] at (0,5.72)
      {One $IV^*$ fiber and nine sections $D_{ij}$, $j=1,2,3$};
    \configuration{1}
    \node[font=\Large] at (0,-4.85)
      {$F_\infty^{(w)}=3O+\displaystyle\sum_{i=1}^3(2D_{i0}+C_i)$};
    \node[font=\sffamily\fontsize{12}{16}\selectfont] at (0,-5.78)
      {$D_{ij}\cdot F_\infty^{(w)}=1\qquad(i,j=1,2,3)$};
  \end{scope}
  \draw[rulegray,line width=0.7pt] (-12.5,-6.35)--(12.5,-6.35);
  \node[fiber,minimum size=6.3mm,font=\sffamily\bfseries] at (-7.8,-7.05) {2};
  \node[anchor=west,font=\sffamily\fontsize{12}{16}\selectfont] at (-7.3,-7.05)
    {Fiber component; number = multiplicity};
  \node[section,minimum size=6.3mm,font=\sffamily\bfseries] at (2.5,-7.05) {S};
  \node[anchor=west,font=\sffamily\fontsize{12}{16}\selectfont] at (3.0,-7.05)
    {Section of the indicated fibration};
  \node[font=\sffamily\fontsize{12}{16}\selectfont] at (0,-7.75)
    {The curves and their intersections are unchanged; their roles in the fibration change.};
\end{tikzpicture}%
}

\begin{proposition}
  The K3 surface $A$ has a second elliptic fibration $A\to \mathbb P^1_w$, with a fiber of type $IV^*$ and nine disjoint sections $D_{ij}$, $1\le i,j\le 3$. It is the relatively minimal model of the base change via $t=w^2$ of the rational elliptic surface
  \begin{equation}\label{eqn_X_rational}
      X\to \mathbb P^1_t,\ X:\ F=tG.
  \end{equation}
  For a very general $A$ the singular fibers are $IV^*+16I_1$ and the Mordell--Weil rank is $6$.
\end{proposition}
\begin{proof}
  Consider the divisor
\begin{displaymath}F'=3O+2\sum_i D_{i0}+\sum_i C_i.\end{displaymath}
It is an effective nef divisor with square zero. Moreover, $F'\cdot D_{ij}=1$ for $1\le i,j\le 3$. In particular, by \cite[Chapter 2, Prop. 3.10]{huybrechts2016lectures-on-k3}, $|F'|$ defines an elliptic pencil on $A$. The fiber $F'$ is of type $IV^*$ and the nine curves $D_{ij}$ are sections.

Explicitly, put $w=z/g(u)$. Then the equation  \eqref{eqn_double_plane_example} becomes 
\begin{equation}\label{eqn_cubic_pencil}
  f(x,u)=w^2g(u).  
\end{equation}
So the fibers of $w$ are the plane cubics in the pencil spanned by $F$ and $G$, and the parameter of the pencil is $t=w^2$. The nine base points $F=G=0$ are nodes of the branch curve $FG=0$ of the double plane, and the curves $D_{ij}$ are the exceptional curves over them. The fiber over $w=\infty$ is supported on the curves $O$, $D_{i0}$ and $C_i$, which lie over the three lines $G=0$. Hence it is $F'$, and $w$ defines the pencil $|F'|$.

Blowing up the nine base points, we obtain the rational elliptic surface \eqref{eqn_X_rational}. Then \eqref{eqn_cubic_pencil} shows that $A\to \mathbb P^1_w$ is the relatively minimal model of the base change of $X\to \mathbb P^1_t$ via $t=w^2$. The fiber of $X$ over $t=\infty$ is the union of the three concurrent lines $G=0$, which is of type $IV$, and the fiber over $t=0$ is the cubic $F=0$. The reducible and cuspidal cubics form a locus of codimension at least two, so for a general $F$ the pencil avoids them for $t\neq \infty$, and the cubic $F=0$ is smooth. Hence the other singular fibers of $X$ are nodal, and there are $12-4=8$ of them since $e(X)=12$. The base change is branched over $t=0$ and $t=\infty$. Therefore, the $IV$ fiber becomes a fiber of type $IV^*$, and the eight nodal fibers become sixteen nodal fibers of $A\to \mathbb P^1_w$.

Finally, when $A$ is very general, we have $\rho(A)=14$. Since the $IV^*$ fiber is the only reducible fiber, the Mordell--Weil rank is $14-2-6=6$ by the Shioda--Tate formula.
\end{proof}

Let $\iota_A$ be the involution $z\mapsto -z$ of the double plane \eqref{eqn_double_plane_example}. Then the quotient $A/\iota_A$ is birational to the rational elliptic surface $X$. On the second fibration choose as zero one of the sections
$D_{ij}$ pulled back from $X$. Fiberwise inversion $j_A$ then
commutes with the deck involution $\iota_A$. As in \eqref{eqn_iota'}, we have another involution $\nu=\iota_A\circ j_A$. 

\begin{proposition}\label{prop_example_K_fibers}
    The involution $\nu$ is a Nikulin involution on $A$, and the quotient $A/\nu$ is birational to a K3 surface $K$. For a general $A$, the elliptic fibration $K\to \mathbb P^1_t$ has singular fibers $I_0^*+II^*+8I_1$. 
\end{proposition}
\begin{proof}
The surface $A$ is the base change of \eqref{eqn_X_rational} branched at fibers over $t=0$ and $\infty$, and $\iota_A$ is the corresponding covering involution. By Section \ref{sec_quadratic_twist}, the quotient $A/\nu$ is birational to the elliptic surface $K\to \mathbb P^1_t$ which is the quadratic twist of \eqref{eqn_X_rational}. Since $A$ is general, $X\to \mathbb P^1_t$ has $I_0$ and $IV$ over $t=0$ and $\infty$, and 8 $I_1$ fibers elsewhere. Hence, the quadratic twist $K$ has singular fibers $I_0^*+II^*+8I_1$. Computing the Euler characteristic shows that $K$ is a K3 surface. Hence, $A\dashrightarrow K$ preserves the holomorphic 2-forms, and $\nu$ is a Nikulin involution.
\end{proof}

\subsection{The associated K3}
A very general elliptic K3 surface $A\to \mathbb P^1_{u}$ with three $I_0^*$ fibers and six $I_1$ fibers has trivial Mordell--Weil group and N\'eron--Severi lattice
\begin{displaymath}\NS(A)=U\oplus D_4^{\oplus3},\end{displaymath}
with discriminant $|\det \NS(A)|=|\det T_A|=64$. By the classification of indefinite even two-elementary lattices \cite[Theorem 3.6.2]{nikulin1979integer-symmetric}, one identifies the transcendental lattice 
\begin{equation}\label{eqn_TA}
    T_A=U(2)^2\oplus D_4.
\end{equation}
Similarly, by Proposition \ref{prop_example_K_fibers}, $U\oplus E_8\oplus D_4\subseteq \NS(K)$ is a finite-index sublattice, since $A$ is very general and $\rho(K)=\rho(A)=14$. Note that $U\oplus E_8\oplus D_4$ has no proper even overlattice, because the discriminant form of $D_4$ does not vanish at any nonzero element. Therefore 
\begin{equation}\label{eqn_example_K_lattice}
    \NS(K)=U\oplus E_8\oplus D_4,\ T_K=U^{\oplus 2}\oplus D_4.
\end{equation}

Now to summarize, we have two rational double covers $p:S\dashrightarrow A$ and $q:A\dashrightarrow K$, which are the quotients by the symplectic involutions $\iota_S$ and $\nu$, respectively. They fit into the following diagram.

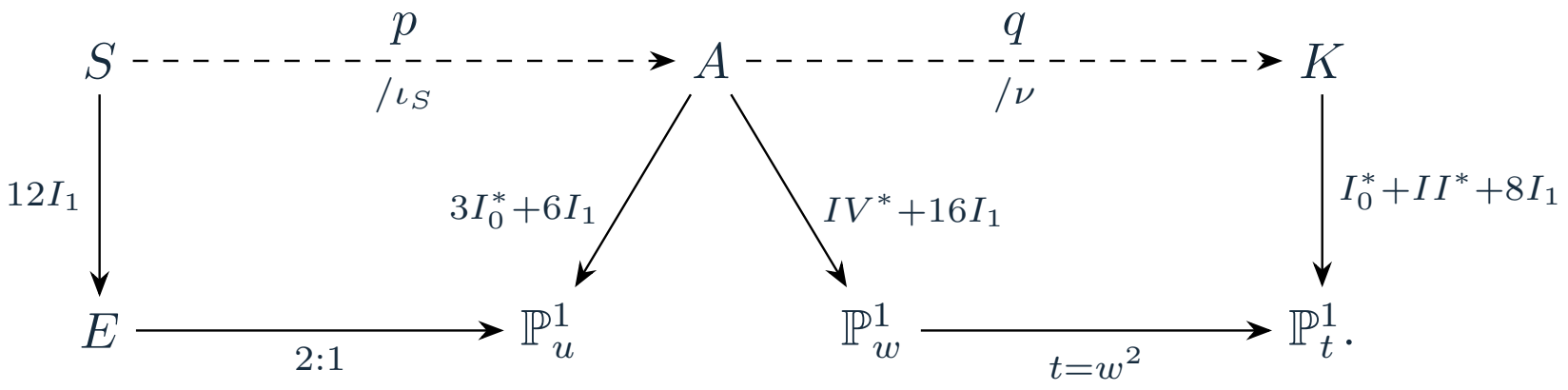
\begin{figure}[h]
  \centering
\begin{tikzpicture}[x=1.25cm,y=1.25cm,>={Stealth[length=1.8mm]},line width=.45pt,
  every node/.style={inner sep=3pt}]
  \node (S) at (0,1.5) {$S$};
  \node (A) at (3.4,1.5) {$A$};
  \node (K) at (6.8,1.5) {$K$};
  \node (E) at (0,0) {$E$};
  \node (Pu) at (2.5,0) {$\mathbb P^1_u$};
  \node (Pw) at (4.3,0) {$\mathbb P^1_w$};
  \node (Pt) at (6.8,0) {$\mathbb P^1_t$.};
  \draw[->,dashed] (S) -- node[above] {$p$} node[below] {$\scriptstyle /\iota_S$} (A);
  \draw[->,dashed] (A) -- node[above] {$q$} node[below] {$\scriptstyle /\nu$} (K);
  \draw[->] (S) -- node[left] {$\scriptstyle 12I_1$} (E);
  \draw[->] (A) -- node[left=1pt,pos=.6] {$\scriptstyle 3I_0^*+6I_1$} (Pu);
  \draw[->] (A) -- node[right=1pt,pos=.6] {$\scriptstyle IV^*+16I_1$} (Pw);
  \draw[->] (K) -- node[right] {$\scriptstyle I_0^*+II^*+8I_1$} (Pt);
  \draw[->] (E) -- node[below] {$\scriptstyle 2:1$} (Pu);
  \draw[->] (Pw) -- node[below] {$\scriptstyle t=w^2$} (Pt);
\end{tikzpicture}
  \caption{Correspondence between $S$ and $K$ when $\ell=0$. The dashed arrows are the quotients by the symplectic involutions $\iota_S$ and $\nu$. The singular fibers are indicated for a general $A$.}
  \label{fig:S-A-K}
\end{figure}

The left square is the base change of the first fibration $A\to \mathbb P^1_u$ via the double cover $E\to \mathbb P^1_u$. The right square is the quotient of the second fibration $A\to \mathbb P^1_w$ by $\nu$.

\begin{proposition}\label{prop_example_HodgeIsometry}
    For very general $A$, the map $S\dashrightarrow A\dashrightarrow K$ induces an integral Hodge isometry
    \begin{displaymath}\tfrac12\,q_*\circ p_*: T_{S}\xrightarrow{\cong} T_K.\end{displaymath}
\end{proposition}
\begin{proof}
Both $p$ and $q$ have degree two and $p_g(S)=p_g(A)=p_g(K)=1$.
By the projection formula and Lemma~\ref{lemma_trans-irreducible},
as in Section \ref{sec_trans_lattices}, the two pushforwards are isomorphisms on rational
transcendental lattices and multiply the pairing by two. So working rationally, we have
    \begin{displaymath}T_{S,\mathbb Q}(4)\xrightarrow[\cong]{p_*} T_{A,\mathbb Q}(2)\xrightarrow[\cong]{q_*}T_{K,\mathbb Q}.\end{displaymath}
    In particular, $\frac12q_*\circ p_*:T_{S,\mathbb Q}\cong T_{K,\mathbb Q}$ is a rational Hodge isometry.

    Working integrally, we first observe that the transcendental lattice $L=U(2)^2\oplus D_4$  \eqref{eqn_TA} of the K3 surface $A$ satisfies 
    \begin{equation}\label{eqn_example_L}
       \{x\in L: x^2\in 4\mathbb Z\}=2L^{\vee},\ \textup{and}\ [L:2L^{\vee}]=4. 
    \end{equation}

     Now $T_S$ and $T_K$ are even lattices of rank eight and discriminant four by Proposition \ref{prop_example_S_lattice} and \eqref{eqn_example_K_lattice}. Since $p_*$ and $q^*$ multiply the pairing by two, the squares of the vectors in $p_*T_S$ and $q^*T_K$ are divisible by four. Hence both sublattices are contained in $2L^{\vee}$. On the other hand, both have discriminant $2^8\cdot 4$, so they have index
     \begin{displaymath}\sqrt{2^8\cdot 4/64}=4\end{displaymath}
     in $L$. Then by \eqref{eqn_example_L} we have 
     \begin{displaymath}p_*T_S=2L^{\vee}=q^*T_K.\end{displaymath}
     Consequently, $q_*p_*T_S=q_*q^*T_K=2T_K$. So $\frac12 q_*p_*:T_S\cong T_K$ is an integral Hodge isometry.
\end{proof}

\begin{corollary}
    The K3 surface $K$ in Proposition \ref{prop_example_K_fibers} is the associated K3 surface of $S$.
\end{corollary}
\begin{proof}
    When $A$ is very general, this follows from Proposition \ref{prop_example_HodgeIsometry}. In general, when $A\to \mathbb P^1_u$ is any elliptic K3 surface with 3 $I_0^*$ fibers, this follows from the specialization and continuity of the period map.
\end{proof}

\section{The degree of the period map}
\label{sec:degree}

\definecolor{EventInk}{HTML}{263946}
\definecolor{EventBlue}{HTML}{295D78}
\definecolor{EventRust}{HTML}{9A4625}
\tikzset{
  event curve/.style={draw=EventBlue,line width=.9pt,line cap=round},
  event focus/.style={draw=EventRust,line width=1.15pt,line cap=round},
  event dashed/.style={draw=EventInk!65,dashed,line width=.65pt},
  event dot/.style={circle,draw=EventInk,fill=EventInk,inner sep=1.4pt},
  event label/.style={font=\footnotesize,text=EventInk,inner sep=1.5pt},
  event arrow/.style={draw=EventInk,line width=.75pt,-{Stealth[length=1.8mm]}}
}
\newcommand{\EventPanel}[3]{%
  \par\noindent\begin{minipage}[c]{.445\linewidth}\centering #1\end{minipage}\hfill
  \begin{minipage}[c]{.53\linewidth}\raggedright\small
    \textbf{#2}\par #3
  \end{minipage}\par}

\subsection{The proof of the theorem modulo supporting lemmas}
\label{sec:proof-overview}

\begin{theorem}\label{thm:degree}
    The degree of the period map $\per\colon M_{\rm ee}\to F_{U\oplus
      E_8}$ is $121\, 576$. 
\end{theorem}

\begin{proof}
  Recall from Section~\ref{sec:hodge-correspondence} that the map from
  the elliptic-elliptic surfaces to the $U\oplus E_8$-polarized K3
  surfaces is composed of several steps:
  $S \longleftrightarrow (X,H,t) \longmapsto J=\Jac(X/\bP^1_t)
  \longmapsto K = \Tw_t(J)$. We want to reverse these steps. By
  \cite{engel2024periods-elliptic} the period map is dominant and
  generically finite. Its degree on coarse moduli spaces is the number of isomorphism classes in
  $\per\inv(K)$ for a very general~$K$. (As usual, very general means
  its period point lies outside of countably many closed subsets.)

  So let us start with a very general $U\oplus E_8$-polarized K3
  surface $K\to\bP^1_s$ with a section and a type $\II^*$-fiber which
  we can put over $s=\infty$. Since $K$ is very general, there are
  $14$ nodal $I_1$ fibers, and all the other fibers are smooth.  The
  point $0\in\bP^1_s$ is \emph{not} intrinsic to~$K$. A priori, any point
  $b\in\bP^1_s$ with a smooth fiber $K_b$ may play its role.
  Setting $t=s-b$, we recover the Jacobian K3 surface $J_b$ as
  $\Tw_t K$.  It has fibers of types $\I_0^*,\IV$ over $t=0,\infty$,
  and all the other fibers are irreducible.

  Next, we want to find the $J_b$-torsors $X\to\bP^1_t$ together with
  nef divisor classes $H$ such that $H^2=2$, $H\cdot\ff=3$ for a fiber
  class $\ff$, and $H$ has the correct intersection numbers with the
  components of the fibers over $0,\infty$, which we list in
  Definition~\ref{def:plane-model}. We call $(X,H,t)$ a \emph{plane
    model over} $(K,b)$. Since the fibers of $J_b$ and $X$ are of the
  same type, $X$ is a smooth projective K3 surface.

  By Lemma~\ref{lem:J-torsors} for a very general $b$ the plane models are in a
  bijection with the pairs of characters
  $\pm\chi\colon \sT/3\sT\to\bF_3$ corresponding to the isotropic
  lines in the quadratic space $W$ of Section~\ref{sec:torsors}, and there are
  $(3^{12}-1)/2$ of them.  Let $\cU\subset\bP^1_s$ be the set of
  points $b$ such that the fiber $K_b$ is smooth. The set of the
  characters $\pm\chi$ forms a local system over $\cU$ and defines a
  proper \'etale morphism of curves $\cC_\cU\to\cU$ of degree
  $(3^{12}-1)/2$.

  In Lemmas~\ref{lem:HS} and~\ref{lem:H-free} we show that unless
  $J_b$ has a section of height 
  $3$ or $6$, the linear system $|H|$ is base point free
  and so $(|H|,t)$ defines a morphism $X\onto\oX\subset\bP^2\times\bP^1_t$. If
  $b$ is very general then the Mordell-Weil group of $J_b$ is trivial,
  and in particular $|H|$ is base point free.
  The fibers of $\oX\to \bP^1_t$ over $0$ and $\infty$ are plane
  curves $L^2M=0$ (a double line $\ell$ and a line $m$) and
  $G=G_1G_2G_3=0$ (three concurrent lines $g_1,g_2,g_3$).
  Since $H^2=2$ and $H\cdot\ff=3$, the morphism $(|H|,t)$ is
  birational onto its image of bidegree $(3,2)$. Thus, from the
  two fibers above, $\oX$ has the equation
  \begin{displaymath}
    F - (G_1G_2G_3)t - \frac{ML^2}{4t} = 0,
    \qquad t=T_0/T_1,
    \qquad \text{for some } F,G_i,L.
  \end{displaymath}
  This is almost the same as the equation in
  Proposition~\ref{prop:X-pencil} except for one crucial difference
  (see Section~\ref{sec:plane-models}). Elliptic-elliptic surfaces are
  in bijection with such equations if, additionally, the point
  $P=g_1\cap g_2\cap g_3$ is in $m$, i.e. $M(P)=0$. If this condition
  is satisfied then by a change of coordinates we can set $P=[1:0:0]$,
  $M=Z$, make $F,G,L$ monic, and then recover a unique
  elliptic-elliptic surface $S$.  So $\deg\per$ is the number of
  points in $\cC_\cU$ for which the plane models satisfy $P\in m$.
  Here $t=0$ determines $b$, since a very general $K$ has no
  automorphisms acting nontrivially on $\bP^1_s$.
  Lemma~\ref{lem:ee-to-plane-model} gives the correspondence for
  regular plane models. The incidence $P\in m$ is irreducible of
  dimension $12-2=10$ modulo coordinate changes. The regularity of a
  plane model is a nonempty open condition. Its complement has
  dimension at most nine and so it misses a very general $K$.

  Now the key idea is to use \emph{a second pencil} given by the
  same equation but with the roles of $m$ and one of the lines
  $g_i$, say $g_3$, interchanged, and treat $X$ as a surface corresponding to
  a pencil
  \begin{displaymath}
    F - (G_1G_2M) t' - \frac{G_3L^2}{4t'}=0,
    \qquad t' =  (G_3/M)t.
  \end{displaymath}

  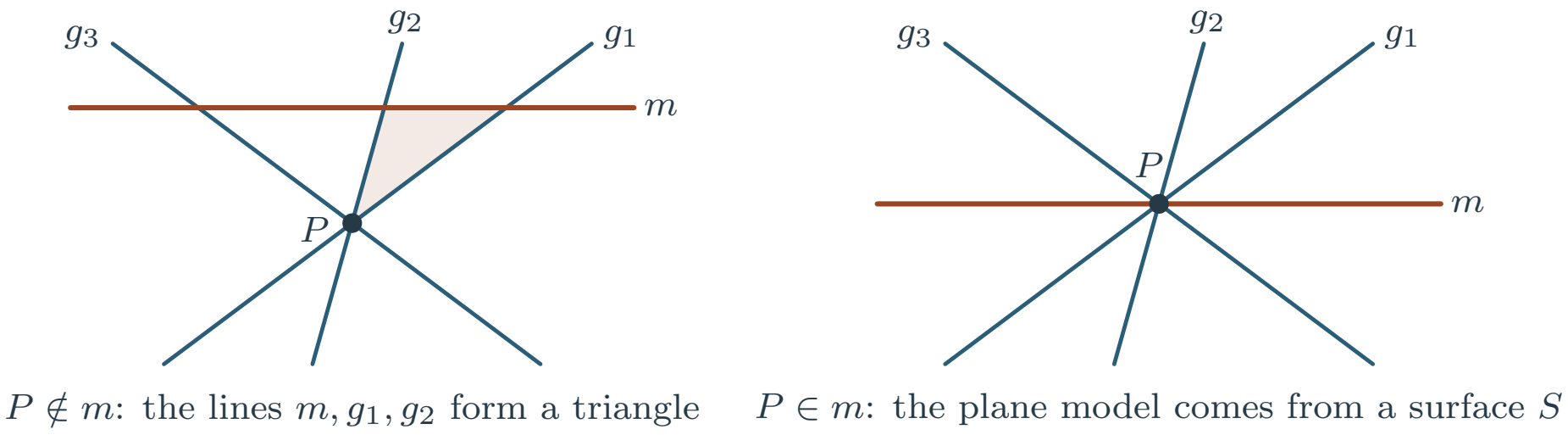
\begin{figure}[htbp]
\centering
\begin{tikzpicture}[x=1cm,y=1cm]
  
  \begin{scope}
    \path[use as bounding box] (-2.9,-1.75) rectangle (2.9,1.5);
    \coordinate (P) at (0,-0.15);
    \fill[EventRust!12] (P)--(1.2,0.75)--(0.25,0.75)--cycle;
    \draw[event curve] (-1.47,-1.25)--(1.87,1.25);
    \draw[event curve] (-0.31,-1.25)--(0.39,1.25);
    \draw[event curve] (1.47,-1.25)--(-1.87,1.25);
    \draw[event focus] (-2.2,0.75)--(2.2,0.75);
    \node[event dot] at (P) {};
    \node[event label,anchor=west] at (2.22,0.75) {$m$};
    \node[event label,anchor=west] at (1.9,1.3) {$g_1$};
    \node[event label,anchor=south] at (0.42,1.27) {$g_2$};
    \node[event label,anchor=east] at (-1.9,1.3) {$g_3$};
    \node[event label,anchor=east] at (-0.12,-0.2) {$P$};
    \node[event label] at (0,-1.6) {$P\notin m$: the lines $m,g_1,g_2$ form a triangle};
  \end{scope}
  \begin{scope}[xshift=6.3cm]
    \path[use as bounding box] (-2.9,-1.75) rectangle (2.9,1.5);
    \coordinate (P) at (0,0);
    \draw[event curve] (-1.67,-1.25)--(1.67,1.25);
    \draw[event curve] (-0.35,-1.25)--(0.35,1.25);
    \draw[event curve] (1.67,-1.25)--(-1.67,1.25);
    \draw[event focus] (-2.2,0)--(2.2,0);
    \node[event dot] at (P) {};
    \node[event label,anchor=west] at (2.22,0) {$m$};
    \node[event label,anchor=west] at (1.7,1.3) {$g_1$};
    \node[event label,anchor=south] at (0.38,1.27) {$g_2$};
    \node[event label,anchor=east] at (-1.7,1.3) {$g_3$};
    \node[event label,anchor=south] at (-0.08,0.15) {$P$};
    \node[event label] at (0,-1.6) {$P\in m$: the plane model comes from a surface $S$};
  \end{scope}
\end{tikzpicture}
\caption{The lines $m,g_1,g_2,g_3$ of a plane model.}
\label{fig:deg-lines}
\end{figure}

Consider the curves $g_1,g_2,m$ in Figure~\ref{fig:deg-lines}. If they
form a triangle then the fiber over $t'=\infty$ has type $\I_3$; if
they are concurrent then this fiber is of type~$\IV$.  Let
$\tC_\cU\to\cC_\cU$ be a $3$-to-$1$ cover parameterizing plane models
together with a choice of one of the curves $g_i$. We call this choice a
\emph{marking} and denote the chosen curve by $g_3$. Now perform the procedure
$X \longmapsto J' \longmapsto K' = \Tw_{t'} J'$ \emph{for this new
pencil}. Generically, when $X$ has an $\I_3$ fiber over $\infty$, on
$K'$ it will become an $\I^*_3$ fiber, corresponding to the root
lattice $D_7$.   On the open set where the second pencil is base
point free and the two distinguished fibers are distinct, this construction
defines $K'$. In this way, we obtain a rational map
$p'\colon \tC_\cU\dashrightarrow F_{U\oplus D_7}$ to
the space of $U\oplus D_7$-polarized K3 surfaces
\cite{dolgachev1996mirror-symmetry,alexeev2025on-lattice}. Let
$\cD_E\subset F_{U\oplus D_7}$ be the Heegner divisor corresponding to
the root lattice $E_8\supset D_7$. For each point of $\cC_\cU$
with $P\in m$, all three markings map to $\cD_E$. Thus the number of
preimages of $\cD_E$ in $\tC_\cU$ is $3\deg\per$ plus the
corrections from the points $b\in\cU$ corresponding to $(X,H)$ on
which the linear system $|H|$ is not free, 
cf. Table~\ref{tab:local-intersections} and
Lemma~\ref{lem:low-height-contributions}.

In addition to $D_7\subset E_8$, there are two more rank-$1$ root lattice
extensions: $D_7\subset D_8$ and $D_7\subset D_7\oplus A_1$. Let 
$\cD_D,\cD_A$ be the corresponding Heegner divisors.

Let $\tC$ be the smooth projective compactification of $\tC_\cU$.
The map $p'$ extends uniquely to a morphism from $\tC$ to the
Baily--Borel compactification $\oF_{U\oplus D_7}^{\rm BB}$.
For a very general $K$, its image avoids the boundary as we explain
in Sections~\ref{sec:section-contributions} and~\ref{sec:infty-contribution}. Let
$I_E,I_D,I_A$ be the degrees of the divisors $p'{}^*(\cD_E)$,
$p'{}^*(\cD_D)$, $p'{}^*(\cD_A)$ on $\tC$. By
Lemmas~\ref{lem:ffp}
and~\ref{lem:low-height-contributions}--\ref{lem:infty}, the remaining
contributions to these 
numbers correspond to the values $b\in\bP^1_s$ for which the Jacobian
fibration $J_b$ acquires a section of height $h\in \{3,6,12,18\}$ and
also to $b=\infty$. Let $N_h$ be the number of the pairs $(b,\pm Q)$
with $b\in\cU$ and a primitive section $Q$ of $J_b$ of height $h$, and
let $I_\infty$ be the contribution from $b=\infty$. Summing up the
columns of Table~\ref{tab:local-intersections}, we get:
\begin{displaymath}
  I_E = 3\deg\per + N_3 + N_6 + I_\infty, \qquad
  I_D = 2N_{12}, \qquad I_A = 2N_{18}.
\end{displaymath}
By Lemma~\ref{lem:linear-relation} there is a linear relation
$252 I_E = 44I_D-I_A$. Thus,
\begin{displaymath}
  I_E = \frac{44I_D-I_A}{252}=\frac{88N_{12}-2N_{18}}{252}, \qquad
  \deg\per = \frac{I_E-N_3-N_6-I_\infty}{3}.
\end{displaymath}
The number $I_\infty$ is computed in Lemma~\ref{lem:I-infty}.  The
numbers $N_h$ are derived from the coefficients of a certain modular
form and, as usual, this modular form is determined by finitely many
(in our case three) conditions. The values of $N_h$ are found in
Lemma~\ref{lem:modular-forms}.  Plugging in, we get $I_E=481\,208$,
$I_\infty=88\,816$ and
\begin{displaymath}
  \deg\per 
    =\frac{481\,208-1\,456-26\,208-88\,816}{3}
    =121\,576.
\end{displaymath}
\end{proof}

\subsection{Plane models}
\label{sec:plane-models}

\begin{definition}\label{def:plane-model}
  Let $\pi\colon X\to\bP^1_t$ be a smooth K3 surface with a genus-$1$
  fibration, with or without a section.   
  Let $H$ be a divisor class on $X$. We say that $(X,H,t)$ is a
  \emph{numerical plane model} if
  \begin{enumerate}
  \item $H^2=2$, $H\cdot\ff =3$ for the fiber class $\ff$.
  \item The fibers over $t\ne 0,\infty$ are irreducible.
  \item The fibers over $0,\infty$ have types $\I_0^*,\IV$ and one has
\begin{displaymath}
\begin{alignedat}{3}
  &(\I_0^*) \quad & X_0
    &= m+2\ell+a_1+a_2+a_3, \qquad
    && H\cdot m=H\cdot\ell=1,\quad H\cdot a_i=0, \\
  &(\IV) & X_\infty
    &= g_1+g_2+g_3,
    && H\cdot g_i=1.
\end{alignedat}
\end{displaymath}
\end{enumerate}
If, in addition, the linear system $|H|$ is base point free then we
call $(X,H,t)$ simply a \emph{plane model}.
\end{definition}

The following is immediate:
\begin{lemma}
  Let $(X,H,t)$ be a plane model. Then the image $\oX$ of the morphism
  $(\varphi_{|H|}, \pi)\colon X\to \bP^2\times\bP^1_t$ is a singular
  K3 surface with ADE singularities defined by the equation
  \begin{displaymath}
    FT_0T_1 - (G_1G_2G_3)T_0^2 - \frac{ML^2}{4}T_1^2=0,
    \quad\text{or, affinely}\quad
    F - (G_1G_2G_3)t - \frac{ML^2}{4t}=0
  \end{displaymath}
  with $t=T_0/T_1$, for some polynomials $F,G_i,M,L$ in $\bP^2$ of
  degrees $3,1,1,1$. It is a family of cubic curves in $\bP^2$
  parameterized by $\bP^1_t$. The fibers of $\oX$ over $0$ and
  $\infty$ are $ML^2 = 0$ and $G_1G_2G_3=0$. The lines $(G_i=0)$ are
  distinct and pass through a common point $P$. 
\end{lemma}
We will denote the lines $M=0$, $L=0$ and $G_i=0$ in $\bP^2$ by the
same letters $m$, $\ell$, $g_i$. We will call a plane model
\emph{regular} if the five lines $m$, $\ell$, $g_1$, $g_2$, $g_3$ are
distinct, $F(P)L(P)\ne0$ and the only singularities of the sextic
$F^2-MG_1G_2G_3L^2=0$ are the three ordinary nodes at $F=L=0$.

\begin{lemma}\label{lem:ee-to-plane-model}
  A generic elliptic-elliptic surface $S$ determines a regular plane
  model satisfying the additional condition $P\in m$. Vice versa, a
  regular plane model with $P\in m$ determines a unique, up to an
  isomorphism, elliptic-elliptic surface $S$.
\end{lemma}
\begin{proof}
  One direction, from a generic elliptic-elliptic surface to a plane
  model, follows from Proposition~\ref{prop:X-pencil}.  
  Vice versa, given a
  regular plane model, by a change of coordinates we can set
  $P=[1:0:0]$, $M=Z$, make $F,G,L$ monic, and then recover a unique
  elliptic-elliptic surface $S$.  Indeed, there are unique
  translations $U\mapsto U+cZ$ and $X\mapsto X+aU+bZ$ that eliminate
  $U^2Z$ in $G$ and the $X^2$ terms in $F$.
  This determines the equations up to the two Weierstrass scalings.
\end{proof}

\subsection{Torsors}
\label{sec:torsors}

Let $\sT=U^2\oplus D_4\oplus E_6$ be the orthogonal lattice of the
primitive sublattice $U\oplus D_4\oplus A_2$ in the K3 lattice. Since
$\det \sT=3^1\cdot 4$, the induced $\bF_3$-valued bilinear form on
$\sT\otimes\bF_3$ has a one-dimensional radical. Let
$W = (\sT\otimes\bF_3)/{\rad}$ be the quotient. Any character
$\bar\chi\colon W\to\bF_3$ has the form $\bar\chi(x) = (w,x)$ for some
$w\in W$.

\begin{lemma}\label{lem:J-torsors}
  Let $K\in F_{U\oplus E_8}$ and $b\in\cU$ be very general. Then every
  plane model over $(K,b)$ has index~$3$, and these plane models are
  in a bijection with the characters
  $\bar\chi = (w,\cdot) \colon W\to\bF_3$ with $(w,w)=0$ and $w\ne0$, up to a
  change of sign. There are $(3^{12}-1)/2$ such pairs of characters
  $\pm\bar\chi$.
\end{lemma}
\begin{proof}
  For very general $K$ and $b$, the Mordell-Weil group
  $\MW(J_b)$ is trivial. Indeed, near $b=\infty$ one has
  $\sT=T_K\oplus N$ as in Lemma~\ref{lem:infty}. A class algebraic for
  all $b$ has zero $N$-component, since the monodromy on $N$ has no
  rational eigenvectors and the periods on $N$ are nonzero. Therefore, it is
  algebraic on $K$, so it is zero. Then
  $\NS(J_b) = U\oplus D_4 \oplus A_2$ and the transcendental lattice
  $T_{J_b}$ of $J_b$ is $\sT$.  Since $H\cdot\ff=3$, a plane model
  must have index $1$ or $3$. If the index is $1$, $X\simeq J_b$ and
  $X$ has a section $O_X$. Since $\MW(J_b)=0$, $H-3O_X$ is trivial on the generic fiber. Then by
  Lemma~\ref{lem:height} below with $\Sigma=O_X$ and $Q_\Sigma=0$, $H\cdot O_X<0$,
  which contradicts the condition that $H$ must be nef. So $X$ must be
  a $J_b$-torsor of index~$3$.
  By the Ogg-Shafarevich theory
  (cf. \cite[\S4.1]{meinsma2024derived-equivalence}), 
  the index-$3$ $J_b$-torsors $X$ are in a
  bijection with the nonzero characters
  $\chi\colon \sT/3\sT \to \bF_3$ and one has
  $T_X=\ker(\sT\to\sT/3\sT\xrightarrow{\chi}\bF_3)$.
  Let $X=X_\chi$ and suppose that $(X,H)$ is a plane model. With
  $\ffp=H+\ff-m-g_3$, the vectors
  \begin{displaymath}
    \la \ff,\ffp\ra \oplus \la \ell,a_1,a_2,a_3\ra \oplus \la g_1,g_2\ra
    \quad\text{span a sublattice}\quad U(3)\oplus D_4\oplus A_2 \subset \NS(X)
  \end{displaymath}
  On the other hand,
  $\det \NS(X) = \det T_X = 3^2 \det \sT = \det\bigl( U(3)\oplus D_4
  \oplus A_2\bigr).$ Thus, $\NS(X) = U(3)\oplus D_4\oplus A_2$. Mod
  $3$ the form on this lattice has a three-dimensional radical. So
  does the form on $T_X=\ker\chi$, since the discriminant
    groups are isomorphic. Let $r\in\sT$ be the generator of the
    radical of $\sT\otimes\bF_3$. If $\chi(r)\ne0$ then the radical of
    $T_X\otimes\bF_3$ is $3\sT/3T_X$ and is one-dimensional. If
    $\chi(r)=0$ then
    $\chi=(w,\cdot)$ and the radical is spanned by $3\sT$, $r$ and
    also by $w$ if $(w,w)=0$. So $\chi=\bar\chi=(w,\cdot)$ with
    $(w,w)=0$.
  Vice versa, let $X=X_\chi$ for $\chi=(w,\cdot)$ for $0\ne w\in W$
  with $(w,w)=0$. One checks that for this choice of $w$ one has
  \begin{displaymath}
    T_X = \ker\chi \simeq U\oplus U(3)\oplus D_4\oplus E_6,
    \quad\text{so}\quad
    \NS(X) = T_X^\perp \simeq U(3)\oplus D_4\oplus A_2.
  \end{displaymath}
  Then there exists a unique class $\ffp$ with $\ffp^2=0$ and
  $\ffp\cdot \ff=3$  which is orthogonal to the
  sublattice $D_4\oplus A_2$ generated by
  $\la\ell,a_1,a_2,a_3\ra \oplus \la g_1,g_2\ra$ and together with
  $\ff$ spans the summand $U(3)$. Here, $m$ is the outer
  component of the $\I_0^*$ fiber whose intersection number with a class
  of fiber degree~$3$ differs in parity from those of the other three.
  Then $H=\ffp-\ff+m+g_3$ satisfies
  the numerical identities of Definition~\ref{def:plane-model}, and
  obviously such a class $H$ is unique.  Finally, $H$ is nef by
  Lemma~\ref{lem:HS} below.
  One has $|\sT/3\sT|=3^{14}$, $|W|=3^{13}$, and a straightforward
  computation shows that there are $(3^{12}-1)/2$ isotropic lines in
  $W$.
\end{proof}

\begin{definition}\label{def:curve-of-models}
  We define the curve of numerical plane models $\cC_\cU$ for $K$
  to be the finite \'etale cover associated to the local system on $\cU$
  whose fiber over a very general $b$ consists of the pairs of
  characters $\pm\chi$ of Lemma~\ref{lem:J-torsors}.
\end{definition}

The cover $\cC_\cU\to\cU$ has degree $(3^{12}-1)/2$. We also get a
variation of complex structures on a topological K3 surface over
$\cC_\cU$.
This gives the torsor of class $\chi|_{T_{J_b}}$ even at the boundary
after base change and simultaneous resolution.
Locally, let $\Delta$ be a small disk in the resulting
parameter curve centered at a point over the boundary.
Choose a flat rational lift $B=\gamma/3$ of $\chi$ over $\Delta$.
Since $B^{0,2}$ varies holomorphically, the construction of
\cite[Ch.~11, Remark~5.15]{huybrechts2016lectures-on-k3} applies in
families and gives the torsor of class $\chi|_{T_{J_b}}$ on every
fiber, including the central one.
The class $H$ stays of type $(1,1)$ since a very general point
of $\Delta$ avoids all proper Hodge loci, and $H^2>0$, so this is
a family of projective K3 pairs $(X,H)$. For every $X$ in this family,
the divisor class $H$ satisfies the numerical identities of
Definition~\ref{def:plane-model}, but it need not be nef. Since
$U(3)\oplus D_4\oplus A_2$ is a primitive sublattice of $H^2(X,\bZ)$
for $b$ very general, it remains a primitive sublattice for \emph{any}
$b\in\cU$.

Let $R$ be the sublattice generated by the fiber components of the
first pencil. On $X$ and $J_b$ the Leray spectral sequence identifies
$R^\perp/\bZ\ff$ with $\sT$. For $\bar v\in\sT$ choose a lift
$v\in R^\perp$ and set $\chi_H(\bar v)=H\cdot v\bmod 3$.
Since $H\cdot(v+n\ff)=H\cdot v+3n$, this residue is well
defined and vanishes exactly when some lift is orthogonal to $H$.  For
very general $b$, $\NS(X)=R+\bZ H$, so $\ker\chi_H=T_X=\ker\chi$. The
last equality holds by Lemma~\ref{lem:J-torsors}. Both characters
identify $\sT/T_X$ with $\bF_3$, so $\chi_H=\pm\chi$. This equality up
to sign extends by parallel transport over the entire $\cC_\cU$.

Lemma~\ref{lem:J-torsors} covers only very general $b$, but for very
general $K$ and \emph{any} $b\in\cU$ every regular plane model $(X,H)$
over $(K,b)$ is the member of this family over
$(b,\pm\chi_H)\in\cC_\cU$. Indeed, regular plane models have
$2+3+2+2+11=20$ parameters: $P$, the three $g_i$, $m$, $\ell$, and the
equation $[G:F:ML^2]\in\bP^{11}$. Since $\dim F_{U\oplus E_8}=10$ and
$\dim(\PGL_3\times\bC^*)=9$, the plane models with a given $K$ form a
family of dimension $\ge1$ modulo coordinate changes, but only
countably many of them lie over each $b$: finitely many $J_b$-torsors
of index $1$ or $3$, each with countably many classes~$H$. So $(X,H)$
deforms over a disk with $K$ fixed and $b$ varying. Since $\chi_H$ is
locally constant, $(b,\pm\chi_H)$ lifts this disk to $\cC_\cU$, giving
a second family. By Lemma~\ref{lem:J-torsors} the two agree for very
general $b$, and therefore for all $b$ by separatedness of families of
polarized K3 surfaces: $4H-\sum_i a_i$ is positive on every fiber
component, so $4H-\sum_i a_i+N\ff$ is ample on both for $N\gg0$.

\medskip

Recall the definition of Shioda height on the Mordell-Weil lattice
$\MW(J/C)$ modulo torsion of an elliptic surface $J\to C$ with a
section $O\subset J$.  For a section $Q$, let $\phi(Q)$ be the
orthogonal projection of $[Q]$ in $\NS(J)_\bQ$ onto the
orthogonal complement of the zero section $O$, the fiber $\ff$, and the components
of the reducible fibers that do not intersect $O$.  Then
$\hgt(Q) = -\phi(Q)^2\in\bQ$.  The Hodge index theorem implies that
$\hgt(Q)\ge 0$ with equality iff $Q$ is torsion. Moreover, $\hgt(Q)\in\bZ$ if the section is narrow,
i.e. it intersects the same components of reducible fibers as the zero
section~$O$.  By \cite[\S11.8]{schutt2010elliptic-surfaces}, one has
\begin{equation}
  \label{eq:shioda-height}
  \hgt(Q) = 2\chi(\cO_{J_b}) +2O\cdot Q - \sum c_i 
  = 4 + 2O\cdot Q - c_0 - c_\infty,
\end{equation}
where $c_0\in \{0,1\}$, $c_\infty\in\{0,2/3\}$ are the contributions
from the reducible fibers at $0$, $\infty$. They are zero precisely when
$Q$ is narrow at the corresponding fibers.
Since $\phi(Q)$ is the projection of $[Q]$ to $\sT_\bQ$, it lies in
$\sT^\vee$. By unimodularity of the K3 lattice and the Shioda--Tate
theorem, $\phi$ identifies $\MW(J_b)$ with the lattice of algebraic
vectors in $\sT^\vee$. 

\begin{lemma}\label{lem:height}
  Suppose that $X$ has a section $\Sigma$. Identify $X$ with $J_b$ and $\Sigma$
  with $O$ and let $Q_\Sigma\in\MW(J_b)$ be given by restricting
  $H-3\Sigma$ to the generic fiber. Then 
  \begin{displaymath}
    \hgt(Q_\Sigma) =
    \begin{cases}
      6H\cdot \Sigma + 12  & \text{if $\Sigma$ meets $m$},\\
      6H\cdot \Sigma + 9 & \text{if $\Sigma$ meets $a_1$, $a_2$ or $a_3$}
    \end{cases}
  \end{displaymath}
  in the fiber over $0\in\bP^1_t$.
\end{lemma}
Note that $Q_\Sigma$ is narrow in the $\IV$ fiber over $\infty$ (because
$A_2^*/A_2\simeq\bZ/3\bZ$), and it is narrow in the $\I_0^*$ fiber over $0$
iff $\Sigma$ meets $m$.
\begin{proof}
  Let $g$ be the component of the fiber
  $g_1+g_2+g_3$ over $\infty$ that meets $\Sigma$. Let 
  \begin{displaymath}
    D =
    \begin{cases}
      H-3\Sigma-g-m                    & \text{if $\Sigma$ meets $m$},\\
      H-3\Sigma-g+(m-3a_i)/2   & \text{if $\Sigma$ meets $a_1$, $a_2$ or $a_3$}
    \end{cases}
  \end{displaymath}
  This class is orthogonal to all fiber components. Therefore,
  $\phi(Q_\Sigma) = D-(D\cdot \Sigma)\ff$. Computing
  $\hgt(Q_\Sigma)=-D^2$ gives the two formulas.
\end{proof}

\begin{lemma}\label{lem:HS}
  For a pair $(X,H)$ in the family of numerical plane models over
  $\cC_\cU$, the divisor $H$ is nef unless $H\cdot \Sigma=-1$ for a
  section $\Sigma$ of $X$, and 
  \begin{displaymath}
    \hgt(Q_\Sigma)=
    \begin{cases}
      6 & \text{if $\Sigma$ meets $m$}, \\
      3 & \text{if $\Sigma$ meets $a_1$, $a_2$ or $a_3$}
    \end{cases}
  \end{displaymath}
\end{lemma}
\begin{proof}
  Let $C$ be an irreducible curve on $X$ with $H\cdot C\le -1$.
  Then $C$ is not a component of a fiber, so 
  $n=C\cdot\ff>0$. Since $3C-nH$ is orthogonal to $\ff$, by the Hodge
  index theorem one has $(3C-nH)^2 \le 0$. Using $C^2\ge -2$, we get
  \begin{displaymath}
    0 \ge (3C-nH)^2 \ge -18 +6n + 2n^2 
  \end{displaymath}
  This implies that $n=1$ and so $C=\Sigma$ is a section. By
  Lemma~\ref{lem:height}, $H\cdot \Sigma\ge -2$ since
  $\hgt(Q_\Sigma)\ge0$. Moreover, in the case $H\cdot \Sigma=-2$, tracing
  through the proof of Lemma~\ref{lem:height}, we get that $\ffp=H+\ff-m-g$
  $= 3(\Sigma+\ff)$. This is impossible since $\la \ffp,\ff\ra$ span a
  primitive sublattice $U(3)$ in $H^2(X,\bZ)$ by the argument after
  Definition~\ref{def:curve-of-models}. Thus, $H\cdot \Sigma=-1$.
\end{proof}

\begin{lemma}\label{lem:H-free}
  For a pair as in the previous lemma, if $H$ is nef then the linear
  system $|H|$ is base point free.
\end{lemma}
\begin{proof}
  By \cite{saint-donat1974projective-models} if $H$ is not base point
  free then $|H|$ has a base component $B$, $H=2E + B$ with $|E|$ an
  elliptic pencil, and $H\cdot E=1$. Then $2\ff\cdot E\le 3$. If
  $\ff\cdot E=0$, then $E=\ff$. But $H\cdot E=1$ and $H\cdot\ff=3$.
  Also, $\ff\cdot E=1$ is impossible because $E$ is not a section of
  $X\to\bP^1_t$.
\end{proof}

\subsection{The second pencil}
\label{sec:second-pencil}

\begin{definition}\label{def:marked-pencil}
    Recall from Section~\ref{sec:proof-overview} the $3$-to-$1$ cover
  $\tC_\cU\to\cC_\cU$ of markings. For the marking
  $g_i$, set $\ffp=\ffp_i=H+\ff-m-g_i$. In the proof of
  Lemma~\ref{lem:J-torsors}, we took $i=3$.
\end{definition}
Recall that $\la \ff,\ffp \ra$ span the summand $U(3)$ in $\NS(X)$ for
a very general $b$, and for any $b$, $\ffp$ is primitive, $\ffp^2=0$
and $\ff\cdot\ffp=3$.  We now are going to investigate this second
pencil $|\ffp|$.

\begin{lemma}\label{lem:ffp-free}
  Unless there is a section $\Sigma$ of $X$ with $\hgt Q_\Sigma\in \{3,6,12\}$,
  the linear system $|\ffp|$ is base point free and determines a
  genus-$1$ fibration $X\to\bP^1$.
\end{lemma}
\begin{proof}
  Let $C$ be an irreducible curve with $\ffp\cdot C = -k<0$.  Let
  $n= \ff\cdot C$.  For any curve $C$ in a fiber of $|\ff|$ one has
  $\ffp\cdot C\ge0$, so $n\ge 1$. The projection of $C$ to the plane $\la
  \ff,\ffp\ra_\bQ$ is $P= (n\ffp - k\ff)/3$. By the Hodge index theorem
  the orthogonal complement of this plane is negative definite, so
  \begin{displaymath}
    -2 \le C^2 \le P^2 = -\frac{2nk}3.
  \end{displaymath}
  So $nk\le 3$. If $n=3$ then $k=1$ and $C=\ffp-\ff/3$, which is
  impossible because $\ff$ is primitive. If $n=2$ then $k=1$ and
  $C'=\ffp-C-\ff$ satisfies $C'{}^2=-2$, $\ff\cdot C'=1$ and $\ffp\cdot
  C' =-2$. By Riemann-Roch, $C'$ is effective and $C'=\Sigma+V$, where $\Sigma$
  is a section of $X$ and $V$ consists of vertical
  components. Finally, if $n=1$ then $C$ itself is a section of $X$.

  So if $\ffp$ is not nef then $\ffp\cdot\Sigma<0$ for a section
  $\Sigma$ of $X$. One has
  $\ffp\cdot\Sigma=H\cdot\Sigma+1-m\cdot\Sigma-g_i\cdot\Sigma$, and
  $H\cdot\Sigma\ge -1$ by Lemma~\ref{lem:HS}. So either $\Sigma$ meets
  $m$ and $H\cdot\Sigma=-1$; or $\Sigma$ meets $m$ and $g_i$, and
  $H\cdot\Sigma=0$; or $\Sigma$ meets some $a_j$ and $g_i$, and
  $H\cdot\Sigma=-1$. By Lemma~\ref{lem:height}, $\hgt(Q_\Sigma)=6$,
  $12$, $3$, respectively, a contradiction.

  Thus, $\ffp$ is nef. Since it is primitive and $\ffp^2=0$,
  $|\ffp|$ is base point free and defines a genus-$1$ fibration.
\end{proof}

\subsection{The three Heegner divisors}
\label{sec:three-divisors}

At this point, as in the proof of Theorem~\ref{thm:degree}, we get a
rational map $p'\colon \tC_\cU\dashrightarrow F_{U\oplus D_7}$ and three Heegner divisors
$\cD_E$, $\cD_D$, $\cD_A$ in $F_{U\oplus D_7}$. 

\begin{lemma}\label{lem:ffp}
  Let $K$ be very general and let $x\in\tC_\cU$ correspond to
  a pair $(X,H)$ with a marking $g_i$. Suppose that $X$ has no section $\Sigma$
  with $\hgt(Q_\Sigma)\in\{3,6,12,18\}$. Then $|H|$ and $|\ffp|$
  are base point free and
  \begin{displaymath}
    p'(x) \notin \cD_D\cup\cD_A, \qquad\text{and}\qquad
    p'(x) \in \cD_E \iff P \in m.
  \end{displaymath}
  The fiber root lattice of $|\ffp|$ is $D_4\oplus A_2$, or
  $D_5\oplus A_2$ if $X$ has a section $\Sigma$ with $\hgt(Q_\Sigma)=9$
  meeting $g_i$.
\end{lemma}
\begin{proof}
  $|H|$ and $|\ffp|$ are free by Lemmas~\ref{lem:HS}, \ref{lem:H-free} and
  \ref{lem:ffp-free}.

  Consider the second pencil $|\ffp|\colon X\to\bP^1$. Generically,
  its singular fibers are $\I_0^*+\I_3+15\I_1$ and the fiber root
  lattice $R'_X$ is $D_4\oplus A_2$. The corresponding K3 surface $K'$
  is obtained by the rule
  $X \longmapsto J'=\Jac(X/\bP^1_{t'}) \longmapsto K' = \Tw_{t'}
  J'$. The way fibers change under a quadratic twist
  $K' = \Tw_{t'} J'$ is explained in
  \cite[\S5.4]{schutt2010elliptic-surfaces}.

  The first row of Table~\ref{tab:fiber-transformations} shows the
  corresponding singular fibers and the fiber root lattice $R_{K'}$ of
  the resulting K3 surface $K'$. The other rows list what happens
  under possible codimension-$1$ degenerations.
  
  \begin{table}[h]
    \centering
      \setlength{\tabcolsep}{5pt}%
      \renewcommand{\arraystretch}{1.2}%
      \begin{tabular}{@{}lllll@{}}
        \toprule
        Case & fibers of $X$ & $R'_X$ & fibers of $K'$ & $R_{K'}$ \\
        \midrule
        generic &$\I_0^* + \I_3 + 15\I_1$ & $D_4 \oplus A_2$
                &$\I_3^* + 15\I_1$ & $D_7$ \\                         
        $\cD_E$ & $\I_0^*+\IV+14\I_1$       & $D_4\oplus A_2$
              & $\II^*+14\I_1$             & $E_8$ \\
        $\cD_D$ & $\I_0^*+\I_4+14\I_1$       & $D_4\oplus A_3$
              & $\I_4^*+14\I_1$            & $D_8$ \\
        $\cD_A$ & $\I_0^*+\I_3+\I_2+13\I_1$  & $D_4\oplus A_2\oplus A_1$
              & $\I_3^*+\I_2+13\I_1$       & $D_7\oplus A_1$ \\
        extra & $\I_1^*+\I_3+14\I_1$       & $D_5\oplus A_2$
              & $\I_3^*+15\I_1$       & $D_7$ \\
        \bottomrule
      \end{tabular}%
      \medskip
    \caption[Singular fibers and fiber root lattices]{Transformations
      of singular fibers and fiber root lattices}
    \label{tab:fiber-transformations}
  \end{table}

  From this table we deduce that if $p'(x)\in \cD_D\cup \cD_A$ then
  the rank of the lattice $R'_X$ spanned by the roots in
  $\ffp^\perp/\bZ\ffp$ increases.
  Vice versa, if the rank increases then $p'(x)\in \cD_D\cup \cD_A$
  except for the ``extra'' case.  Finally, $p'(x)\in\cD_E$ iff
  the lines $g_1,g_2,m$ are concurrent.

  The fiber root lattice
  $\la\ell,a_1,a_2,a_3,g_1,g_2\ra \simeq D_4\oplus A_2\subset R$ of $|\ff|$
  and the classes of its sections $\Sigma$ with $\ffp\cdot\Sigma=0$
  generate $R'_X$. Indeed, since $\ff\cdot\ffp=3$, we can replace any
  root $c\in\ffp^\perp$ by $\pm c+ k\ffp$ in such a way that
  $c\cdot\ff=0$ or $1$. In the first case, $c\in R$. In the second
  case, one has $c=\Sigma+V$ as in the proof of
  Lemma~\ref{lem:ffp-free}, with $\Sigma$ a section of $|\ff|$ and
  $V\in R$.  In that lemma we considered sections $\Sigma$ with
  $\ffp\cdot\Sigma<0$. Here $\ffp\cdot\Sigma=0$ since
  $\ffp\cdot c=\ffp\cdot V=0$. As in that proof, this gives
  $\hgt(Q_\Sigma)\in\{3,9,12,18\}$. So by assumption
  $\hgt(Q_\Sigma)=9$, $H\cdot\Sigma=0$, and $\Sigma$ meets $g_i$ and
  some $a_j$. For a very general $K$, such a section $\Sigma$
    is unique, since two sections with $\ffp_i\cdot\Sigma\le0$ leave
    at most $9$ parameters by the proof of
    Lemma~\ref{lem:low-height-contributions} (Height~$12$). Since
  $\Sigma$ is disjoint from the other curves spanning $R$, we get
  $R'_X\simeq D_5\oplus A_2$, the ``extra'' case of
  Table~\ref{tab:fiber-transformations}.
\end{proof}

As in the proof of Theorem~\ref{thm:degree}, we make the following
definitions: 
\begin{definition}\label{def:intersection-numbers}
  Let $\tC$ be the smooth projective completion of $\tC_\cU$. We will
  use the same letter to denote the extended period map
  $p'\colon \tC \to F_{U\oplus D_7}$. Let $I_E,I_D,I_A$ be the
  degrees of the divisors $p'{}^*(\cD_E)$, $p'{}^*(\cD_D)$,
  $p'{}^*(\cD_A)$ on $\tC$.
\end{definition}

Table~\ref{tab:local-intersections} lists various contributions to
$I_E,I_D,I_A$. Sections refer to sections of $J_b/\bP^1_t$ for the
original pencil.  
\begin{table}[h]
  \centering
  \begin{tabular}{@{}lcccl@{}}
\toprule
Points of $\tC$ & $I_E$ & $I_D$ & $I_A$ \\
\midrule
    Plane models with $P\in m$
   & $3\deg\per$ & $0$ & $0$ \\
Sections of height $3$ or $6$
   & $N_3+N_6$ & $0$ & $0$ \\
Sections of height $12$
   & $0$ & $2N_{12}$ & $0$ \\
Sections of height $18$
   & $0$ & $0$ & $2N_{18}$ \\
$b$ with nodal $K_b$
   & $0$ & $0$ & $0$ \\
$b=\infty$ & $I_\infty$ & $0$ & $0$ \\
\bottomrule
  \end{tabular}
  \medskip
 \caption{Contributions to the degrees of the three divisors on $\tC$.}
  \label{tab:local-intersections}
\end{table}

The multiplicities in the first row are justified by the following local
computation.
Put $z=t'$ and write $K'$ in Weierstrass form $y^2=x^3+A(z)x+B(z)$, where
\begin{displaymath}
  A=-3c^2z^6+d_Ez^5+ez^4+\cdots,\qquad
  B=2c^3z^9+b_8z^8+b_7z^7+\cdots.
\end{displaymath}
For a fiber of type $\I_3^*$ at $\infty$ we have
$\deg(4A^3+27B^2)\le15$. Comparing coefficients, we get
$b_8=-cd_E$ and $d_E^2=12c(b_7+ce)$. At a general point of $\cD_E$
the fiber is of type $\II^*$ and $b_7\ne0$. So we can eliminate
$c$, and $d_E=0$ is a reduced local equation of $\cD_E$.
Similarly, $[z^{15}](4A^3+27B^2)$ and the discriminant of
$4A^3+27B^2$ are reduced local equations of $\cD_D$ and $\cD_A$ at
their general points.
For each marking we can take $G_1=U$, $G_2=Z$, $M=U+Z+aX$ and
$F(P)=1$. Put $C_a=UZM$. For the Aronhold invariant $\Ash$
in~\eqref{eq:J}, extended to all ternary cubics as an $\SL_3$-invariant of degree four, we have
\begin{displaymath}
  A(z)=z^6\Ash(C_a-z^{-1}F+O(z^{-2})),\qquad
  \Ash(C_a-\epsilon X^3)=-a^4/48+\epsilon a/2.
\end{displaymath}
Since $\Ash$ has weight four under rescaling $X$, in computing
$d_E=[z^5]A$ modulo $a^2$ we only need the term $X^3$ of $F$.
So $d_E=a/2+O(a^2)$. At a general point of the divisor $a=M(P)=0$,
the map to $K$ is just the period map $\per$ with a choice of marking,
hence generically \'etale. Thus for a very general $K$, $a$ is a
local parameter on $\tC$. Each marking contributes $1$ to $I_E$,
giving $3\deg\per$ in all.

We check the remaining rows of Table~\ref{tab:local-intersections} in
Sections~\ref{sec:section-contributions}
and~\ref{sec:infty-contribution}.

\subsection{Contributions from sections of low height}
\label{sec:section-contributions}

\begin{lemma}\label{lem:low-height-contributions}
  For very general $K$, the pairs $(b,\pm Q)$ with $Q$ a primitive
  section of $J_b$ of height $3,6,12$ or $18$ give the contributions
  to $I_E,I_D,I_A$ listed in Table~\ref{tab:local-intersections}.
\end{lemma}
\begin{proof}
  Along the way we show that for very general $K$: at heights $3$
  and $6$ the second pencil has no reducible fibers besides those
  described; at height $6$ the point $O\cap Q$ lies on a smooth fiber;
  at heights $12$ and $18$ the class $H$ is nef.
  When $H$ is nef, no two sections
  $\Sigma$ with $\ffp_i\cdot\Sigma\le0$ occur together, and none occurs
  together with $P\in m$.
  At height $3$, $\ffp_3\cdot O=\ffp_3\cdot Q=-1$, but
  $\Sigma=Q$ gives the imprimitive double $Q_\Sigma=-2Q$.

  By Section~\ref{sec:torsors},
  $\phi$ identifies $\MW(J_b)$ with the primitive sublattice of
  algebraic vectors in $\sT^\vee$. By \eqref{eq:shioda-height}, $Q$ is narrow at $\infty$,
  so one has $w=-2\phi(Q)\in\sT$ since $2D_4^\vee\subset D_4$.  Thus,
  $\chi_Q(v)=(\phi(Q),v)\bmod3$ is nonzero. Otherwise,
  $w/3\in\sT^\vee$ is algebraic, so $w/3=\phi(S)$ and $Q=3(Q+S)$.  It is represented by $w$
  and is isotropic since $w^2=-4\hgt(Q)$.  On the numerical plane
  model labeled by $\pm\chi_Q$ we have
  $(H-\tilde w,R^\perp)\subset 3\bZ$ for a lift
  $\tilde w\in R^\perp$ of $w$, after choosing the sign.  Since
  $\tilde w$ is algebraic and $R$ primitive, unimodularity of the K3
  lattice implies that $H-\tilde w\in R+3\NS(X)$. Thus,
  $H-\tilde w=V_0+3D$ with $V_0\in R$ and
  $D\in\NS(X)$. Intersecting with $f$ gives $D\cdot f=1$, so by
  Riemann–Roch on the generic fiber, $X$ has a section $\Sigma$. The divisor
  $H-3\Sigma$ induces $\chi_{Q_\Sigma}$, so the label is unique and
  $Q_\Sigma\equiv Q\bmod 3\MW(J_b)$ up to a sign.  Since $Q_{\Sigma+Q'}=Q_\Sigma-3Q'$, we
  may take $Q_\Sigma=Q$ and identify $X=J_b$, $\Sigma=O$.

  We claim that the period curve of $J_b$ intersects the hyperplane
  $\phi(Q)^\perp$ transversally at $b$. Indeed, a section $C$ deforms
  to first order if its class stays of type $(1,1)$ since
  $H^1(\cO(C))=0$.  For heights $3$ and $6$ we substitute
  $(x,y)=(tq,t^2r)$ and $(q/d^2,r/d^3)$, respectively, in
  $y^2=x^3+t^2z^2Ax+t^3z^2B$ over $[t:z]$, with a linear form $d$. The
  conditions $tr^2\equiv q^3\bmod z^2$ and $r^2\equiv q^3\bmod t^2z^2d^4$
  are independent since $r$ is a unit in each case. At height $3$ we can
  take any $A$ and at height $6$ the equation determines $A$ modulo
  $td^2$. In both cases it then determines $B$.

  At heights $12$ and $18$ we show below that for a general variation $F+\epsilon F_1$ with a
    general cubic $F_1$ the section $\Sigma$ does not lift to first order on $X$.
    Then neither does $Q$ on $J_b$, since $H-3\Sigma\mapsto\phi(Q)$ and the Leray
    spectral sequences identify the Hodge variations on $\sT_\bQ$. Thus in
  the family of pairs $(K,b)$ we get generically reduced divisors,
  \'etale over a very general $K$.

  In each case below let $\rho_1,\ldots,\rho_n$ be the roots in
  the order of reflection, and let $\cX$ be the total space of the
  family of the surfaces $X$ over a neighborhood of our point in $\tC$. Transporting $\rho_i$ back to $X$ gives
  $\delta_i=s_{\rho_1}\cdots s_{\rho_{i-1}}(\rho_i)\equiv O$, $Q$ or $O+Q\bmod R$.
  Since $H-2O-Q\in R$, $(\hodge,\delta_i)$ has a simple zero for a
  local generator $\hodge$ of the Hodge line.  So
  the curve $\rho_i$ has normal bundle $\cO(-1)^{\oplus2}$ in the threefold
  obtained from $\cX$ by the first $i-1$ flops, and
  its flop induces the reflection. The resulting nef pencil extends by
  cohomology and base change. Its twisted Jacobian gives the limiting
  period of $K'$. Let $u,v$ be the twist points of the second pencil.
  Twisting $J'\colon y^2=x^3+(z-u)^2Ax+(z-u)^3B$ replaces $z-u$ by
  $z-v$, so the twist is trivial for $u=v$.

\medskip{\bf Height $\bm{3}$.}  By \eqref{eq:shioda-height} and
Lemma~\ref{lem:height}, $Q\cdot O = 0$, $H\cdot \Sigma = -1$, and $\Sigma$
meets an $a_i$, say $a_1$.  Since $H-2O-Q$ is vertical, its
intersection numbers with the four outer components of the
$\mathrm I_0^*$ fiber have the same parity. Thus $Q$ meets $m$.
Comparing the intersection numbers with $O$ and components of
reducible fibers, we get
  \begin{displaymath}
    H = 2O + Q + \ff + a_1 + g_3.
  \end{displaymath}

  The configuration of curves on $X$ is shown in the picture
  below. Indeed, $O$ and $Q$ meet the same component $g_3$ at
  $t=\infty$. At $t=0$, $O$ meets $a_1$ and $Q$ meets $m$.

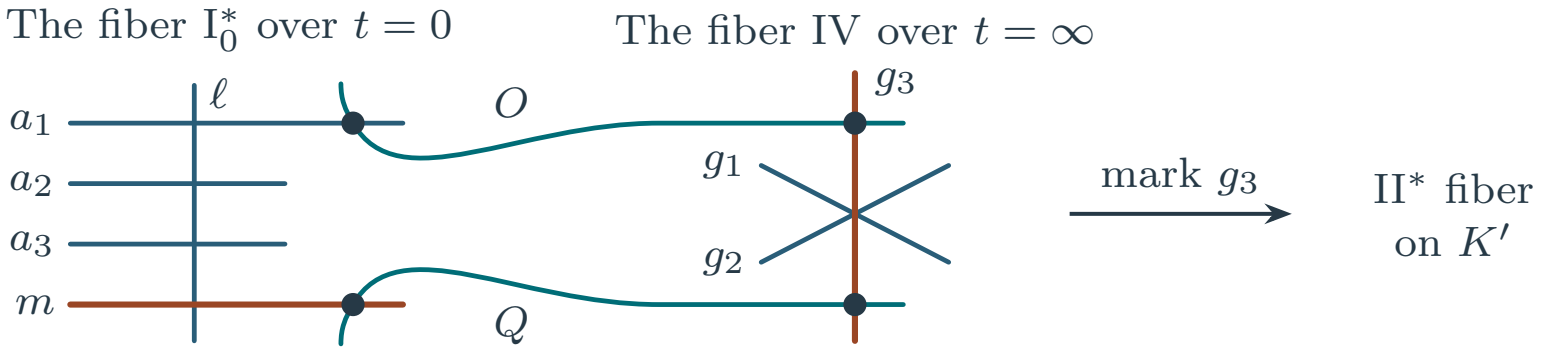
\begin{center}
\begin{tikzpicture}[x=1cm,y=1cm]
  \path[use as bounding box] (0,0) rectangle (10.7,2.32);
  \node[event label] at (1.58,2.12) {The fiber $\mathrm I_0^*$ over $t=0$};
  \node[event label] at (5.72,2.12) {The fiber $\mathrm{IV}$ over $t=\infty$};

  \draw[event curve] (1.35,.06)--(1.35,1.75);
  \node[event label,anchor=west] at (1.39,1.70) {$\ell$};
  \draw[event curve] (.53,1.50)--(2.73,1.50);
  \draw[event curve] (.53,1.10)--(1.95,1.10);
  \draw[event curve] (.53,.70)--(1.95,.70);
  \draw[event focus] (.53,.30)--(2.73,.30);
  \node[event label,anchor=east] at (.49,1.50) {$a_1$};
  \node[event label,anchor=east] at (.49,1.10) {$a_2$};
  \node[event label,anchor=east] at (.49,.70) {$a_3$};
  \node[event label,anchor=east] at (.49,.30) {$m$};

  \draw[event curve] (5.10,1.22)--(6.34,.58);
  \draw[event curve] (5.10,.58)--(6.34,1.22);
  \draw[event focus] (5.72,.06)--(5.72,1.83);
  \node[event label,anchor=east] at (5.06,1.22) {$g_1$};
  \node[event label,anchor=east] at (5.06,.58) {$g_2$};
  \node[event label,anchor=west] at (5.79,1.77) {$g_3$};

  \draw[event curve,draw=UrlTeal] (2.32,1.76) to[out=-90,in=120] (2.40,1.50)
    .. controls (2.70,.98) and (3.50,1.50) .. (4.42,1.50) -- (6.04,1.50);
  \draw[event curve,draw=UrlTeal] (2.32,.04) to[out=90,in=-120] (2.40,.30)
    .. controls (2.70,.82) and (3.50,.30) .. (4.42,.30) -- (6.04,.30);
  \node[event label] at (3.45,1.64) {$O$};
  \node[event label] at (3.45,.16) {$Q$};
  \foreach \x/\y in {2.40/1.50,2.40/.30,5.72/1.50,5.72/.30}
    \node[event dot] at (\x,\y) {};

  \draw[event arrow] (7.14,.90)--(8.61,.90);
  \node[event label,anchor=south] at (7.875,.96) {mark $g_3$};
  \node[event label,align=center] at (9.68,.90) {$\mathrm{II}^*$ fiber\\on $K'$};
\end{tikzpicture}
\end{center}

  Since $H\cdot O=-1$ and $(H-O)\cdot a_1=-1$, the linear system
  $|H|$ has the fixed part $O+a_1$. Its moving part is
  \begin{displaymath}
    D=H-O-a_1=f+O+g_3+Q.
  \end{displaymath}
  One checks that $|D|$ is base point free and that it contracts two
  disjoint chains of type $A_3$, $a_2-\ell-a_3$ and $O-g_3-Q$.

  \emph{Mark $g_3$.} We have
  \begin{displaymath}
    f'_3=H+f-m-g_3
    =f+2O+2a_1+2\ell+a_2+a_3+Q.
  \end{displaymath}
  We perform a series of reflections in the $(-2)$-vectors $O$, $a_1$,
  $\ell$, $a_2$, $a_3$, $\ell$, $a_1$, $O$, $Q$ in sequence.  These
  reflections correspond to flops in a one-parameter family of plane
  models degenerating to $(X,H)$.  The composition of these
  reflections fixes $g_1,g_2,\ell$ and interchanges
  $a_2,a_3$. At each step the intersection number with the next
  curve is $-1$, so we subtract its class. The product of the
  reflections sends $\ffp_3$ to $\ff$. Therefore, the new pencil becomes the
  original pencil and $K'\simeq K$.

  It remains to show that this marking contributes $1$ to $I_E$. On a
  nearby surface the fiber of $|\ffp_3|$ over $t'=\infty$ is
  $g_1+g_2+m'$ with $m'=H-m$, and after the flops $m'$ specializes to
  $g_3$.
  As $X$ varies along $\tC$, transport the classes of $O,Q$.
  The period $\epsilon=(\hodge,O)$ has a simple zero, so it is a local
  parameter. Writing $\hodge(\epsilon)\equiv\hodge(0)+\epsilon\theta
  \bmod\epsilon^2$ gives $\theta\cdot O=1$ and, since $H-2O-Q\in R$,
  $\theta\cdot Q=-2$. Near the fiber of type
  $\IV$ the reflections add $k(O-Q)$ to $\theta$, where $k=2$ here
  and $k=1$ for height $6$ below. This change is trivial near $g_1\cup g_2$
  since $O,Q$ miss both curves. The holomorphic two-form gives
  $N_{g_3/X}\simeq\Omega^1_{g_3}$. Before the flops $g_3$ deforms with $X$ as a
  component of the fiber $\IV$. Relative to that deformation and under
  this identification, the
  first-order deformation of $g_3$ after the flops is given by a differential on
  $g_3\simeq\bP^1$ with just two simple poles, at $O\cap g_3$
  and $Q\cap g_3$, where the two families differ.
  In the flop $xy=w^2-s^2$ over $s$, the coordinates $(w\pm s)/x$
  differ by $2s/x$, with $x$ a parameter on $g_3$ by transversality.
  Thus each flop of a $\rho_i$ meeting $g_3$ adds a simple
  pole with residue proportional to $\theta\cdot\delta_i$; in total the
  residues at $O\cap g_3$ and $Q\cap g_3$ are proportional to $k$ and
  $-k$. It has no
  zeros, so $g_3$ moves off $g_1\cap g_2$ to first order. 
  In the coordinates of Section~\ref{sec:three-divisors}, the third line
  has equation $U+Z+aX=0$. Thus $a$ has a simple zero. Since $d_E=a/2+O(a^2)$ by Section~\ref{sec:three-divisors},
  this marking contributes $1$ to $I_E$.

  \emph{Mark $g_1$ (or $g_2$, by symmetry).}
  In this case
  \begin{displaymath}
    f'_1=a_2+a_3+2\ell+2a_1+2O+2g_3+Q+g_2.
  \end{displaymath}
  As we see from the picture, this is an $\mathrm I_3^*$ fiber. In
  particular $f'_1$ is nef. The two distinguished fibers of the
  second pencil coalesce, so the limiting quadratic twist is trivial
  and $K'=J'$. In any other reducible fiber the components have
  positive $\ff$-degrees adding up to $3$ with multiplicities.
  So one is a section $\Sigma'$ of $|\ff|$ meeting $m$ and disjoint
  from $O,Q,g_3$.

  Taking $\Sigma'$ as origin, write $O,Q$ in the Weierstrass equation
  above as $(zu_j,zv_j)$, $j=1,2$, with $\deg u_j=3$, $\deg v_j=5$.
  These determine $A,B$.
  At $t=0$ we have $t\mid u_1$, $t^2\mid v_1$ and
  $v_2^2\equiv zu_2^3\bmod t^2$. Also $z\mid v_1-v_2$ since both
  meet $g_3$, and $u_1-u_2\mid v_1+v_2$ since they are disjoint.
  These conditions are independent: since $t\nmid u_2$, for fixed
  $u_j$ they fix $v_1,v_2$ modulo $t^2$ up to sign and are linear and
  independent in the remaining coefficients.
  Modulo the two scalings this leaves at most $20-3-2-1-3-2=9$
  parameters, versus $10$ parameters for $K$. Thus $R_{K'}=D_7$ and there is no
  contribution to any of the three divisors.
  
  \medskip

  \medskip{\bf Height $\bm{6}$.}
  By \eqref{eq:shioda-height} and Lemma~\ref{lem:height},
  $H\cdot O=-1$, $O\cdot Q=1$, and both sections meet $m$ and, say,
  $g_3$. The congruence on $r$ leaves $d$ free, so generically
  $tzq\ne0$ at $d=0$. Adding $(td^2\alpha,-q\alpha)$ to $(A,B)$ for a linear form $\alpha$ preserves $Q$ and varies the discriminant there. Thus $O\cap Q$
  lies on a smooth fiber for very general $K$. As above, one has $H=2O+Q+m+g_3$.

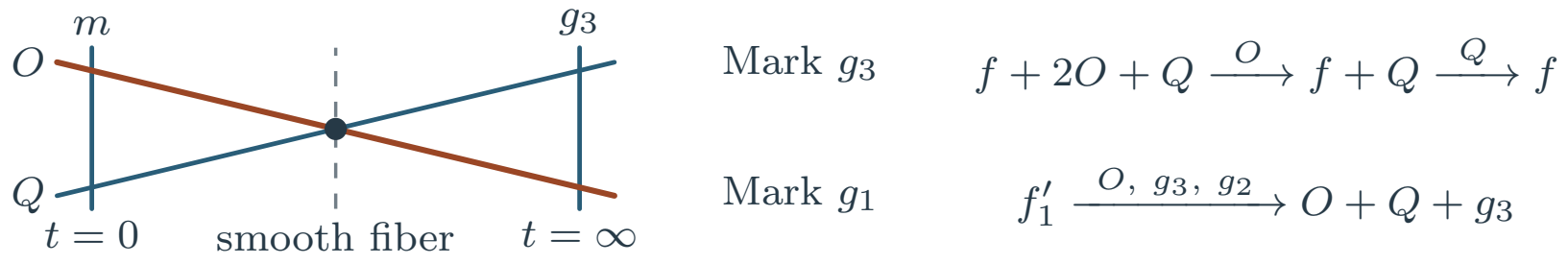
\begin{center}
\begin{tikzpicture}[x=1cm,y=1cm]
  \path[use as bounding box] (0,0) rectangle (11.1,1.93);
  \draw[event curve] (.60,.42)--(.60,1.53);
  \draw[event curve] (3.96,.42)--(3.96,1.53);
  \draw[event dashed] (2.28,.42)--(2.28,1.53);
  \draw[event focus] (.36,1.43)--(4.20,.51);
  \draw[event curve] (.36,.51)--(4.20,1.43);
  \node[event dot] at (2.28,.97) {};
  \node[event label,anchor=east] at (.34,1.43) {$O$};
  \node[event label,anchor=east] at (.34,.51) {$Q$};
  \node[event label,anchor=south] at (.60,1.56) {$m$};
  \node[event label,anchor=south] at (3.96,1.56) {$g_3$};
  \node[event label,anchor=north] at (.60,.39) {$t=0$};
  \node[event label,anchor=north] at (2.28,.39) {smooth fiber};
  \node[event label,anchor=north] at (3.96,.39) {$t=\infty$};
  \node[event label,anchor=west] at (4.88,1.42) {Mark $g_3$};
  \node[event label,anchor=west] at (4.88,.52) {Mark $g_1$};
  \node[event label] at (8.69,1.42)
    {$\displaystyle \ff+2O+Q\xrightarrow{\ O\ }\ff+Q\xrightarrow{\ Q\ }\ff$};
  \node[event label] at (8.69,.52)
    {$\displaystyle \ffp_1\xrightarrow{\ O,\ g_3,\ g_2\ }O+Q+g_3$};
\end{tikzpicture}
\end{center}

\emph{Mark $g_3$.} Reflecting $\ffp_3=\ff+2O+Q$ first in $O$ and then
in $Q$ gives $\ff$. Thus $K'\simeq K$.
Here, $(\theta+O)\cdot Q=-1$, giving $k=1$ above, so this marking again contributes $1$ to $I_E$.

  \emph{Mark $g_1$ or $g_2$.} For $g_1$, reflecting
  $\ffp_1=2O+Q+2g_3+g_2$ in $O,g_3,g_2$ in turn leaves the
  triangle $O+Q+g_3$. Outside the triangle only $\ell,a_1,a_2,a_3$ are
  vertical for both pencils. Since $\ff\cdot(O+Q+g_3)=2$, if the
  fiber root lattice had rank $>6$, some component disjoint from
  the triangle would be a section $\Sigma'$ of $|\ff|$.

  Taking $\Sigma'$ as origin again, we have $u_1-u_2=dh$,
  $zd\mid v_1-v_2$ and $h\mid v_1+v_2$ since $O,Q$ meet over $d=0$.
  If $\Sigma'$ meets $m$, fixing $A(0)$ determines
  $v_j$ modulo $t^3$ up to sign, since
  $v_j^2\equiv zu_j^3+t^2zA u_j\bmod t^3$.
  Thus we have at most $20+1-6-2-2-2=9$ parameters.
  Indeed, $d$ is a factor of $u_1-u_2$, and each factor $t$ of $h$
  imposes a condition on the $u_j$ instead of the $v_j$.
  For $t\nmid h$ the conditions $zd\mid v_1-v_2$ and $h\mid v_1+v_2$
  are linear and independent in the remaining coefficients of the $v_j$.
  If $\Sigma'$ meets an $a_i$, then $t\mid u_j$, $t^2\mid v_j$ and
  $t^2\mid u_1-u_2$ since both sections meet $m$. Together with
  $zd\mid v_1-v_2$ this gives $20-6-1-2-2=9$ again, all conditions being linear and independent.
  So the only reducible fibers are $\I_0^*$ and $\I_3$. Thus $R_{K'}=D_7$ and neither marking contributes.

  \medskip
  \medskip{\bf Height $\bm{12}$.}
  We take $Q$ primitive. Indeed, if $Q=2Q'$, taking $Q'$ as origin
  gives $Q_{Q'}=Q-3Q'=-Q'$ of height $3$, a case already considered.
  By Lemma~\ref{lem:height}, $H\cdot O=0$ and $O$ meets $m$ and,
  say, $g_3$.

  Here and at height $18$,
  $H$ is nef. Otherwise by Lemma~\ref{lem:HS} we are in one of the
  preceding cases, where a section meeting $m$ of $H$-degree $0$ or
  $1$ gives either the double just excluded or a section $\Sigma'$ as above.
  Thus $|H|$ is free by Lemma~\ref{lem:H-free}.

  If $\ffp_i\cdot\Sigma\le0$ then $H\cdot\Sigma=0$ or $1$.
  In the first case $F(p)=0$ at $p\in(\ell\cup m)\cap g_j$ for some $j$.
  In the second case the image is a line. If it is $m$ or a $g_j$,
  two factors must cancel in $t=F/G$ or $t=ML^2/(4F)$. Otherwise
  $t'=tG_i/M$ is constant, say $\tau$. This prescribes $F$ on the
  line, four conditions with three parameters (the line and $\tau$).

  Two such sections leave at most $11-2=9$ parameters. Indeed,
  evaluations at distinct points are independent, and a line through
  a given point depends on one parameter. Two distinct lines impose
  seven conditions on $F$ and
  the prescribed values must agree at their intersection. The other lift of the same line is given by
  $t=L^2/(4\tau G_jG_k)$, which is of degree two in general,
  where $\{i,j,k\}=\{1,2,3\}$, so it is not a section.
  The condition $M(P)=0$ on the lines is independent of either
  condition on $F$.

  At height $12$, $|H|$ contracts $O$ to
  $P_3=m\cap g_3$, so $F(P_3)=0$. For a general variation
  $F+\epsilon F_1$ we have $F_1(P_3)\ne0$, so $O$ does not lift to first
  order. Write $m+O+m'$ for the inverse
  image of the line $m$.

  \emph{Mark $g_3$.} We have $\ffp_3\cdot O=-1$. Reflecting in $O$
  gives $\ffp_3-O=m'+g_1+g_2$, a triangle. Thus $K'$ has an
  $\I_3^*$ fiber and there is no contribution.

  \emph{Mark $g_1$ or $g_2$.} For $g_1$ we get
  $\ffp_1=m'+O+g_3+g_2$. Over $P_3$ the curve $O$ separates
  $m'$ and $g_3$, as in the picture. Thus $\I_4$ twists to
  $\I_4^*$. Before resolution the vertices of the plane
  triangle are $m\cap g_2$, $P_3=m\cap g_3$ and $P=g_2\cap g_3$.
  For $v=1/t'$ the smoothing parameter at each vertex $p$
  is $vF(p)+O(v^2)$ up to a unit. Thus the coefficient of $v^9$
  in the twisted discriminant is a unit times $\prod_p F(p)$.
  Only $F(P_3)$ vanishes, so each marking contributes $1$ to $I_D$.

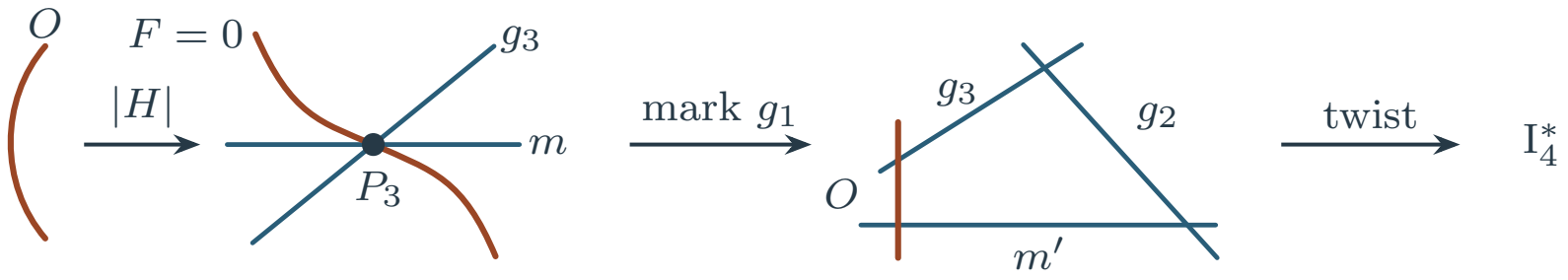
\begin{center}
\begin{tikzpicture}[x=1cm,y=1cm]
  \path[use as bounding box] (0,0) rectangle (11.1,1.93);
  \draw[event focus] (.43,.32) .. controls (.12,.68) and (.12,1.25) .. (.43,1.61);
  \node[event label,anchor=south] at (.43,1.61) {$O$};
  \draw[event arrow] (.69,.95)--(1.47,.95);
  \node[event label,anchor=south] at (1.08,1.00) {$|H|$};
  \coordinate (heightq) at (2.63,.95);
  \draw[event curve] (1.65,.95)--(3.61,.95);
  \draw[event curve] (1.82,.29)--(3.44,1.61);
  \draw[event focus] (1.84,1.69)
      .. controls (2.08,1.14) and (2.28,1.10) .. (heightq)
      .. controls (3.04,.77) and (3.23,.72) .. (3.45,.20);
  \node[event dot] at (heightq) {};
  \node[event label,anchor=west] at (3.61,.95) {$m$};
  \node[event label,anchor=south west] at (3.42,1.51) {$g_3$};
  \node[event label,anchor=east] at (1.82,1.70) {$F=0$};
  \node[event label,anchor=north] at (2.67,.83) {$P_3$};
  \draw[event arrow] (4.35,.95)--(5.57,.95);
  \node[event label,anchor=south] at (4.96,1.00) {mark $g_1$};
  \draw[event curve] (5.90,.41)--(8.28,.41);
  \draw[event curve] (6.03,.77)--(7.38,1.62);
  \draw[event curve] (6.99,1.62)--(8.29,.19);
  \draw[event focus] (6.15,1.10)--(6.15,.19);
  \node[event label,anchor=east] at (5.95,.62) {$O$};
  \node[event label,anchor=south] at (6.55,1.15) {$g_3$};
  \node[event label,anchor=west] at (7.69,1.14) {$g_2$};
  \node[event label,anchor=north] at (7.10,.39) {$m'$};
  \draw[event arrow] (8.72,.95)--(9.92,.95);
  \node[event label,anchor=south] at (9.32,1.00) {twist};
  \node[event label] at (10.47,.95) {$\mathrm I_4^*$};
\end{tikzpicture}
\end{center}

  \medskip
  \medskip{\bf Height $\bm{18}$.}
  By Lemma~\ref{lem:height}, $H\cdot O=1$ and $O$ meets $m$ and,
  say, $g_3$. Thus $\ffp_i\cdot O=1-g_i\cdot O$, so only $g_3$
  contributes.

  \emph{Mark $g_3$.} The image of $O$ is a line on which
  $t'=tG_3/M$ is constant, say $\tau\ne0,\infty$. The cubic over
  $\tau$ splits into this line and a conic meeting transversally
  at two points. This gives an $\I_2$ fiber, unchanged by the twist.

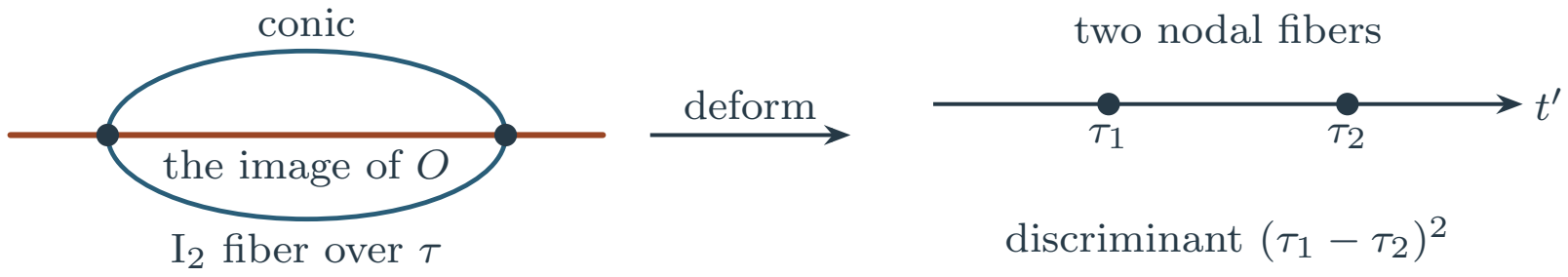
\begin{center}
\begin{tikzpicture}[x=1cm,y=1cm]
  \path[use as bounding box] (0,0) rectangle (11.1,1.95);
  \draw[event curve] (2.14,.98) ellipse [x radius=1.35,y radius=.57];
  \draw[event focus] (.13,.98)--(4.15,.98);
  \node[event dot] at (.79,.98) {};
  \node[event dot] at (3.49,.98) {};
  \node[event label,anchor=south] at (2.14,1.59) {conic};
  \node[event label,anchor=north] at (2.14,.94) {the image of $O$};
  \node[event label,anchor=north] at (2.14,.37) {$\mathrm I_2$ fiber over $\tau$};
  \draw[event arrow] (4.47,.98)--(5.83,.98);
  \node[event label,anchor=south] at (5.15,1.03) {deform};
  \node[event label] at (8.39,1.70) {two nodal fibers};
  \draw[event arrow] (6.39,1.19)--(10.39,1.19);
  \node[event label,anchor=west] at (10.41,1.19) {$t'$};
  \node[event dot] at (7.58,1.19) {};
  \node[event dot] at (9.20,1.19) {};
  \node[event label,anchor=north] at (7.58,1.11) {$\tau_1$};
  \node[event label,anchor=north] at (9.20,1.11) {$\tau_2$};
  \node[event label] at (8.39,.27) {discriminant $(\tau_1-\tau_2)^2$};
\end{tikzpicture}
\end{center}

Let us write $C(p,t')=0$ for the cubic equation for the second pencil.
At its two nodes $p_i$ we have $C_{t'}(p_i,\tau)\ne0$ by smoothness of
the total space. For a general variation $C+\epsilon F_1$ the nodes move to the fibers over $t'=\tau_i(\epsilon)$.
Differentiating $C+\epsilon F_1=0$ at the
nodes gives $\tau_i'(0)=-F_1(p_i)/C_{t'}(p_i,\tau)$.
Since the two evaluations are independent, $\tau_1'(0)\ne\tau_2'(0)$.
So $O$ does not lift to first order, and $\tau_1-\tau_2$ has a
simple zero on our curve by transversality. On $K'$ the
parameters $\tau_1,\tau_2$ are unordered roots of the discriminant, so the local equation of $\cD_A$ pulls back to
$(\tau_1-\tau_2)^2$ up to a unit, contributing $2$ to $I_A$.
\end{proof}

\subsection{The contributions from points $\bm{b\in \bP^1_s\setminus\cU}$}
\label{sec:infty-contribution}

Let $x\in\tC$ lie over $b_0\in\bP^1_s\setminus\cU$.
After a base change choose a branch through $x$ with character $\pm\chi$
and marking $g_i$. After simultaneous resolution, $J_b$ and $X$ have
limits $J_0$ and $X_0$ as $b\to b_0$. One has $T_{J_0}\subset\sT$, and $X_0$ is
the $J_0$-torsor defined by $\chi|_{T_{J_0}}$.
The annihilator of $T_{J_0}$ in $W$
is anisotropic. At a node $T_{J_0}=n^\perp$ in $\sT$ for $n=2e_5\in D_5$,
so the annihilator is $\bF_3\bar n$ with $n^2=-4$. At infinity it is
$w=0$ with $q=\sigma^2$ (Lemma~\ref{lem:infty}). Since $\chi$
is nonzero and isotropic, $\chi|_{T_{J_0}}\ne0$.
Hence $X_0$ has index~$3$.  By
the proof of Lemma~\ref{lem:ffp-free} the class $\ffp_i$ on $X_0$ is
nef, possibly after performing some reflections in curves lying in the
fibers. Adding multiples of $\ffp_i$ and $\ff$ identifies
$(\ffp_i)^\perp/\bZ\ffp_i$ with the sublattice of $\ff^\perp/\bZ\ff$
consisting of the classes $c$ with $3\mid\ffp_i\cdot c$.
Therefore, one has
\begin{itemize}
\item[$(*)$] the fiber roots of $|\ffp_i|$ are the roots $c$ of
  $\ff^\perp/\bZ\ff$ with $3\mid\ffp_i\cdot c$.
\end{itemize}
The surface $K'=p'(x)$ is the twist of the Jacobian fibration of
$|\ffp_i|$ at the fibers containing the curve configurations
$D_4=\la\ell,a_1,a_2,a_3\ra$ and $A_2=\la g_j,\ j\ne i\ra$. This twist
is trivial if these two fibers coalesce into a single fiber.

As in Section~\ref{sec:section-contributions}, the nef pencil extends
and the formula for the twist specializes. Let $J'_0$ be the Jacobian
of $|\ffp_i|$ on $X_0$. A point of the twist with
$\operatorname{ord} A\ge4$, $\operatorname{ord} B\ge6$ would require
two distinct starred fibers of $J'_0$. At a node the root rank
is at most $7$. At infinity we would have $D_4\oplus D_4\subset E_8$
of index $4$. Since $3\nmid4$, all the roots of $E_8$ would satisfy
$(*)$ and so belong to one fiber. After finite base change and
simultaneous resolution we thus get the limiting $U\oplus D_7$-polarized K3 surface.

\begin{lemma}\label{lem:nodal}
  For a very general $K$, the nodal $\I_1$ fibers of $K\to \bP^1_s$ do
  not contribute to $(I_E,I_D,I_A)$.
\end{lemma}
\begin{proof}
  Let $K_{b_0}$ be a nodal fiber.  Then $J_0=\Tw_{s-b_0}K$ has fibers
  of types $\I_1^*$ and $\IV$. For $K$ very general,
  $\NS(J_0)=U\oplus D_5\oplus A_2$, and there is no torsion because
  the component groups of the reducible fibers are $\bZ/4\bZ$ and $\bZ/3\bZ$
  with coprime orders.
  This can be shown by using a degeneration colliding 
    the $\IV$ fiber with two $\I_1$ fibers, which gives  a very general
  $U\oplus D_5\oplus D_4$-polarized surface. Any extra algebraic class
  orthogonal to $U\oplus D_5\oplus A_2$ would specialize into
  $A_2^\perp\subset D_4$, which is impossible by a local computation.
  Modulo $D_4$ the roots $\pm e_j\pm e_5$ of $D_5$, $1\le j\le4$,
  are equal up to sign. So either all or none of them satisfy $(*)$
  and the fiber root lattice of $|\ffp|$ is $D_5\oplus A_2$ or
  $D_4\oplus A_2$.

  Put $t=u^2$, $L=2uy$ in the equation of the first pencil.
  For $u=0$ we get a double cover of $\ell$ given by $(My)^2=(MF)|_\ell$.
  For this curve to have a node, two branch points must coincide, i.e.,
  $\operatorname{Disc}(F|_\ell)=0$ or $F(m\cap\ell)=0$. Neither
  condition involves $P$. Imposing $P\in m$ as well, we get $11-2=9$
  parameters, whereas $K$ depends on $10$. Thus, the fiber containing the two unmarked components is of
  type $\I_3$ and by Table~\ref{tab:fiber-transformations} we have
  $p'(x)\notin\cD_D\cup\cD_A\cup\cD_E$.
\end{proof}

\begin{lemma}\label{lem:infty}\label{lem:I-infty}
  The contribution of $b=\infty\in\bP^1_s$ to $(I_E,I_D,I_A)$ is
  $(I_\infty,0,0)$, where  $I_\infty=(3^6-1)(3^5+1)/2$.
\end{lemma}
\begin{proof}
  At $b=\infty$ the two twist points coalesce, so $J_0$ becomes
  $K$ itself.  The quadratic space parametrizing the numerical plane
  models $\pm\chi$ decomposes as
  \begin{displaymath}
    W=(T_K/3T_K)\oplus\bF_3,
    \qquad q(w,\sigma)=w^2/2+\sigma^2.
  \end{displaymath}
  Put $N=(D_4\oplus A_2)^\perp_{E_8}
  \simeq\bigl(\begin{smallmatrix}-4&2\\2&-4\end{smallmatrix}\bigr)$.
  The $N$-component $(r_1,r_2)$ maps to
  $\sigma=r_1+r_2$ in $(N/3N)/\rad\simeq\bF_3$.
  By Section~\ref{sec:modular-forms}, for a local generator of the Hodge line
  the vanishing period has leading term $c(1/b)^{1/6}$, $c\ne0$.
  The monodromy fixes $T_K$ and acts on $N$ with eigenvalues
  $e^{\pm\pi i/3}$. Since its cube is $-1$ on $N$, the monodromy
  itself acts by $-1$ on $(N/3N)/\rad\simeq\bF_3$. So we get
  $[w:\sigma]\mapsto[w:-\sigma]$ (Figure~\ref{fig:infinity-events}).
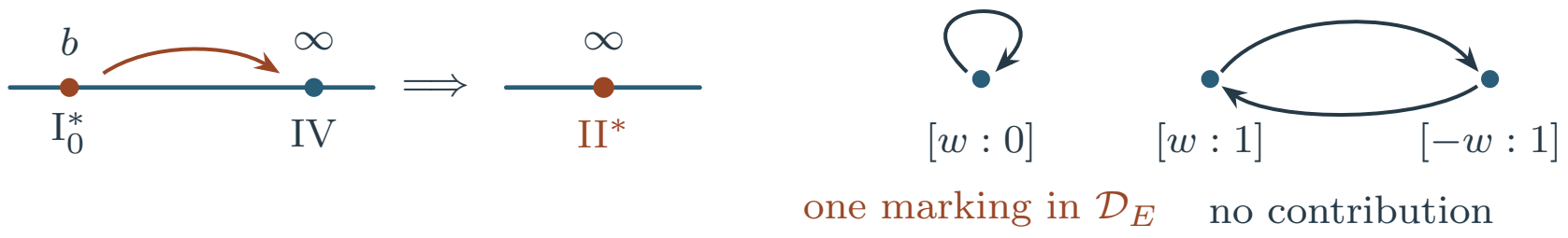
\begin{figure}[!h]
\centering
\begin{tikzpicture}[x=1cm,y=1cm,font=\footnotesize]
  \path[use as bounding box] (0,0) rectangle (11.35,2.04);
  \begin{scope}[yshift=-1.37cm]
  \draw[event curve] (.13,2.48)--(2.70,2.48);
  \fill[EventRust] (.55,2.48) circle (1.9pt);
  \fill[EventBlue] (2.28,2.48) circle (1.9pt);
  \node[event label,inner sep=0pt] at (.55,2.81) {$b$};
  \node[event label,inner sep=0pt] at (2.28,2.81) {$\infty$};
  \node[event label,inner sep=0pt] at (.55,2.16) {$\mathrm I_0^*$};
  \node[event label,inner sep=0pt] at (2.28,2.16) {$\mathrm{IV}$};
  \draw[event arrow,draw=EventRust] (.79,2.58) .. controls (1.11,2.80) and
     (1.69,2.80) .. (2.04,2.58);
  \node[event label,inner sep=0pt] at (3.14,2.48) {$\Longrightarrow$};
  \draw[event curve] (3.64,2.48)--(5.01,2.48);
  \fill[EventRust] (4.33,2.48) circle (2.1pt);
  \node[event label,inner sep=0pt] at (4.33,2.81) {$\infty$};
  \node[event label,inner sep=0pt,text=EventRust] at (4.33,2.16) {$\mathrm{II}^*$};
  \end{scope}
  \begin{scope}[xshift=5.97cm]
  \draw[event arrow] (.93,1.22) .. controls (.34,1.78) and
     (1.68,1.78) .. (1.13,1.22);
  \fill[EventBlue] (1.03,1.17) circle (1.8pt);
  \node[event label,inner sep=0pt] at (1.03,.72) {$[w:0]$};
  \node[event label,inner sep=0pt,text=EventRust] at (1.03,.25) {one marking in $\cD_E$};
  \draw[event arrow] (2.73,1.22) .. controls (3.10,1.68) and
     (4.16,1.68) .. (4.55,1.22);
  \draw[event arrow] (4.54,1.12) .. controls (4.16,.86) and
     (3.10,.86) .. (2.73,1.12);
  \fill[EventBlue] (2.65,1.17) circle (1.8pt);
  \fill[EventBlue] (4.63,1.17) circle (1.8pt);
  \node[event label,inner sep=0pt] at (2.65,.72) {$[w:1]$};
  \node[event label,inner sep=0pt] at (4.63,.72) {$[-w:1]$};
  \node[event label,inner sep=0pt] at (3.65,.25) {no contribution};
  \end{scope}
\end{tikzpicture}
\caption{Monodromy on the pairs $\pm\chi$ at infinity.}
\label{fig:infinity-events}
\end{figure}

  By Section~\ref{sec:torsors} and Definition~\ref{def:marked-pencil}, the $E_8$-components of $\ffp_i$
  modulo $3$ represent $\sigma$ in $(N/3N)/\rad$. For a fixed $i$
  the differences $\ffp_i-\ffp_j=g_j-g_i$, $j\ne i$, are the two
  nonzero vectors in the radical. For $\sigma=\pm1$ the three classes over $\sigma$
  in $N/3N$ lift to $\sigma(1,0)$, $\sigma(0,1)$ and $-\sigma(1,1)$,
  all of square $-4$. So by $(*)$ we get $D_7$ and the twist
  is trivial.

  Suppose $\sigma=0$. For one marking the $E_8$-component is zero
  modulo $3$. This marking is fixed by monodromy. By $(*)$ we get
  $E_8$ in this case and $E_6\oplus A_2$ for the other two markings.
  Since $|\det\NS(X_0)|=|\det T_{X_0}|=9$, a pencil $|\ffp_i|$ has
  index $3$ exactly when its fiber root lattice is unimodular. So the latter pencils have sections. Since $\IV^*+\IV$ allows only
  $4+7-2=9$ Weierstrass parameters, both have $\IV^*+\I_3$, which
  after the twist gives $\II+\I_3^*$.

  For the fixed marking both pencils have index $3$. Since
  $\ff\cdot\ffp=3$, their $\II^*$ fibers have the eight components of
  multiplicity $>1$ in common. Let $C,C'$ be the components of multiplicity one
  and $D$ their common neighbor of multiplicity two. We have
  $3=\ff\cdot C'=C\cdot C'+2$. The component of multiplicity three
  adjacent to $D$ is a section of $|C+C'+D|$. The remaining six
  components form $E_6$. So the same parameter count excludes
  concurrence and $C,C',D$ form a triangle.

  Thus $C$ and $C'$ meet once away from $E_8$, so after
  contracting $E_8$ their intersection multiplicity at the cusp is $3-1=2$.
  Put $u=1/s$, $\epsilon=1/b$. Locally we have
  \begin{displaymath}
    y^2=x^3+A(u,\epsilon)u^2(u-\epsilon)^2x+B(u,\epsilon)u^2(u-\epsilon)^3,
    \qquad B(0,0)\ne0.
  \end{displaymath}
  Let $v$ be a coordinate on the second base vanishing at the $A_2$ point.
  On the cusp $u=\epsilon=0$ we have $(x,y)=(r^2,r^3)$, where $r$
  is a parameter on the normalization. So $\operatorname{ord}_r v=2$
  gives $v_x(0)\ne0$. Since $v=\epsilon=0$ is also an ordinary
  cusp, $v_u(0)\ne0$. Otherwise, solving $v=0$ for $x$ and substituting into
  the equation of the surface, we get a plane curve
  $y^2=c_3(y,u)+\cdots$ whose cubic term $c_3$ is divisible by $y$,
  which is not an ordinary cusp. Rescaling $v$ to put the $D_4$ point
  $(\epsilon,0,0)$ over $\epsilon$, we get $v=u+\kappa x+\cdots$,
  $\kappa\ne0$.

  Substitute $u=v-\kappa x+\cdots$. To lowest order in $v,\epsilon$
  the coefficient of $x$ is
  \begin{displaymath}
    (v-\epsilon)^2\big(A(0,0)v^2-\kappa B(0,0)(5v^2-2\epsilon v)\big).
  \end{displaymath}
  In the minimal equation of the twist the factor $(v-\epsilon)^2$
  is replaced by $v^2$. Taking $z=1/v$ after an affine change of $t'$,
  we get $d_E=[z^5]A_{K'}(z)=2\kappa B(0,0)\epsilon+O(\epsilon^2)$.
  By Section~\ref{sec:three-divisors} this marking contributes $1$ to $I_E$.
  Thus the contributing points correspond bijectively to
  \begin{displaymath}
    [w:0],\qquad w^2=0,
  \end{displaymath}
  i.e., to the isotropic lines in $T_K/3T_K$. The form on
  $T_K/3T_K$ can be written as $x\cdot y$ with
  $x,y\in\bF_3^6$. Counting $x=0$ and $x\ne 0$ separately, we
  get
  \begin{displaymath}
    I_\infty = \frac12\bigl( (3^6-1) + (3^6-1)3^5 \bigr)
    = \frac12 (3^6-1)(3^5+1).
  \end{displaymath}
  This is the contribution to $I_E$. There is no contribution to $I_D$ and
  $I_A$ in this construction.
\end{proof}

\subsection{Linear relation between the three divisors}
\label{sec:linear-relation}

\begin{lemma}\label{lem:linear-relation}
  The intersection numbers of
  Definition~\ref{def:intersection-numbers} satisfy the relation
  \begin{displaymath}
    252 I_E = 44I_D-I_A.
  \end{displaymath}
\end{lemma}
\begin{proof}
  Let $\cH_E$, $\cH_D$, $\cH_A$ be the hyperplanes in the period
  domain $\Omega_\Lambda$ for the lattice $\Lambda = (U\oplus
  D_7)^\perp=U^2\oplus D_9$,
  corresponding to the Heegner divisors $\cD_E$, $\cD_D$, $\cD_A$.
  They are the $v^\perp$ for the roots $v\in\Lambda$ in
  case~$A$, and for the primitive $v\in\Lambda$ with $v^2=-4$ and
  $(v,\Lambda)=2\bZ$, resp.~$4\bZ$, in cases $D$,~$E$.
  
  Embed the lattice $\Lambda = U^2\oplus D_9$ in $U^2\oplus N_{24}$, where
  $N_{24}$ is the negative definite Niemeier lattice with the root system
  $A_{15}D_9$.  The orthogonal lattice is $A_{15}+\bZ w_8$, where
  $w_8$ is a fundamental weight of $A_{15}$; $w_8^2 = -4$.  By
  \cite[Theorem~8.3]{gritsenko13:_modul_k3} the quasi-pullback
  of the Borcherds form $\Phi_{12}$ to $\Omega_\Lambda$ is a modular
  form of weight $12+240/2=132$ with
  zero divisor $\cH_A + 120 \cH_E$. The computation for the weight
  comes from the number of roots in $\Lambda^\perp$, which are the
  $240$ roots of $A_{15}$.  The coefficients $1$ and $120$ count the root
  hyperplanes of $U^2\oplus N_{24}$ restricting to a given hyperplane of
  type $A$ or $E$, respectively. The
  corresponding $\Lambda^\perp$-components of the roots are respectively
  $0$ and the $\binom{16}{2}=120$ permutations of $w_2$, of
  square $-7/4$, up to sign.
  A second modular form, of weight $3$ on $\Omega_\Lambda$, is
  provided by Wang-Williams~\cite{wang2024modular-forms}, Theorem 4.2
  and Remark 4.4 with $n=9$. It has the divisor $\cH_D-3\cH_E$.
  These modular forms imply the following relations with
  the Hodge line bundle $\lambda$:
  \begin{displaymath}
    \cH_A + 120\cH_E = 132\lambda
    \quad\text{and}\quad
    \cH_D - 3\cH_E = 3\lambda
    \quad\implies
    252 \cH_E = 44\cH_D - \cH_A,
  \end{displaymath}
  which descends to the relation $252 \cD_E = 44\cD_D - \cD_A$ on
  $F_{U\oplus D_7}$, since the map $\Omega_\Lambda\to F_{U\oplus D_7}$
  has ramification of degree $2$ along each of these mirrors. After
  pulling back to $\tC$, we get 
  $252 I_E = 44I_D-I_A.$
\end{proof}

\subsection{Noether-Lefschetz modular forms}
\label{sec:modular-forms}

\begin{lemma}\label{lem:modular-forms}
  For a very general $K$, the numbers of pairs $(b,\pm Q)$, where
  $b\in\cU$ and $Q$ is a primitive section of $J_b=\Tw_t K$ of height $h$, are
\begin{displaymath}
 (N_3,N_6,N_{12},N_{18})=(1\,456,\ 26\,208,\ 1\,837\,836,\ 20\,232\,576).
\end{displaymath}
\end{lemma}
\begin{proof}
  Let $A_\sT=\sT^\vee/\sT$ be the discriminant group of the lattice
  $\sT=(U\oplus D_4\oplus A_2)^\perp$, and $q=e^{2\pi i\tau}$. Let
  $\vec F=(F_\gamma)_{\gamma\in A_\sT}$ be the vector-valued
  Noether--Lefschetz series of $J_b$ over $\bP^1_b$.  For $\nu>0$,
  $[q^\nu]F_\gamma$ counts intersections of the period curve with
  $v^\perp$ for $v\in\sT+\gamma$, $v^2=-2\nu$.  Both vectors $\pm v$
  are counted. For $Q$ as in
  the statement, the period curve meets $\phi(Q)^\perp$ transversally
  at $b$ by the proof of Lemma~\ref{lem:low-height-contributions}.
  The constant term of $F_0$ is
  $-\deg\lambda=-\tfrac12$. Indeed $\hodge=ds\wedge dx/y$ generates
  the Hodge line for finite $b$. On the double cover $b=\zeta^{-2}$,
  putting $x'=\zeta^2x$, $y'=\zeta^3y$ gives $\hodge=\zeta\,ds\wedge dx'/y'$, with
  a simple zero at $\zeta=0$.

  By Borcherds' theorem \cite[Theorem~4.5]{borcherds1999gross-kohnen},
  see \cite[\S3.4, Theorem~4]{oberdieck2022gromov-witten}, $\vec F$
  has weight $\rank(\sT)/2=7$ for the dual Weil representation of
  $\SL_2(\bZ)$ on $\bC[A_\sT]$. Averaging over $O(A_\sT)$ preserves $F_0$
  and $\cF=\sum_\gamma F_\gamma$.

  Over $\cU$ the nonzero algebraic vectors in $\sT^\vee$ are 
  $\phi(Q)$ for $Q\ne O$ by Section~\ref{sec:torsors}.
  They contribute to $q^{\hgt(Q)/2}$, and $\hgt(Q)\ge7/3$ by
  \eqref{eq:shioda-height}. Thus the first terms come from the boundary.
  At each of the fourteen nodes the projection of $D_5$ orthogonal to
  $D_4$ is $\bZ e_5$, $e_5^2=-1$. At infinity the algebraic part of
  $\sT^\vee$ is $L^\vee(-1)$, where $L=A_2(2)$ is positive definite.
  Dividing the vanishing order of the period after base change
  by the ramification index, we get multiplicity $1/2$ at a node and
  $1/6$ at infinity. Indeed, sweeping a cycle between the colliding
  fibers, we get a period with leading term proportional to
  \begin{displaymath}
    \int_0^\epsilon u^{-\alpha}(\epsilon-u)^{-1/2}\,du
      =\mathrm{const}\cdot\epsilon^{1/2-\alpha},
  \end{displaymath}
  where $(u,\epsilon)=(s-b_0,b-b_0)$ at a node and $(1/s,1/b)$ at infinity.
  On the normalization $dx/y$ has simple poles at both points
  over the node, so $\alpha=0$. At infinity $\alpha=1/3$
  by the substitution $x=u^{2/3}X$, $y=uY$ at the $\IV$ fiber.
  At each node $\pm e_5$ contribute $2/2$ to $q^{1/2}$.
  At infinity $L^\vee$ has six vectors of square $1/3$ and six of
  square $1$, contributing $6/6$ to $q^{1/6}$ and $q^{1/2}$. Hence
  \begin{displaymath}
    \cF=-\tfrac12+q^{1/6}+15q^{1/2}+O(q^{2/3}).
  \end{displaymath}

  Since $L$ and $\sT$ have opposite discriminant forms, the theta
  series $\Theta=(\Theta_\gamma)$ of $L$ has weight one for the
  same representation. Put
  \begin{displaymath}
    \Theta_\gamma=\sum_{x\in L+\gamma}q^{x^2/2},\qquad
    \theta=\sum_\gamma\Theta_\gamma
          =\sum_{r,s\in\bZ}q^{(r^2-rs+s^2)/6}.
  \end{displaymath}
  Let $E_4$, $E_6$ be the normalized Eisenstein series, and
  $D_k=q\,d/dq-\frac{k}{12}E_2$. Then
  \begin{displaymath}
    \cF=-\tfrac5{12}E_6\theta+\tfrac{17}2 E_4D_1\theta
         -72D_5D_3D_1\theta.
  \end{displaymath}
  Put $\vec G=-\tfrac5{12}E_6\Theta+\tfrac{17}2 E_4D_1\Theta
  -72D_5D_3D_1\Theta$. Since $D_k q^r=(r-k/12)q^r+O(q^{r+1})$,
  $\sum_\gamma G_\gamma$ has the three coefficients above.
  The four $O(A_\sT)$-orbits have distinct exponents $0,1/6,1/2,2/3$ modulo
  one. Thus the average of $\vec F-\vec G$ over $O(A_\sT)$ vanishes
  to order at least $2/3>7/12$. Dividing by
  $\eta^{14}=q^{7/12}(1+O(q))$, we get a form of weight zero for a
  unitary representation. It vanishes at the cusp, so it is zero by
  the maximum principle.  Expanding through $q^9$ gives
  \begin{displaymath}
  \begin{array}{c|cccc}
    h & 3 & 6 & 12 & 18\\ \hline
    [q^{h/2}]\cF & 2\,913 & 52\,416 & 3\,678\,585 & 40\,465\,152\\
      & 2N_3+1 & 2N_6 & 2N_{12}+2N_3+1 & 2N_{18}.
  \end{array}
  \end{displaymath}
  To these four coefficients the nodes contribute nothing
  and $b=\infty$ contributes $1,0,1,0$ by the norm formula for $L^\vee$. By
  \eqref{eq:shioda-height} the only imprimitive sections in this count are
  doubles of sections of height three. This gives the stated numbers.
\end{proof}

\bibliographystyle{amsalpha}

\providecommand{\noopsort}[2]{#1}\def\cprime{$'$}
\providecommand{\bysame}{\leavevmode\hbox to3em{\hrulefill}\thinspace}
\providecommand{\MR}{\relax\ifhmode\unskip\space\fi MR }
\providecommand{\MRhref}[2]{%
  \href{http://www.ams.org/mathscinet-getitem?mr=#1}{#2}
}
\providecommand{\href}[2]{#2}

\end{document}